\documentclass[12pt,oneside,reqno]{amsart}

\usepackage{amsfonts}
\usepackage{amsmath}
\usepackage{amssymb}
\usepackage{amsthm}
\usepackage{enumerate}
\usepackage{graphicx}
\usepackage[colorlinks=true,linkcolor=blue,citecolor=blue,urlcolor=blue]{hyperref}
\usepackage{mathrsfs}
\usepackage{stmaryrd}

\newcommand{\be}{\begin{eqnarray}}
\newcommand{\ee}{\end{eqnarray}}
\newcommand{\ce}{\begin{eqnarray*}}
\newcommand{\de}{\end{eqnarray*}}

\newtheorem{theorem}{Theorem}[section]
\newtheorem{proposition}[theorem]{Proposition}
\newtheorem{lemma}[theorem]{Lemma}
\newtheorem{corollary}[theorem]{Corollary}
\newtheorem{remark}[theorem]{Remark}
\newtheorem{definition}[theorem]{Definition}
\newtheorem{examples}[theorem]{Examples}
\newtheorem{assumption}[theorem]{Assumption}

\def\bt{\begin{theorem}}
\def\et{\end{theorem}}
\def\bp{\begin{proposition}}
\def\ep{\end{proposition}}
\def\bl{\begin{lemma}}
\def\el{\end{lemma}}
\def\bc{\begin{corollary}}
\def\ec{\end{corollary}}
\def\bd{\begin{definition}}
\def\ed{\end{definition}}
\def\br{\begin{remark}}
\def\er{\end{remark}}
\def\bx{\begin{examples}}
\def\ex{\end{examples}}
\def\ba{\begin{assumption}}
\def\ea{\end{assumption}}

\def\<{{\langle}}
\def\>{{\rangle}}

\def\geq{\geqslant}
\def\leq{\leqslant}

\def\no{\nonumber}

\def\bH{{\mathbf H}}

\def\cA{{\mathcal A}}
\def\cB{{\mathcal B}}
\def\cC{{\mathcal C}}
\def\cD{{\mathcal D}}
\def\cE{{\mathcal E}}

\def\cG{{\mathcal G}}
\def\cH{{\mathcal H}}

\def\cK{{\mathcal K}}
\def\cL{{\mathcal L}}
\def\cM{{\mathcal M}}
\def\cN{{\mathcal N}}
\def\cO{{\mathcal O}}
\def\cP{{\mathcal P}}

\def\cR{{\mathcal R}}
\def\cS{{\mathcal S}}
\def\cT{{\mathcal T}}
\def\cU{{\mathcal U}}

\def\cX{{\mathcal X}}

\def\mD{{\mathbb D}}
\def\mE{{\mathbb E}}

\def\mN{{\mathbb N}}

\def\mP{{\mathbb P}}
\def\mQ{{\mathbb Q}}
\def\mR{{\mathbb R}}
\def\mS{{\mathbb S}}

\def\mZ{{\mathbb Z}}

\def\sD{{\mathscr D}}

\def\sF{{\mathscr F}}

\def\sR{{\mathscr R}}

\allowdisplaybreaks
\begin{document}

\title{Varadhan estimates for densities of Wiener--Poisson functionals and applications}

\author{Hua Zhang}

\address{School of Statistics and Data Science, Jiangxi University of Finance and Economics,\\
Nanchang, Jiangxi 330013, P.R. China}
\email{zh860801@163.com}

\subjclass[2020]{60H07, 60H10, 60F10, 60J75}

\date{}

\keywords{Varadhan Estimates, Densities, Large Deviations, H\"{o}rmander's Condition, Stochastic Differential Equations, L\'{e}vy Noise, Wiener--Poisson Functionals, Dirichlet Forms, Gradients, Carr\'{e} du Champ}

\thanks{This work is supported by National Natural Science Foundation of China (Grant Nos. 12261038 and 12371152), and Natural Science Foundation of Jiangxi Province (Grant Nos. 20232BAB201004, 20242BAB23003).}

\begin{abstract}
We establish an abstract criterion for Varadhan estimates, namely the logarithmic small-noise asymptotics of the densities of nondegenerate Wiener--Poisson functionals. The upper bound requires a large deviation principle, uniform Sobolev bounds and polynomial moments of the inverse of the Malliavin covariance matrix, combined with the Malliavin integration-by-parts formula. The lower bound requires a variational representation of expectations, a local central limit theorem for the fluctuation around each finite-action controlled path, and control of the localized Girsanov remainder on the exponential scale. The rate function $d_R$ in this lower bound is the infimum of the control action over bounded deterministic controls whose limiting Gaussian fluctuation is nondegenerate. Whenever $d_R$ coincides with the large-deviation rate $d$, the criterion yields $\lim_{\epsilon\downarrow0}\epsilon\log p^{\epsilon}(y)=-d(y)$. The hypotheses are model independent, and Malliavin calculus on the Poisson space is supplied by the lent particle method of Bouleau and Denis.

We then apply this criterion to small-noise SDEs driven by multiplicative L\'{e}vy noise. The drift, diffusion and jump coefficients are state-dependent. Under regularity and moment conditions on the L\'{e}vy measure and a quantitative uniform local H\"{o}rmander condition, the transition density is smooth and the abstract hypotheses are satisfied. For the lower bound, we use regular controls whose controlled equations satisfy the corresponding quantitative controlled H\"{o}rmander condition. The lower bound has a localized rate $d_R^\Gamma$, and the upper bound has rate $d$. The rate $d_R^\Gamma$ involves two conditions along each controlled path. The covariance matrix of the Gaussian limit of the linearized control equation must be positive definite, and the deterministic limit of the Malliavin covariance matrix of the controlled error process must also be positive definite. The second condition is used to prove the local central limit theorem for the density by the Malliavin integration-by-parts formula. If both conditions hold along every relevant controlled path and regular H\"{o}rmander controls are action-dense, then $d_R^\Gamma=d$ and the full Varadhan limit $\lim_{\epsilon\downarrow0}\epsilon\log p^{\epsilon}(t,x,y)=-d(y)$ follows. The analytic core is a uniform jump version of Norris' estimate, together with inverse-covariance bounds for both the solution and the controlled error process.
\end{abstract}

\maketitle

\tableofcontents

\section{Introduction}\label{sec:intro}

We study logarithmic small-noise asymptotics, known as Varadhan estimates, for densities of Wiener--Poisson functionals. The first part of the paper establishes abstract criteria for general Wiener--Poisson functionals, and the second applies them to the following stochastic differential equation (SDE) driven by multiplicative L\'{e}vy noise:
\be\label{SDE}
X(t)&=&x+\int_0^tb(X(s))ds+\int_0^t\sigma(X(s))dW(s)\no\\
&&+\int_0^t\int_{\cO}\gamma(X(s-),u)\widetilde{N}(ds,du),
\ee
where $b:\mR^d\rightarrow\mR^d$, $\sigma:\mR^d\rightarrow\mR^{d\times n}$ and $\gamma:\mR^d\times\mR^m\rightarrow\mR^d$ are smooth coefficients, $\widetilde{N}$ is the compensated Poisson random measure associated with a Poisson random measure $N$ on $(\mR^m,\cB(\mR^m))$ with intensity $\nu=\kappa\,du$, $\cO=\{u\in\mR^m;|u|\leq1\}\setminus\{0\}$, and $W$ is an $n$-dimensional standard Brownian motion. When the jump term is absent, Varadhan \cite{V} showed that the heat kernel decays on the exponential scale at a rate determined by the Riemannian distance. This estimate is the pointwise counterpart of the large deviation principle. The latter controls probabilities of the form $\epsilon\log\mP(X^{\epsilon}\in A)\approx-\inf_{z\in A}d(z)$ for sets $A$, whereas the density estimate resolves the exponential rate at a single point, $\epsilon\log p^{\epsilon}(y)\to-d(y)$.

Such an estimate presupposes that the law of the solution admits a density, and for SDEs with jumps this is far from automatic. The basic tool is the Malliavin calculus on Wiener--Poisson space. Its central ingredient is the integration-by-parts formula, which, together with the Sobolev bounds and the estimates of the inverse of the Malliavin covariance matrix recalled below, supplies the analytic basis for the density asymptotics. The theory for jump processes originated with Bismut \cite{BI}, who derived such a formula from a Girsanov transformation of the Poisson random measure, and was developed into a systematic calculus by Bichteler, Gravereaux and Jacod \cite{BGJ}. Picard \cite{P} later proposed a different construction based on difference operators, which add or remove a single jump and lead to a smoothness criterion for Poisson functionals. Kunita \cite{K1,K2} formulated nondegeneracy through an order condition on the L\'{e}vy measure together with a uniform positive-definiteness condition, and extended the theory to canonical SDEs with jumps and to time-dependent vector fields. Applied to SDEs with jumps, these methods yield smooth densities for the solution to Eq. (\ref{SDE}). When the diffusion matrix is not uniformly positive definite, ellipticity is replaced by the H\"{o}rmander bracket condition on the Lie algebra generated by the vector fields. Further developments on the Wiener--Poisson space include \cite{CP,I2,KT2}, and nonlocal H\"{o}rmander theorems were obtained in \cite{Z1,Z2,Z3}.

In this paper we use the Dirichlet-form approach of Bouleau and Denis \cite{BD4}, known as the lent particle method. It attaches an independent auxiliary mark to each jump and uses creation and annihilation operators to transport the carr\'{e} du champ of the bottom Dirichlet structure to the Poisson space. The upper structure obtained in this way satisfies the energy image density property, so the smoothness of the law follows once the Malliavin covariance matrix is nondegenerate, and under our assumptions that nondegeneracy takes the form of a H\"{o}rmander condition on the vector fields. For the SDEs with jumps considered in Section~\ref{sec:app}, the regularity and nondegeneracy requirements are stated explicitly in terms of the L\'{e}vy density, its local moment integrals, the directional covariance matrix of its small jumps, and a uniform local H\"{o}rmander condition. In particular, the L\'{e}vy measure need not be exactly stable. Within this framework, the lent particle method supplies both the Sobolev spaces and the integration-by-parts formula. It also identifies the carr\'{e} du champ underlying the Malliavin covariance matrix, which is the starting point for the upper bound and for the nondegeneracy estimates. Ren and the present author \cite{RZ1,RZ2} used this method to prove regularity of the laws of SDEs with jumps and hypoellipticity of the associated nonlocal operators under H\"{o}rmander's condition. The estimates developed in those papers provide the basis for the analysis below.

Varadhan estimates themselves have been obtained for a wide range of continuous-noise models, including SDEs \cite{V,N}, stochastic functional differential equations \cite{KT1}, anticipating SDEs \cite{SS1}, hypoelliptic two-parameter diffusions \cite{KMS}, hyperbolic and parabolic stochastic partial differential equations \cite{MS2,MS3}, fractional kinetic equations \cite{M}, and stochastic partial differential equations driven by spatially correlated noise \cite{MS1,SS2}.

For the jump SDEs, by contrast, such estimates remain largely open. To our knowledge, the only previous result is due to Ishikawa \cite{I1}, who considers SDEs driven by symmetric (truncated) stable processes under several restrictive hypotheses. The L\'{e}vy measure there has the stable-like form $\eta(\zeta)|\zeta|^{-1-\alpha}d\zeta$ with compact support, the vector fields and their derivatives are bounded, and nondegeneracy is expressed through a restricted H\"{o}rmander condition. The proof follows the L\'{e}andre skeleton construction and uses the explicit scaling of the stable L\'{e}vy measure. Our setting differs in two respects. First, the coefficients may be multiplicative and state-dependent. Second, the L\'{e}vy measure is not required to have an exact stable density. We assume only that its density is smooth, that the second moment of its small jumps satisfies $\int_{|u|\leq\delta}|u|^2\nu(du)\sim\rho\,\delta^{2-\alpha}$ as $\delta\downarrow0$ for some $\alpha\in(0,2)$ and $\rho>0$, and that the covariance matrices of the small jumps, normalized by this second moment, are uniformly positive definite.

We first establish a general criteria for the upper and lower Varadhan bounds of nondegenerate Wiener--Poisson functionals. For the upper bound, we combine the integration-by-parts formula, the large deviation principle, uniform Sobolev bounds and polynomial moments of the inverse of the Malliavin covariance matrix. For the lower bound, we use the variational representation of expectations, a local central limit theorem for the density of the controlled error process, and control of the localized Girsanov remainder on the exponential scale. The lower-bound rate $d_R$ involves only those controls for which the limiting Gaussian fluctuation is nondegenerate, and hence it may exceed the large-deviation rate $d$. Whenever the two rates coincide, the two bounds give the full Varadhan limit.

We then apply these criteria to small-noise SDEs with jumps and state-dependent coefficients. The analytic core is a uniform Norris-type inequality for jump semimartingales, iterated along the Lie brackets to yield polynomial moment bounds for the inverse of the determinant of the Malliavin covariance matrix, with constants that do not depend on $\epsilon$. Under a quantitative uniform local H\"{o}rmander condition for the original SDE with jumps, the upper bound holds with rate $d$, while the lower bound holds with the localized rate $d_R^\Gamma$, defined as the infimum of the control action over regular controls whose controlled equations satisfy the corresponding quantitative controlled H\"{o}rmander condition. The rate $d_R^\Gamma$ restricts attention to controls for which both the covariance of the Gaussian limit of the linearized control equation and the deterministic limiting Malliavin covariance of the controlled error process are positive definite. If both conditions hold for every admissible control whose path reaches $y$ at time $t$, and if regular H\"{o}rmander controls are action-dense, then $d_R^\Gamma(y)=d(y)$ and the full Varadhan limit follows.

The criteria are formulated for general Wiener--Poisson functionals, so they are not confined to the finite-dimensional SDEs with jumps studied here. They can also be applied to stochastic functional differential equations with jumps, anticipating SDEs with jumps, stochastic partial differential equations with jumps, and other equations driven by Wiener--Poisson noise. In each case, the application of the criteria rests on four model-dependent ingredients: a large deviation principle, uniform Sobolev bounds and polynomial moments of the inverse of the Malliavin covariance matrix, a local central limit theorem, and exponential control of the localized Girsanov remainder. Once these have been established, the general argument yields the density asymptotics without further modification, including in infinite-dimensional settings.

The paper is organized as follows. Section~\ref{sec:prelim} reviews the lent particle method and the associated Sobolev spaces. Section~\ref{sec:main} establishes the general lower- and upper-bound criteria for the densities of Wiener--Poisson functionals. Section~\ref{sec:app} states the assumptions for the jump diffusion and applies these criteria to it. Section~\ref{sec:clt} proves the central limit theorem for the density of the solution to SDEs with jumps, Section~\ref{sec:precise} gives the precise estimate of the Malliavin covariance matrix, and Section~\ref{sec:cov} analyzes the two deterministic covariance matrices associated with the linearized control equation and the controlled error process. The remaining technical details are collected in the appendices.

Throughout, $C(\lambda)$ denotes a finite positive constant that depends only on $\lambda$ and may vary from line to line. When the precise value of a constant is irrelevant, we simply write $C$. We also set $\mN:=\{1,2,\ldots\}$, $\mN_0:=\mN\cup\{0\}$ and $\mR^+:=[0,\infty)$. For $k\in\mN$, $\cC_b^k$ denotes functions with bounded continuous derivatives through order $k$, and $\cC_b^\infty:=\bigcap_{k\in\mN}\cC_b^k$. The symbol $\cC_c^\infty$ denotes compactly supported smooth functions, while $\cC_p^\infty$ denotes smooth functions whose derivatives have at most polynomial growth.

\section{Preliminaries}\label{sec:prelim}

In this section, we recall the notions and results from the lent particle method that will be used below. Expectations under $\mP_1$, $\mP_2$ and the product measure $\mP$ introduced below are denoted by $\mE_1$, $\mE_2$ and $\mE$, respectively.

\subsection{Dirichlet structure on the bottom space}

Let $\Xi$ be a separable Hausdorff space with Borel $\sigma$-algebra $\cG$, and assume that $\{x\}\in\cG$ for every $x\in\Xi$. Let $\nu$ be a $\sigma$-finite diffuse measure on $\cG$, and let $(\mathbf{d},e)$ be a local symmetric Dirichlet form on $L^2(\nu)$ admitting a carr\'{e} du champ operator $\gamma$. We call $(\Xi,\cG,\nu,\mathbf{d},\gamma)$ the bottom structure.

The main property of local Dirichlet forms used below is the energy image density (EID) property.

\bd
The Dirichlet form $(\mathbf{d},e)$ satisfies (EID) if, for every $d\in\mN$ and every $\mR^d$-valued function $U$ whose components belong to the domain of the form,
\ce
U_*\Big[\big(\det\gamma[U,U^*]\big)\cdot\nu\Big]\ll\lambda^d,
\de
where $\det$ denotes the determinant, $U_*\nu$ denotes the pushforward of $\nu$ under $U$, and $\lambda^d$ denotes Lebesgue measure on $(\mR^d,\cB(\mR^d))$.
\ed

We suppose that the bottom structure satisfies the following hypotheses.

\ba\label{assumption}
\begin{enumerate}
\item
The generator $a$ of $(\mathbf{d},e)$, with domain $\cD(a)\subset\mathbf{d}$, satisfies the following condition. There exists a subspace $L\subset\cD(a)\cap L^1(\nu)$, dense in $L^1(\nu)\cap L^2(\nu)$, such that $\gamma[f]\in L^2(\nu)$ for every $f\in L$.
\item
The structure $(\Xi,\cG,\nu,\mathbf{d},\gamma)$ satisfies (EID).
\item
$\Xi$ admits a partition $\Xi=B\bigcup(\bigcup_{k=1}^{\infty}A_k)$, where $A_k\in\cG$, $\nu(A_k)<\infty$ for every $k$, and $\nu(B)=0$. For each $k\in\mN$, the restriction to $A_k$ defines a local Dirichlet structure with carr\'{e} du champ
\ce
\cS_k=(A_k,\cG|_{A_k},\nu|_{A_k},\mathbf{d}_k,\gamma_k),
\de
such that, for every $f\in\mathbf{d}$, $f|_{A_k}\in\mathbf{d}_k$ and $\gamma[f]|_{A_k}=\gamma_k[f|_{A_k}]$.
\item
Any finite product of structures $\cS_k$ satisfies (EID).
\item
$\mathbf{d}$ is a separable Hilbert space when equipped with the scalar product
\ce
(u,v)_{\mathbf{d}}=(u,v)_{L^2(\nu)}+e(u,v).
\de
\end{enumerate}
\ea

Since $\mathbf{d}$ is separable, the bottom Dirichlet structure admits a gradient operator, i.e., there exists a separable Hilbert space $H$ and a linear map $D$ from $\mathbf{d}$ into $L^2(\nu;H)$ such that
\ce
\gamma[u]=\|Du\|_H^2,\quad\forall u\in\mathbf{d}.
\de
Let $(R,\cR,\rho)$ be another probability space such that $L^2(R,\cR,\rho)$ is infinite-dimensional, and set $H=L_0^2(R,\cR,\rho):=\{g\in L^2(R,\cR,\rho);\int_Rg(r)\rho(dr)=0\}$. The corresponding gradient is denoted by $\flat$. We assume, without any loss of generality, that constants belong to $\mathbf{d}_{loc}$ (see \cite[Chapter I, Definition 7.1.3]{BH}), and hence $1^{\flat}=0$.

\subsection{Dirichlet structure on the upper space}

Henceforth, set $X=\mR^+\times\Xi$, $\cX=\cB(\mR^+)\times\cG$ and $\mu=dt\times\nu$. The Dirichlet structure on $(X,\cX,\mu)$ is the product of the trivial structure on $(L^2(\mR^+,dt),0)$ and $(\mathbf{d},e)$. We retain the notation $\mathbf{d}$, $e$, $\flat$, $\gamma$ and $a$ for the corresponding operators on this product structure. Each operator acts only on the second variable.

Denote by $\Omega_1$ the configuration space of $X$, i.e.,
\ce
\Omega_1&:=&\{\omega_1=\sum_{i=1}^\infty\varepsilon_{x_i};\quad x_i\in X,\quad\forall i,\quad\text{and}\\
&&\sharp\{K\cap\{x_i,i=1,2,\cdots\}\}<\infty\quad\text{for any compact}\quad K\subset X\}.
\de
Here $\varepsilon_x$ denotes the Dirac measure at $x$. By \cite{DM}, $\Omega_1$ admits a total order. We fix one and denote it by $\prec$. Every configuration can then be written uniquely as
\ce
\Omega_1=\{\omega_1=\sum_{i=1}^\infty\varepsilon_{x_i};\quad x_i\in X,\quad\forall i,\quad\text{and}\quad x_1\prec x_2\prec\cdots\prec x_n\prec\cdots\}.
\de
Let $N$ be the Poisson random measure with intensity $\mu$ defined on $(\Omega_1,\cA_1, \mP_1)$ where $N(\omega_1)=\omega_1$, $\cA_1$ is the $\sigma$-algebra generated by $N$ and $\mP_1$ is the law of $N$.

We now introduce the creation and annihilation operators $\varepsilon^+$ and $\varepsilon^-$:
\ce
\forall(t,y)\in\mR^+\times\Xi,\quad\forall\omega_1\in\Omega_1,\\
\varepsilon_{(t,y)}^+(\omega_1)=\omega_1\mathbf1_{\{(t,y)\in \operatorname{supp}\omega_1\}}+(\omega_1+\varepsilon_{(t,y)})\mathbf1_{\{(t,y)\notin \operatorname{supp}\omega_1\}},\\
\forall(t,y)\in\mR^+\times\Xi,\quad\forall\omega_1\in\Omega_1,\\
\varepsilon_{(t,y)}^-(\omega_1)=\omega_1\mathbf1_{\{(t,y)\notin \operatorname{supp}\omega_1\}}+(\omega_1-\varepsilon_{(t,y)})\mathbf1_{\{(t,y)\in \operatorname{supp}\omega_1\}}.
\de
Set $\mP_N:=\mP_1(d\omega_1)N_{\omega_1}(dt,dy)$. By \cite[Lemma 4.2]{BD2}, the map $(\omega_1,(t,y))\mapsto (\varepsilon_{(t,y)}^+\omega_1,(t,y))$
sends $\mP_N$-negligible sets to $\mP_1\times\mu$-negligible ones, and the map $(\omega_1,(t,y))\mapsto (\varepsilon_{(t,y)}^-\omega_1,(t,y))$
sends $\mP_1\times\mu$-negligible sets to $\mP_N$-negligible ones.

For each $n\in\mN$, we construct a random Poisson measure $N\odot\rho^{\odot n}$ on $X\times R^n$ with compensator $\mu\times\rho\times\cdots\times\rho$ such that if $N=\sum_i\varepsilon_{(\alpha_i,u_i)}$, then $N\odot\rho^{\odot n}=\sum_i\varepsilon_{(\alpha_i,u_i,r_i^1,\cdots,r_i^n)}$. The marks $(r_i^k)$ are independent across $i$ and $k$, are independent of $N$, and have common law $\rho$. They are defined on a probability space $(\widehat{\Omega},\widehat{\cA},\widehat{\mP})^{\mN}$, so that $N\odot\rho^{\odot n}$ is defined on $(\Omega_1,\cA_1,\mP_1)\times(\widehat{\Omega},\widehat{\cA},\widehat{\mP})^{\mN}$. For $n=1$, we write $N\odot\rho^{\odot1}=N\odot\rho$.

We denote by $\cD_0$ the space of finite linear combinations of random variables of the form $e^{i\widetilde{N}(f)}$ with $f\in(\cD(a)\otimes L^2(dt))\bigcap L^1(\nu\times dt)$. If $F=\sum_p\lambda_pe^{i\widetilde{N}(f_p)}$ belongs to $\cD_0$, we put
\ce
\widetilde{A}_0[F]=\sum_p\lambda_pe^{i\widetilde{N}(f_p)}(i\widetilde{N}(a[f_p])-\frac{1}{2}N(\gamma[f_p])).
\de
We denote by $\underline{\mD}$ the completion of $\cD_0\otimes L^2(dt)\otimes\mathbf{d}$ with respect to the norm
\ce
\|F\|_{\underline{\mD}}:&=&\Big(\mE_1\big[\int_0^{\infty}\int_{\Xi}\varepsilon^-(\gamma[F])(\omega,t,u)N(dt,du)\big]\Big)^{1/2}\\
&&+\mE_1[\int_0^{\infty}\int_{\Xi}(\varepsilon^-|F|)(\omega,t,u)\eta(t,u)N(dt,du)],
\de
where $\eta$ is a fixed positive function in $L^2(\mR^+\times\Xi,dt\times d\nu)$.

The following proposition is proved in \cite[Proposition 10, Theorem 17, Proposition 19]{BD1}.

\bp\label{lent particle}
\begin{enumerate}
\item
$\widetilde{A}_0$ is symmetric and non-positive on $\cD_0$, and hence is closable. Its Friedrichs extension $(A,\cD(A))$ generates a closed Hermitian form $\cE$ with domain $\mD\supset\cD(A)$ such that
\ce
\forall F\in\cD(A)\quad\forall G\in\mD,\quad\cE(F,G)=-\mE_1\big[A[F]\overline{G}\big].
\de
Moreover, $(\mD,\cE)$ is a local Dirichlet form which admits a carr\'{e} du champ operator $\Gamma$.
\item
The Dirichlet form $(\mD,\cE)$ admits a gradient operator, denoted by $\sharp$, which is given by
\ce
\forall F\in\mD,\quad F^{\sharp}=\int_0^{+\infty}\int_{\Xi}\int_R\varepsilon^-((\varepsilon^+F)^{\flat})dN\odot\rho\in L^2(\mP\times\widehat{\mP}).
\de
Moreover, we have for all $F\in\mD$,
\ce
\Gamma[F]=\widehat{\mE}[\|F^{\sharp}\|_{\bH_1}^2]=\int_0^{+\infty}\int_{\Xi}\varepsilon^-(\gamma[\varepsilon^+F])dN,
\de
where $\widehat{\mE}$ denotes expectation with respect to $\widehat{\mP}$.
\item
The upper Dirichlet structure $(\Omega_1,\cA_1,\mP_1,\mD,\Gamma)$ satisfies (EID).
\end{enumerate}
\ep

We now recall the definition of the divergence operator $\delta_{\sharp}$.

\bd
Let $\bH_1:=L^2(\widehat{\mP})$. The divergence $\delta_{\sharp}$ is the adjoint of the $\sharp$-gradient $F\in\mD\mapsto F^{\sharp}\in L^2(\mP_1;\bH_1)$. Its domain $\operatorname{Dom}\delta_{\sharp}$ consists of those $U\in L^2(\mP_1;\bH_1)$ for which the duality pairing is bounded, and $\delta_{\sharp}U\in L^2(\mP_1)$.
\ed

The following result is due to \cite[Proposition 5.6]{BD4}.

\bp\label{divergence upper}
Let $F=F(\omega_1,\hat{\omega})$ be $\cA^{\odot}$-measurable, where $\cA^{\odot}$ is the $\sigma$-field on $\Omega_1\times\widehat{\Omega}$ generated by $N\odot\rho$. If $F\in\operatorname{Dom}\delta_{\sharp}$, then
\ce
\delta_{\sharp}F=\int_0^{\infty}\int_{\Xi}\varepsilon_{(\alpha,y)}^-(\widehat{\mE}[\delta_{\flat}(\varepsilon_{(\alpha,y,r)}^+F)(\alpha,y)])N(d\alpha,dy),
\de
In this formula, $\varepsilon^+$ acts on the marked random measure $N\odot\rho$ and therefore adds a point $(\alpha,y,r)$, whereas $\varepsilon^-$ acts on $N$.
\ep

Suppose that $(\Omega_2,\cA_2,\mP_2)$ is the canonical probability space associated with an $n$-dimensional standard Wiener process $(W(t),t\in[0,T])$. Thus $\Omega_2=\cC_0([0,T];\mR^n)$, the space of continuous paths starting at zero, $\mP_2$ is Wiener measure, $\cA_2$ is the completion of the Borel $\sigma$-field, and the coordinate process is the canonical Brownian motion. Let $\bH_2:=L^2([0,T];\mR^n)$. For all $l\in\bH_2$, define
\ce
W(l):=\int_0^Tl(t)dW(t)
\de
to be the Wiener integral. Let $\cC_2$ denote the class of smooth random variables $F$ of the form
\ce
F=\varphi(W(l_1),\cdots,W(l_k)),
\de
where $\varphi\in\cC_c^{\infty}(\mR^k)$, $l_1,\ldots,l_k\in L^2([0,T];\mR^n)$, and $k\in\mN$. We also define $\cC_2(E)$ by
\ce
\cC_2(E):=\{\sum_{i=1}^kG_ie_i;k\in\mN,G_i\in\cC_2,e_i\in E,i=1,\cdots,k\}.
\de
The derivative of a smooth random variable $F$ of the above form is an $\bH_2$-valued random variable given by
\ce
DF=\sum_{i=1}^k\partial_i\varphi(W(l_1),\cdots,W(l_k))l_i.
\de
The adjoint operator $\delta$ of $D$ on $L^2(\mP_2;\bH_2)$ is defined by
\ce
\mE[F\delta(u)]=\mE[\<u,DF\>_{\bH_2}]
\de
The operator $\delta$ is called a divergence operator.

Set
\ce
(\Omega,\cA,\mP):=(\Omega_1,\cA_1,\mP_1)\times(\Omega_2,\cA_2,\mP_2).
\de
For $t\geq0$, let $\sF_t$ denote the completion under $\mP$ of the $\sigma$-field generated by $N((0,s]\times A)$ and $W(s)$ for $0\leq s\leq t$ and $A\in\cB(X)$.
The creation and annihilation operators extend naturally to $\Omega_1\times\Omega_2$ by setting, for $\omega=(\omega_1,\omega_2)$,
\ce
\varepsilon_{(t,y)}^+(\omega):=(\varepsilon_{(t,y)}^+(\omega_1),\omega_2)\quad\text{and}
\quad\varepsilon_{(t,y)}^-(\omega):=(\varepsilon_{(t,y)}^-(\omega_1),\omega_2),
\de
and then to the functionals by
\ce
\varepsilon^+H(\omega,t,y):=H(\varepsilon_{(t,y)}^+\omega,t,y)\quad\text{and}\quad
\varepsilon^-H(\omega,t,y):=H(\varepsilon_{(t,y)}^-\omega,t,y).
\de
We define the Dirichlet form on $L^2(\Omega,\cA,\mP)$ as the product of the Dirichlet form on $L^2(\Omega_1,\cA_1,\mP_1)$ constructed above with the standard Dirichlet form on $L^2(\Omega_2,\cA_2,\mP_2)$.

\subsection{Sobolev spaces on the bottom space}

Let $E$ be a separable Hilbert space. We denote by $S(E)$ the set of $E$-valued functions defined on $\Xi$ such that there exist $n\in\mN$, $e_1,\cdots,e_n$ in $E$ and $\varphi_1,\cdots,\varphi_n$ in $\mathbf{d}$ with
\ce
u=\sum_{i=1}^n\varphi_ie_i.
\de
For $u=\sum_{i=1}^n\varphi_ie_i\in S(E)$, define its derivative $Du=u^{\flat}=\sum_{i=1}^n\varphi_i^{\flat}e_i$ as an element of $L^2(\nu;H\otimes E)$. We denote by $\mathbf{d}(E)$ the completion of $S(E)$ with respect to the norm:
\ce
\|u\|_{\mathbf{d}(E)}^2:=\|u\|_{L^2(\nu;E)}^2+\|u^{\flat}\|_{L^2(\nu;H\otimes E)}^2.
\de

We will use the following assumption.

\ba
There exists a dense vector subspace $\mathbf{d}_0\subset\mathbf{d}$ such that every $u\in\mathbf{d}_0$ satisfies the following conditions.
\begin{enumerate}
\item
$u\in\bigcap_{p\geq2}L^p(\nu)$.
\item
$u$ is infinitely differentiable in the sense that $u^{\flat}\in\mathbf{d}(H)$, $u^{2\flat}=(u^{\flat})^{\flat}\in\mathbf{d}(H^{\hat{\otimes}2})$, $\cdots$, $u^{(k+1)\flat}=(u^{k\flat})^{\flat}\in\mathbf{d}(H^{\hat{\otimes}(k+1)})$, $\cdots$.
\item
For all $k\in\mN$, $u^{k\flat}\in\bigcap_{p\geq2}L^p(\nu;H^{\hat{\otimes}k})$.
\end{enumerate}
\ea

We introduce
\ce
\mathbf{d}_0(E):=\{u=\sum_{i=1}^n\varphi_ie_i\in S(E)|\varphi_i\in\mathbf{d}_0,i=1,\cdots,n\}.
\de

We now define the Hilbert-valued Sobolev spaces on the bottom space.

\bd
Let $k\in\mN$ and $p\geq2$. We denote by $\mathbf{d}^{k,p}(E)$ the completion of $\mathbf{d}_0(E)$ with respect to the norm
\ce
\|u\|_{k,p}:=\|u\|_{L^p(\nu;E)}+\|u^{\flat}\|_{L^p(\nu;H\hat{\otimes}E)}+\cdots+\|u^{k\flat}\|_{L^p(\nu;H^{\hat{\otimes}k}\hat{\otimes}E)}.
\de
We also set
\ce
\mathbf{d}^{k,\infty}(E):=\bigcap_{p\geq2}\mathbf{d}^{k,p}(E)\quad\text{and}\quad\mathbf{d}^{\infty}(E):=\bigcap_{k\in\mN}\mathbf{d}^{k,\infty}(E).
\de
Here $H^{\hat{\otimes}j}$ denotes the $j$-fold Hilbert tensor product of $H$. For brevity, the argument $(\mR)$ is omitted in $\mathbf d^{k,p}(\mR)$, $\mathbf d^{k,\infty}(\mR)$ and $\mathbf d^\infty(\mR)$.
\ed

\subsection{Sobolev spaces on the upper space}

We define
\ce
\cC_1:=\{\varphi(\tilde{N}(f_1),\cdots,\tilde{N}(f_k))|k\in\mN,\varphi\in\cC_c^{\infty}(\mR^k),f_i\in L^2(\mR^+,dt)\otimes\mathbf{d}^{\infty},i=1,\cdots,k\},
\de
and
\ce
\cC_1(E):=\{\sum_{i=1}^kG_ie_i;k\in\mN,G_i\in\cC_1,e_i\in E,i=1,\cdots,k\}.
\de

We define $\bH:=\bH_1\oplus\bH_2$. Then $\bH$ is a Hilbert space with the inner product
\ce
\<f\oplus g,f'\oplus g'\>_{\bH}=\<f,f'\>_{\bH_1}+\<g,g'\>_{\bH_2}.
\de
We regard the operators $\sharp$ and $D$ as $\sharp\oplus id$ and $id\oplus D$, respectively. Let us introduce the operator $\cD$ as
\ce
\cD:=\sharp\oplus D:L^2(\Omega)\rightarrow L^2(\Omega;\bH).
\de
For $F=\sum_{i=1}^kF_1^{(i)}F_2^{(i)}\in\cC=\cC_1\otimes\cC_2$, where $F_1^{(i)}\in L^2(\mP_1)$ and $F_2^{(i)}\in L^2(\mP_2)$, we have
\ce
\cD F=\sum_{i=1}^k((F_1^{(i)})^{\sharp}F_2^{(i)}\oplus F_1^{(i)}DF_2^{(i)})
\de
if $F_1^{(i)}$ and $F_2^{(i)}$ belong to the domains of $\sharp$ and $D$, respectively. The operator $\cD$ is closed and unbounded.

Let $\cC(E)=\cC_1(E)\otimes\cC_2(E)$. The spaces $\cC_1(E)$ and $\cC_2(E)$ are identified with $\cC_1(E)\otimes1$ and $1\otimes\cC_2(E)$, respectively. For $p\geq1$,
\ce
\mD^{k,p}(E)=\bar{\cC(E)}^{\|\cdot\|_{k,p}},
\de
where
\ce
\|F\|_{k,p}:=\big(\mE[\|F\|_E^p]+\sum_{i=1}^k\mE[\|\cD^i F\|_{\bH^i\otimes E}^p]\big)^{1/p}.
\de
Let
\ce
\mD^{k,\infty}(E):=\bigcap_{p\geq1}\mD^{k,p}(E)\quad\text{and}\quad\mD^{\infty}(E):=\bigcap_{k\in\mN}\mD^{k,\infty}(E).
\de
Here $\bH^i$ denotes the $i$-fold Hilbert tensor product of $\bH$. For brevity, the argument $(\mR)$ is omitted in $\mD^{k,p}(\mR)$, $\mD^{k,\infty}(\mR)$ and $\mD^\infty(\mR)$. For $k\geq0$ and $1/q+1/p=1$, the dual space of $\mD^{k,p}$ is denoted by $\mD^{-k,q}$, and $\mD^{-\infty}:=\bigcup_{k,p}\mD^{-k,p}$ is equipped with the usual inductive topology. We use the same symbol $\|\cdot\|_{k,p}$ for the norm on $\mD^{k,p}(E)$ with values in $E$, and we write $\|\cdot\|_{-k,q}$ for the dual norm on $\mD^{-k,q}$.

We regard the operators $\delta_{\sharp}$ and $\delta$ as $\delta_{\sharp}\otimes id$ and $id\otimes\delta$, respectively. Likewise, the spaces $\operatorname{Dom}(\delta_{\sharp})$ and $\operatorname{Dom}(\delta)$ are identified with $\operatorname{Dom}(\delta_{\sharp})\otimes L^2(\mP_2)$ and $L^2(\mP_1)\otimes \operatorname{Dom}(\delta)$. We define the operator $\bar{\delta}$ by
\ce
\bar{\delta}=\delta_{\sharp}\oplus\delta.
\de
The definitions of the divergence operators $\delta_{\sharp}$ and $\delta$ yield the following duality relation.

\bp
For $Z=U\oplus V\in L^2(\mP;\bH)$, suppose that $U\in \operatorname{Dom}(\delta_{\sharp})$ and $V\in \operatorname{Dom}(\delta)$. Then for any $H\in\mD^{1,2}$, we have
\ce
\mE[H\bar{\delta}(Z)]=\mE[\<H^{\sharp},U\>_{\bH_1}+\<DH,V\>_{\bH_2}].
\de
\ep

For any $F_1,F_2\in\mD^{1,2}$, we introduce the following notation:
\ce
\bar{\Gamma}[F_1,F_2]:=\<\cD F_1,\cD F_2\>_{\bH}
\de
and
\ce
\bar{\Gamma}[F_1]:=\bar{\Gamma}[F_1,F_1].
\de

\subsection{Smoothness of densities of Wiener--Poisson functionals}

We introduce the nondegeneracy condition used to establish smooth densities for Wiener--Poisson functionals.

\bd
A random vector $F=(F^1,\cdots,F^d)$ whose components belong to $\mD^{\infty}$ is said to be nondegenerate if
\begin{enumerate}
\item
the carr\'{e} du champ operator $\bar{\Gamma}[F]$ is invertible a.s. and
\ce
(\det\bar{\Gamma}[F])^{-1}\in\bigcap_{p\geq1}L^p(\Omega).
\de
\item
For any $G\in\mD^{\infty}$, $1\leq p<\infty$, and any multi-index $\alpha\in\{1,\cdots,d\}^k$, $k\geq1$, there exist a constant $C(p,\alpha)$, natural numbers $n_1,n_2$, and indices $k,d,d',b,b'$, depending also on $p$ and $\alpha$, such that
\ce
\|H_{\alpha}(F,G)\|_p\leq C(p,\alpha)(\|(\det\bar{\Gamma}[F])^{-1}\|_k^{n_1}\|F\|_{d,b}^{n_2}\|G\|_{d',b'}),
\de
where $H_{\alpha}(F,G)$ is defined inductively by:
\ce
\begin{cases}
H_{(i_1)}(F,G)=\bar{\delta}[(\cD F)^*(\bar{\Gamma}[F])^{-1}e_{i_1}G];\\
H_{\alpha}(F,G)=H_{(i_k)}(F,H_{(i_1,\cdots,i_{k-1})}(F,G)).
\end{cases}
\de
\end{enumerate}
\ed

The following integration-by-parts formula will play a central role in this paper.

\bl\label{IPF}
Let $F=(F_1,\cdots,F_d)\in\mD^{\infty}(\mR^d)$ be a nondegenerate random vector. Let $G\in\mD^{\infty}$ and let $g\in\cC_p^{\infty}(\mR^d)$. Then for any multi-index $\alpha\in\{1,\cdots,d\}^k$, $k\geq1$, there exists an element $H_{\alpha}(F,G)\in\mD^{\infty}$ such that
\ce
\mE[(\partial_{\alpha}g)(F)G]=\mE[g(F)H_{\alpha}(F,G)].
\de
\el

The proof of this lemma is the same as that of \cite[Lemma 2.9]{RZ3}, where the argument is carried out for regular random vectors, a notion that coincides with the nondegeneracy used here. We therefore omit it.

Let $\cS(\mR^d)$ denote the Schwartz space and $\cS^*(\mR^d)$ its dual, the space of tempered distributions. We introduce the following family of norms:
\ce
\|f\|_{2k}:=\|(1+|x|^2-\Delta)^kf\|_{\infty},\quad k\in\mZ.
\de
Denote by $\cT_{2k}$ the Banach space obtained as the completion of $\cS(\mR^d)$ with respect to the norm $\|\cdot\|_{2k}$. Then we have
\ce
\cS(\mR^d)&=&\lim_{k\rightarrow\infty}\cT_{2k},\\
\cS^*(\mR^d)&=&\lim_{k\rightarrow\infty}\cT_{-2k}.
\de

The following two lemmas follow as in Theorems 7.24 and 7.26 of \cite{BD4}.

\bl\label{distribution pullback}
If $F=(F_1,\cdots,F_d)\in\mD^{\infty}(\mR^d)$ is a nondegenerate random vector, then for all $1\leq p<\infty$ and $k\in\mN$, there exists $c=c(p,k)>0$ such that, for all $\varphi\in\cS(\mR^d)$,
\ce
\|\varphi\circ F\|_{-2k,p}\leq c\|\varphi\|_{-2k}.
\de
Hence the map $\varphi\mapsto\varphi\circ F$ extends uniquely to a linear map from $\cS^*(\mR^d)$ into $\mD^{-\infty}$. This extension is continuous when restricted to $\cT_{-2k}$ as a map into $\mD^{-2k,p}$.
\el

\bl\label{dirac delta}
Let $\delta_y$, $y\in\mR^d$, be the Dirac $\delta$ function. Let $\alpha=(\alpha_1,\cdots,\alpha_d)\in\mN_0^d$, write $|\alpha|=\sum_{j=1}^d\alpha_j$, and set $\partial_{\alpha}:=\partial_1^{\alpha_1}\cdots\partial_d^{\alpha_d}$. If $n>d/2$, then $\delta_y\in\cT_{-2n}$. If $|\alpha|\leq2k$, then $\partial_{\alpha}\delta_y\in\cT_{-2n-2k}$ and the map
\ce
\mR^d\ni y\mapsto\delta_y\in\cT_{-2n-2k}
\de
is $2k$ times continuously differentiable.
\el

Set
\ce
d\mP_G=G\cdot d\mP
\de
and
\ce
p_{F,G}(y)=\frac{\mP_G(F\in dy)}{dy}.
\de

As a direct corollary of Lemma \ref{IPF}, we obtain a smoothness criterion for densities of Wiener--Poisson functionals. We only consider non-negative $G$, so that $\mP_G$ is a positive measure, which is a probability measure when $\mE[G]=1$.

\bl\label{criterion}
If $F=(F_1,\cdots,F_d)\in\mD^{\infty}(\mR^d)$ is a nondegenerate random vector and $G\in\mD^{\infty}$ is non-negative, then the distribution of $F$ under $\mP_G$ admits a density $p_{F,G}\in\cC^{\infty}(\mR^d)$. Moreover,
\be\label{expression}
\forall x\in\mR^d,\quad p_{F,G}(x)=\mE[\delta_x(F)G]=\mE[\mathbf1_{\{F>x\}}H_{(1,2,\cdots,d)}(F,G)].
\ee
The compositions $\delta_x(F)$ and $(\partial_\alpha\delta_x)(F)$ are well defined as elements of the negative Sobolev spaces by Lemmas \ref{distribution pullback} and \ref{dirac delta}. Furthermore,
\ce
\forall\alpha\in\mN_0^d,\quad \partial_{\alpha}p_{F,G}(x)=\mE[(-1)^{|\alpha|}(\partial_{\alpha}\delta_x)(F)G].
\de
\el

The proof of this lemma is the same as that of \cite[Lemma 2.12]{RZ3}. We therefore omit it.

\section{General criteria for Varadhan estimates of densities of Wiener--Poisson functionals}\label{sec:main}

The purpose of this section is to establish the two abstract criteria applied in Section~\ref{sec:app}. The lower bound requires a variational representation of expectations, a local central limit theorem for the fluctuation around each finite-action controlled path, and control of the localized Girsanov remainder on the exponential scale. The upper bound requires a large deviation principle, uniform Sobolev bounds and polynomial moments of the inverse of the Malliavin covariance matrix, combined with the Malliavin integration-by-parts formula. We first set up the marked Poisson measure, the control classes and the action $\bar L_T$ underlying the variational representation. Since no structure specific to the equations of Section~\ref{sec:app} enters, the criteria apply to general Wiener--Poisson functionals.

For the variational representation, we adjoin an independent auxiliary mark space $([0,\infty),\cB([0,\infty)),\lambda)$, where $\lambda$ is Lebesgue measure. This marking space is distinct from the probability space $(R,\cR,\rho)$ used to represent the $\sharp$-gradient. Denote the corresponding marking probability space by $(\widehat\Omega_\lambda,\widehat\sF_\lambda,\widehat\mP_\lambda)$, with expectation $\widehat\mE_\lambda$. To simplify notation, we write $\bar{\Omega}$, $\bar{\mP}$, $\bar{\sF}$, $\bar{\mE}$, $\bar{N}$ and $\bar{\mu}$ for $\Omega\times\widehat\Omega_\lambda$, $\mP\times\widehat\mP_\lambda$, $\cA\times\widehat\sF_\lambda$, $\mE\times\widehat\mE_\lambda$, $N\odot\lambda$ and $\mu\times\lambda$, respectively. Let $\cG_t=\sigma\{\bar{N}((0,s]\times A),W_i(s);0\leq s\leq t,A\in\cB(\Xi\times[0,\infty))\}$, and let $\bar{\sF}_t$ denote its completion under $\bar{\mP}$. We denote by $\bar{\cP}$ the predictable $\sigma$-field on $[0,T]\times\bar{\Omega}$ associated with $\{\bar{\sF_t};0\leq t\leq T\}$. Let $\bar{\cA}$ be the class of all $(\bar{\cP}\otimes\cB(\Xi))/\cB([0,\infty))$-measurable maps $\varphi:[0,T]\times\Xi\times\bar{\Omega}\rightarrow[0,\infty)$. For $\varphi\in\bar{\cA}$, define a counting process $N^{\varphi}$ on $[0,T]\times\Xi$ by
\ce
N^{\varphi}((0,t]\times U)=\int_{(0,t]\times U}\int_{(0,\infty)}\mathbf1_{[0,\varphi(s,x)]}(r)\bar{N}(ds,dx,dr),
\de
where $t\in[0,T]$ and $U\in\cB(\Xi)$.

Throughout the small-noise analysis below, all Poisson measures are obtained from the marked Poisson random measure $\bar N$ with compensator $\bar\mu=\mu\times\lambda$. This marked measure is fixed throughout and is not rescaled by $\epsilon$. For a control $\vartheta$ the counting process $N^{\vartheta}$ defined above has compensator $\vartheta(s,x)\mu(ds,dx)$. We write $N^{\epsilon^{-1}}$ for $N^{\vartheta}$ with the constant control $\vartheta\equiv\epsilon^{-1}$, so that $N^{\epsilon^{-1}}$ has compensator $\epsilon^{-1}\mu$. Likewise $N^{\epsilon^{-1}\varphi}$ denotes $N^{\vartheta}$ with $\vartheta=\epsilon^{-1}\varphi$ and has compensator $\epsilon^{-1}\varphi(s,x)\mu(ds,dx)$. Hence $\epsilon N^{\epsilon^{-1}}$ and $\epsilon N^{\epsilon^{-1}\varphi}$ have compensators $\mu$ and $\varphi\mu$, respectively. In this notation a bar indicates a measure on the marked space $[0,T]\times\Xi\times[0,\infty)$, a tilde indicates a measure compensated with respect to its own intensity, and a superscript records the control used in the thinning construction above.

For a control $\varphi$, the compensated unmarked measure taken under the controlled intensity $\epsilon^{-1}\varphi(s,x)\mu(ds,dx)$ is
\ce
\widetilde N^{\epsilon^{-1}\varphi}(ds,dx)=N^{\epsilon^{-1}\varphi}(ds,dx)-\epsilon^{-1}\varphi(s,x)\mu(ds,dx),
\de
and $\widetilde N^{\epsilon^{-1}}=N^{\epsilon^{-1}}-\epsilon^{-1}\mu$ is the special case $\varphi\equiv1$.

Define
\ce
\cP_2=\left\{\psi=(\psi_i)_{i=1}^n;\text{each $\psi_i$ is $\bar{\cP}/\cB(\mR)$-measurable and $\int_0^T\|\psi(s)\|^2ds<\infty$ $\bar{\mP}$-a.s.}\right\},
\de
and set $\cU=\cP_2\times\bar{\cA}$. We denote by $\cU_{\mathrm{det}}$ the subset of deterministic controls. The variational rate function $d_R$ below is defined by minimizing over bounded deterministic controls, which are exactly the controls for which the variational representation and the Girsanov estimates below are available. Define $\ell:[0,\infty)\rightarrow[0,\infty)$ by
\ce
\ell(r)=r\log r-r+1,\quad r\in[0,\infty).
\de
For $\varphi\in\bar{\cA}$, define a $[0,\infty)$-valued random variable $L_T(\varphi)$ by
\ce
L_T(\varphi)(\omega)=\int_{[0,T]\times\Xi}\ell(\varphi(t,x,\omega))\mu(dt,dx),\quad\omega\in\bar{\Omega}.
\de
For $\psi\in\cP_2$ define $\tilde{L}_T(\psi)=\frac{1}{2}\int_0^T\|\psi(s)\|^2ds$ and for $(\psi,\varphi)\in\cU$, set $\bar{L}_T((\psi,\varphi))=L_T(\varphi)+\tilde{L}_T(\psi)$. For $\psi\in\cP_2$, define $W_i^{\psi}(t)=W_i(t)+\int_0^t\psi_i(s)ds$ for $t\in[0,T]$ and $i=1,\ldots,n$.

For the localization and the construction of bounded controls, we assume that $\Xi$ is locally compact and admits an increasing compact exhaustion $\{K_n\}$ with $\cup_nK_n=\Xi$ and $\nu(K_n)<\infty$. This holds for the Euclidean bottom space used in Section~\ref{sec:app}. For each $n$, set
\ce
\bar{\cA}_{b,n}&:=&\{\varphi\in\bar{\cA};\quad\text{for all}\quad(t,\bar{\omega})\in[0,T]\times\bar{\Omega},n\geq\varphi(t,x,\bar{\omega})\geq1/n,\\
&&\text{and}\quad\varphi(t,x,\bar{\omega})=1\quad\text{if}\quad x\in K_n^c\},
\de
and write $\bar{\cA}_b=\cup_{n=1}^{\infty}\bar{\cA}_{b,n}$. Denote by $\cP_2^{b,n}$ the collection of $\mR^n$-valued predictable processes $\psi$ satisfying $\|\psi(t)\|\leq n$ for all $t\in[0,T]$, almost surely, and set $\cP_2^b=\cup_{n\geq1}\cP_2^{b,n}$. The classes of bounded controls are then defined by
\ce
\cU_{b,n}=\cP_2^{b,n}\times\bar{\cA}_{b,n},\qquad
\cU_b=\cP_2^b\times\bar{\cA}_b.
\de
In the lower-bound theorem, $\cU_{\mathrm{loc}}$ is any subclass of $\cU_b\cap\cU_{\mathrm{det}}$ for which conditions {\bf (L1)} and {\bf (L2)} below hold. In the application to the jump SDEs, we take $\cU_{\mathrm{loc}}$ to be the subclass of $\cU_{\mathrm{ad}}^{\flat,\mathrm H}$, defined in \eqref{regular controlled Hormander controls}, satisfying the two nondegeneracy conditions stated in Theorem \ref{main result}. The proof of that theorem verifies {\bf (L1)} and {\bf (L2)} on this subclass.

It is worth noting that, by Lemma \ref{criterion}, if $F^{\epsilon}$ is nondegenerate, then its law has a density, which we denote by $p^{\epsilon}$.

\bt\label{lower bound}
Let $\{F^{\epsilon},0<\epsilon\leq1\}$ be a family of nondegenerate random vectors, let $\Phi$ be an $\mR^d$-valued function on $\cU$, and let $\cU_{\mathrm{loc}}$ be the localization class defined above. For a control $(\psi,\varphi)$, put
\ce
Y^{\epsilon,\psi,\varphi}:=\frac{F^{\epsilon}(W^{\epsilon^{-1/2}\psi},\epsilon N^{\epsilon^{-1}\varphi})-\Phi(\psi,\varphi)}{\sqrt\epsilon}.
\de
The Girsanov remainder associated with the change of intensity $\varphi$ is
\ce
G_T^{\epsilon}(\psi,\varphi)&:=&\sqrt{\epsilon}\int_0^T\psi(s)dW(s)
+\int_{(0,T]\times\Xi}\log(\varphi(s,x))\,
\epsilon\widetilde N^{\epsilon^{-1}\varphi}(ds,dx).
\de
Suppose that the following conditions hold.
\begin{enumerate}[{\bf (L1)}]
\item For every $(\psi,\varphi)\in\cU_{\mathrm{loc}}$ with $\det \operatorname{Cov}\big[\cN[\psi,\varphi]\big]>0$, the density of $Y^{\epsilon,\psi,\varphi}$ at zero converges to $p_{\cN[\psi,\varphi]}(0)>0$, where $\cN[\psi,\varphi]$ is a centered Gaussian vector with covariance $\operatorname{Cov}\big[\cN[\psi,\varphi]\big]$.
\item For every $(\psi,\varphi)\in\cU_{\mathrm{loc}}$, the Girsanov remainder $G_T^{\epsilon}(\psi,\varphi)$ is exponentially negligible on the $\epsilon$-scale: for every $\eta>0$,
\ce
\limsup_{\epsilon\downarrow0}\epsilon\log\mP(|G_T^{\epsilon}(\psi,\varphi)|>\eta)<0.
\de
Moreover, there are $k\in\mN$, $p>1$ and $N,C>0$ such that, with $q=p/(p-1)$,
\ce
\|\delta_0(Y^{\epsilon,\psi,\varphi})\|_{-2k,p}\leq C\epsilon^{-N},
\qquad
\|G_T^{\epsilon}(\psi,\varphi)\|_{2k,2q}\leq C\epsilon^{-N}.
\de
\end{enumerate}
Then $\liminf_{\epsilon\downarrow0}\epsilon\log p^{\epsilon}(y)\geq-d_R(y)$, where
\ce
d_R(y):=\inf\left\{\bar{L}_T(\psi,\varphi):
\begin{array}{l}
(\psi,\varphi)\in\cU_{\mathrm{loc}},\ \Phi(\psi,\varphi)=y,\\
\det \operatorname{Cov}\big[\cN[\psi,\varphi]\big]>0
\end{array}
\right\}.
\de
\et

\bt\label{upper bound}
Let $\{F^{\epsilon},0<\epsilon\leq1\}$ be a family of nondegenerate random vectors satisfying
\begin{enumerate}[{\bf (U1)}]
\item
$\sup_{0<\epsilon\leq1}\|F^{\epsilon}\|_{k,p}<\infty$ for all $k\in\mN$ and $1\leq p<\infty$.
\item
for any $1\leq p<\infty$ there exists $1\leq N_p<\infty$ such that $\|(\det\bar{\Gamma}[F^{\epsilon}])^{-1}\|_p\leq\epsilon^{-N_p}$.
\item
$\{F^{\epsilon},0<\epsilon\leq1\}$ obeys a large deviation principle on $\mR^d$ with rate function $d(y)$.
\end{enumerate}
Then
\ce
\limsup_{\epsilon\downarrow0}\epsilon\log p^{\epsilon}(y)\leq-d(y).
\de
\et

\subsection{Proof of Theorem \ref{lower bound}}

We next construct the Girsanov factors associated with the bounded-control classes $\cU_b=\cP_2^b\times\bar{\cA}_b$ introduced above. Let $\hat{\cA}_b$ be the set of all bounded $(\bar{\cP}\otimes\cB(\Xi\times[0,\infty)))/\cB(\mR)$ measurable maps $\vartheta:[0,T]\times\Xi\times[0,\infty)\times\bar{\Omega}\rightarrow\mR$, such that for some compact $K\subset\Xi\times[0,\infty)$, $\vartheta(s,x,r,\omega)=0$ whenever $(x,r)\in K^c$. For $\varphi\in\bar{\cA}_b$, define the martingale
\ce
\cE_t^\epsilon(\varphi)&:=&\exp\Biggl\{\epsilon^{-1}\Bigl(
\int_{(0,t]\times\Xi}\log\varphi(s,x)\,\epsilon N^{\epsilon^{-1}}(ds,dx)
+\int_{(0,t]\times\Xi}(1-\varphi(s,x))\,\mu(ds,dx)\Bigr)\Biggr\}.
\de
On the marked space, the first integral in the exponent may equivalently be written as
\ce
\int_{(0,t]\times\Xi\times[0,\epsilon^{-1}]}
\log\varphi(s,x)\,\epsilon \bar N(ds,dx,dr).
\de
For $\psi\in\cP_2^b$, define also the martingale
\ce
\tilde{\cE}_t^{\epsilon}(\psi):=\exp\{\epsilon^{-1/2}(\int_0^t\psi(s)dW(s)-\frac{1}{2}\epsilon^{-1/2}\int_0^t\|\psi(s)\|^2ds)\}.
\de
Finally, for $(\psi,\varphi)\in\cU_b$, let $\bar{\cE}_t^{\epsilon}(\psi,\varphi)=\cE_t^{\epsilon}(\varphi)\tilde{\cE}_t^{\epsilon}(\psi)$.

The following result is a consequence of the Meyer--Girsanov theorem (cf. \cite[Section III.8, Theorem 35]{Pr}).

\bl\label{Girsanov}
For every $(\psi,\varphi)\in\cU_b$, $\{\bar{\cE}_t^{\epsilon}(\psi,\varphi),0\leq t\leq T\}$ is an $\{\bar{\sF}_t\}$-martingale. Define a probability measure $\mQ^{\epsilon,\psi,\varphi}$ on $(\bar{\Omega},\bar{\sF})$ by
\ce
\mQ^{\epsilon,\psi,\varphi}(G)=\int_G\bar{\cE}_T^{\epsilon}(\psi,\varphi)d\bar{\mP},\quad\forall G\in\bar{\sF}.
\de
Then for any $\upsilon\in\hat{\cA}_b$,
\ce
&&\mE^{\mQ^{\epsilon,\psi,\varphi}}\Big[\int_{[0,T]\times\Xi\times[0,\infty)}\upsilon(s,x,r)\bar{N}(ds,dx,dr)\Big]\\
&=&\mE^{\mQ^{\epsilon,\psi,\varphi}}\Big[\int_{[0,T]\times\Xi\times[0,\infty)}\upsilon(s,x,r)\big[\varphi(s,x)\mathbf1_{(0,\epsilon^{-1}]}(r)+\mathbf1_{(\epsilon^{-1},\infty)}(r)\big]\bar{\mu}(ds,dx,dr)\Big].
\de
Furthermore, under $\mQ^{\epsilon,\psi,\varphi}$, the processes $\tilde{W}_i(t):=W_i(t)-\epsilon^{-1/2}\int_0^t\psi_i(s)ds$, $t\in[0,T]$, $i=1,\ldots,n$, are independent standard Brownian motions.
\el

The following direct consequence of Lemma \ref{Girsanov} is used in the proof of Theorem \ref{lower bound}. Since both the Brownian path and the Poisson measure are shifted there, we display the two noise inputs explicitly. For a Wiener--Poisson functional $F^{\epsilon}$, we write $F^{\epsilon}(W,\epsilon N^{\epsilon^{-1}})$, where the first argument is the Brownian path and the second is the Poisson random measure with compensator $\mu$ whose atoms enter $F^{\epsilon}$ with amplitude $\epsilon$. Replacing $W$ by $W^{\epsilon^{-1/2}\psi}$ and $N^{\epsilon^{-1}}$ by $N^{\epsilon^{-1}\varphi}$ then gives the functional $F^{\epsilon}(W^{\epsilon^{-1/2}\psi},\epsilon N^{\epsilon^{-1}\varphi})$ built from the controlled noises.

\bl\label{k}
For every real-valued bounded Borel-measurable function $f$ and $(\psi,\varphi)\in\cU_b$, we have
\ce
&&\mE^{\mQ^{\epsilon,\psi,\varphi}}\Big[f(F^{\epsilon}(W,\epsilon N^{\epsilon^{-1}}))\exp\big\{-\epsilon^{-1/2}\int_0^T\psi(s)d\tilde{W}(s)\\
&&-\epsilon^{-1}(\int_{(0,T]\times\Xi}\log(\varphi(s,x))\epsilon N^{\epsilon^{-1}}(ds,dx)\\
&&-\int_{(0,T]\times\Xi}\varphi(s,x)\log(\varphi(s,x))\mu(ds,dx))\big\}\Big]\\
&=&\mE\Big[f(F^{\epsilon}(W^{\epsilon^{-1/2}\psi},\epsilon N^{\epsilon^{-1}\varphi}))\exp\big\{-\epsilon^{-1/2}\int_0^T\psi(s)dW(s)\\
&&-\epsilon^{-1}\int_{(0,T]\times\Xi}\log(\varphi(s,x))\epsilon\widetilde N^{\epsilon^{-1}\varphi}(ds,dx)\big\}\Big],
\de
where $\widetilde N^{\epsilon^{-1}\varphi}$ is compensated with respect to the controlled intensity $\epsilon^{-1}\varphi\mu$, as defined above.
\el

Now we are ready to prove Theorem \ref{lower bound}.

\begin{proof}[Completion of the proof of Theorem \ref{lower bound}]
Fix $y\in\mR^d$ and $\eta>0$. The assertion is trivial if $d_R(y)=\infty$. Assume henceforth that $d_R(y)<\infty$. By the definition of $d_R(y)$ as an infimum, choose $(\psi,\varphi)\in\cU_{\mathrm{loc}}$ such that $\Phi(\psi,\varphi)=y$, $\det \operatorname{Cov}\big[\cN[\psi,\varphi]\big]>0$, and $\bar{L}_T(\psi,\varphi)\leq d_R(y)+\eta$. Lemma \ref{k} then gives
\ce
&&\mE[f(F^{\epsilon}(W,\epsilon N^{\epsilon^{-1}}))]\\
&=&\mE^{\mQ^{\epsilon,\psi,\varphi}}\Big[f(F^{\epsilon}(W,\epsilon N^{\epsilon^{-1}}))\exp\big\{-\log\frac{d\mQ^{\epsilon,\psi,\varphi}}{d\bar{\mP}}\big\}\Big]\\
&=&\mE^{\mQ^{\epsilon,\psi,\varphi}}\Big[f(F^{\epsilon}(W,\epsilon N^{\epsilon^{-1}}))\exp\big\{-\epsilon^{-1/2}(\int_0^T\psi(s)dW(s)-\epsilon^{-1/2}\frac{1}{2}\int_0^T\|\psi(s)\|^2ds)\\
&&-\epsilon^{-1}(\int_{(0,T]\times\Xi}\log(\varphi(s,x))\epsilon N^{\epsilon^{-1}}(ds,dx)\\
&&+\int_{(0,T]\times\Xi}(1-\varphi(s,x))\mu(ds,dx))\big\}\Big]\\
&=&e^{-\frac{\bar{L}_T(\psi,\varphi)}{\epsilon}}\mE^{\mQ^{\epsilon,\psi,\varphi}}\Big[f(F^{\epsilon}(W,\epsilon N^{\epsilon^{-1}}))\exp\big\{-\epsilon^{-1/2}\int_0^T\psi(s)d\tilde{W}(s)\\
&&-\epsilon^{-1}(\int_{(0,T]\times\Xi}\log(\varphi(s,x))\epsilon N^{\epsilon^{-1}}(ds,dx)\\
&&-\int_{(0,T]\times\Xi}\varphi(s,x)\log(\varphi(s,x))\mu(ds,dx))\big\}\Big]\\
&=&e^{-\frac{\bar{L}_T(\psi,\varphi)}{\epsilon}}\mE\Big[f(F^{\epsilon}(W^{\epsilon^{-1/2}\psi},\epsilon N^{\epsilon^{-1}\varphi}))\exp\big\{-\epsilon^{-1/2}\int_0^T\psi(s)dW(s)\\
&&-\epsilon^{-1}\int_{(0,T]\times\Xi}\log(\varphi(s,x))\epsilon\widetilde N^{\epsilon^{-1}\varphi}(ds,dx)\big\}\Big]\\
&=&e^{-\frac{\bar{L}_T(\psi,\varphi)}{\epsilon}}\mE\Big[f(F^{\epsilon}(W^{\epsilon^{-1/2}\psi},\epsilon N^{\epsilon^{-1}\varphi}))\exp\big\{-\frac{G_T^{\epsilon}(\psi,\varphi)}{\epsilon}\big\}\Big].
\de

Now consider a function $\chi\in\cC^{\infty}(\mR)$, $0\leq\chi\leq1$, such that $\chi(t)=0$ if $t\notin[-2\eta,2\eta]$, and $\chi(t)=1$ if $t\in[-\eta,\eta]$. Then if $f\geq0$, we have
\ce
\mE[f(F^{\epsilon}(W,\epsilon N^{\epsilon^{-1}}))]\geq e^{-\frac{\bar{L}_T(\psi,\varphi)+2\eta}{\epsilon}}\mE[\chi(G_T^{\epsilon}(\psi,\varphi))f(F^{\epsilon}(W^{\epsilon^{-1/2}\psi},\epsilon N^{\epsilon^{-1}\varphi}))].
\de
This implies that
\ce
\epsilon\log p^{\epsilon}(y)\geq-(\bar{L}_T(\psi,\varphi)+2\eta)+\epsilon\log\mE[\chi(G_T^{\epsilon}(\psi,\varphi))\delta_y(F^{\epsilon}(W^{\epsilon^{-1/2}\psi},\epsilon N^{\epsilon^{-1}\varphi}))].
\de
It remains to analyze the localized Dirac expectation. By the scaling property of the Dirac distribution,
\ce
&&\mE[\chi(G_T^{\epsilon}(\psi,\varphi))\delta_y(F^{\epsilon}(W^{\epsilon^{-1/2}\psi},\epsilon N^{\epsilon^{-1}\varphi}))]\\
&=&\epsilon^{-d/2}\mE[\chi(G_T^{\epsilon}(\psi,\varphi))\delta_0(Y^{\epsilon,\psi,\varphi})].
\de
The prefactor $\epsilon^{-d/2}$ satisfies $\epsilon\log(\epsilon^{-d/2})\to0$ and therefore does not affect the logarithmic asymptotics. Write
\ce
\mE[\chi(G_T^{\epsilon}(\psi,\varphi))\delta_0(Y^{\epsilon,\psi,\varphi})]
=p_{Y_{\psi,\varphi}^{\epsilon}}(0)
-\mE[(1-\chi(G_T^{\epsilon}(\psi,\varphi)))\delta_0(Y^{\epsilon,\psi,\varphi})].
\de
Choose $q$ conjugate to the exponent $p$ in {\bf (L2)}. Every derivative $\cD^j(1-\chi(G_T^{\epsilon}(\psi,\varphi)))$, $0\leq j\leq2k$, is supported in $\{|G_T^{\epsilon}(\psi,\varphi)|\geq\eta\}$. Indeed, this is immediate for $j=0$, while for $j\geq1$ the chain rule produces only derivatives $\chi^{(\ell)}(G_T^{\epsilon}(\psi,\varphi))$ with $\ell\geq1$, all of which vanish on $\{|G_T^{\epsilon}(\psi,\varphi)|<\eta\}$. The chain rule, the H\"{o}lder inequality and the Sobolev bound in {\bf (L2)} therefore give, after enlarging $N$,
\ce
\|1-\chi(G_T^{\epsilon}(\psi,\varphi))\|_{2k,q}
\leq C\epsilon^{-N}\mP(|G_T^{\epsilon}(\psi,\varphi)|>\eta)^{1/(2q)}.
\de
The duality pairing between $\mD^{-2k,p}$ and $\mD^{2k,q}$ consequently yields
\ce
\left|\mE[(1-\chi(G_T^{\epsilon}(\psi,\varphi)))\delta_0(Y^{\epsilon,\psi,\varphi})]\right|
&\leq&\|\delta_0(Y^{\epsilon,\psi,\varphi})\|_{-2k,p}
\|1-\chi(G_T^{\epsilon}(\psi,\varphi))\|_{2k,q}\\
&\leq&C\epsilon^{-2N}\mP(|G_T^{\epsilon}(\psi,\varphi)|>\eta)^{1/(2q)} .
\de
The exponential tail estimate in {\bf (L2)} dominates the fixed polynomial prefactor, so this term tends to zero. Hence the displayed expectation converges to $p_{\cN[\psi,\varphi]}(0)>0$ by {\bf (L1)}, and therefore
\ce
\lim_{\epsilon\downarrow0}\epsilon\log\mE[\chi(G_T^{\epsilon}(\psi,\varphi))\delta_y(F^{\epsilon}(W^{\epsilon^{-1/2}\psi},\epsilon N^{\epsilon^{-1}\varphi}))]=0.
\de
Taking logarithmic limits and then letting $\eta\downarrow0$ completes the proof.
\end{proof}

\subsection{Proof of Theorem \ref{upper bound}}

\begin{proof}
Fix a point $y\in\mR^d$ and consider a function $\chi\in\cC_c^{\infty}(\mR^d)$, $0\leq\chi\leq1$, such that $\chi$ is equal to one in a neighborhood of $y$. Then the density of $F^{\epsilon}$ at $y$ is given by
\ce
p^{\epsilon}(y)=\mE[\chi(F^{\epsilon})\delta_y(F^{\epsilon})].
\de
By Lemma \ref{criterion}, we have, with $\mathbf1_{\{F^\epsilon>y\}}:=\prod_{i=1}^d\mathbf1_{\{F_i^\epsilon>y_i\}}$,
\ce
\mE[\chi(F^{\epsilon})\delta_y(F^{\epsilon})]&=&\mE[\mathbf1_{\{F^\epsilon>y\}}H_{(1,2,\cdots,d)}(F^{\epsilon},\chi(F^{\epsilon}))]\\
&\leq&\mE[|H_{(1,2,\cdots,d)}(F^{\epsilon},\chi(F^{\epsilon}))|]\\
&=&\mE[|H_{(1,2,\cdots,d)}(F^{\epsilon},\chi(F^{\epsilon}))|\mathbf1_{\{F^{\epsilon}\in \operatorname{supp}\chi\}}]\\
&\leq&\big(\mP(F^{\epsilon}\in\operatorname{supp}\chi)\big)^{1/q}\|H_{(1,2,\cdots,d)}(F^{\epsilon},\chi(F^{\epsilon}))\|_p,
\de
where $1/p+1/q=1$. The nondegeneracy estimate gives
\ce
\|H_{(1,2,\cdots,d)}(F^{\epsilon},\chi(F^{\epsilon}))\|_p\leq C\|(\det\bar{\Gamma}[F^{\epsilon}])^{-1}\|_k^{n_1}\|F^{\epsilon}\|_{d,b}^{n_2}\|\chi(F^{\epsilon})\|_{d',b'},
\de
and hence conditions {\bf (U1)} and {\bf (U2)} imply that
\ce
\lim_{\epsilon\downarrow0}\epsilon\log\|H_{(1,2,\cdots,d)}(F^{\epsilon},\chi(F^{\epsilon}))\|_p=0.
\de
Consequently,
\ce
\limsup_{\epsilon\downarrow0}\epsilon\log p^{\epsilon}(y)\leq\frac1q\limsup_{\epsilon\downarrow0}\epsilon\log\mP(F^{\epsilon}\in\operatorname{supp}\chi)
\leq-\frac1q\inf_{z\in\operatorname{supp}\chi}d(z),
\de
where the last step uses the large deviation upper bound for the closed set $\operatorname{supp}\chi$. Since the bound holds for every fixed $q>1$, we may first let $q\downarrow1$, which gives $\limsup_{\epsilon\downarrow0}\epsilon\log p^{\epsilon}(y)\leq-\inf_{z\in\operatorname{supp}\chi}d(z)$, and then shrink the support of $\chi$ to arbitrarily small neighborhoods of $y$. By the lower semicontinuity of $d$ this yields
\ce
\limsup_{\epsilon\downarrow0}\epsilon\log p^{\epsilon}(y)\leq-d(y).
\de
Therefore the proof is complete.
\end{proof}

\section{An application}\label{sec:app}

We now apply Theorems \ref{lower bound} and \ref{upper bound} to SDEs driven by multiplicative L\'{e}vy noise. Throughout this section, $(\Xi,\cG,\nu)=(\cO,\cB(\cO),\kappa(u)du)$. We first introduce the required notation and assumptions.

\subsection{Notions and assumptions}
Let
\ce
A_k^{\epsilon}(z)=\sqrt{\epsilon}\sigma_k(z)
\de
and
\ce
A_0^{\epsilon}(z)=b(z)-\frac{1}{2}\sum_{k=1}^n(A_k^{\epsilon}\nabla A_k^{\epsilon})(z).
\de
We set
\ce
\tilde{\gamma}(z)=(\partial_{u_j}\gamma^i(z,u)|_{u=0})_{d\times m}.
\de
For the matrix-valued function $\tilde{\gamma}(z)$, we define the vector fields
\ce
\tilde{A}_j^{\epsilon}(z)&=&\epsilon\tilde{\gamma}_{\cdot,j}(z),\quad j=1,\cdots,m.
\de
We define the linear operator $\cL_{\delta}^{\epsilon}$ on the space of smooth polynomially growing vector fields by
\be\label{vector fields}
\cL_{\delta}^{\epsilon} V(\cdot)&=&[A_0^{\epsilon}(\cdot),V(\cdot)]+\frac{1}{2}\sum_{k=1}^n[A_k^{\epsilon}(\cdot),[A_k^{\epsilon}(\cdot),V]]\no\\
&&+\int_{|u|\leq\delta}([\nabla\phi_u^{\epsilon}(\cdot)]^{-1}V(\phi_u^{\epsilon}(\cdot))-V(\cdot)-\epsilon[\gamma(\cdot,u),V(\cdot)])\epsilon^{-1}\nu(du),
\ee
where $\phi_u^{\epsilon}(z):=z+\epsilon\gamma(z,u)$ and $[V_1,V_2]$ denotes the Lie bracket of the vector fields $V_1$ and $V_2$. These expressions are well defined. Indeed, for $V\in\cC_p^{\infty}(\mR^d)$, Assumptions {\bf (I)} and $\mathbf{(C_{\infty})}$ imply that there exists $n\in\mN$ such that, for all $0\leq|u|\leq1$,
\be\label{order estimate}
|[\nabla\phi_u^{\epsilon}(z)]^{-1}V(\phi_u^{\epsilon}(z))-V(z)|&\leq&C\epsilon(1+|z|^n)|u|,\no\\
|[\nabla\phi_u^{\epsilon}(z)]^{-1}V(\phi_u^{\epsilon}(z))-V(z)-\epsilon[\gamma(z,u),V(z)]|&\leq&C\epsilon^2(1+|z|^n)|u|^2,\no\\
|\cL_{\delta}^{\epsilon}V(z)|&\leq&C(1+|z|^n),\no\\
|V(z)|&\leq&C(1+|z|^n).
\ee

Now we introduce the following sets of vector fields:
\ce
\Sigma_0&=&\{A_1^{\epsilon}(\cdot),\cdots,A_n^{\epsilon}(\cdot),\tilde{A}_1^{\epsilon}(\cdot),\cdots,\tilde{A}_m^{\epsilon}(\cdot)\}\\
&\vdots&\\
\Sigma_i&=&\{[A_0^{\epsilon}(\cdot),V(\cdot)]+\frac{1}{2}\sum_{k=1}^n[A_k^{\epsilon}(\cdot),[A_k^{\epsilon}(\cdot),V]],[A_k^{\epsilon}(\cdot),V(\cdot)],[\tilde{A}_j^{\epsilon}(\cdot),V(\cdot)];\\
&&k=1,\cdots,n,j=1,\cdots,m,V(\cdot)\in\Sigma_{i-1}\}
\de
and
\be\label{vector fields sequence}
\Sigma_{\delta,0}&=&\Sigma_0\no\\
&\vdots&\no\\
\Sigma_{\delta,i}&=&\{\cL_{\delta}^{\epsilon}V(\cdot),[A_k^{\epsilon}(\cdot),V(\cdot)],[\tilde{A}_j^{\epsilon}(\cdot),V(\cdot)];\no\\
&&k=1,\cdots,n,j=1,\cdots,m,V(\cdot)\in\Sigma_{\delta,i-1}\}.
\ee
Each field produced by these recursions carries a deterministic power of $\epsilon$. To track these powers, let $\Sigma_i^{\mathrm n}$ and $\Sigma_{\delta,i}^{\mathrm n}$ be obtained by replacing $A_k^\epsilon$ and $\tilde A_j^\epsilon$ by $\sigma_k$ and $\tilde\gamma_{\cdot,j}$, respectively, at every step of the recursions, while retaining $A_0^\epsilon$ in the drift. Since $\cL_\delta^\epsilon$ is linear, every $V\in\Sigma_{\delta,i}$ has a normalized counterpart $V^{\mathrm n}\in\Sigma_{\delta,i}^{\mathrm n}$ such that $V=\epsilon^{\kappa(V)}V^{\mathrm n}$ for some $\kappa(V)\in[0,\infty)$. The exponent is finite on each finite family, although it need not be bounded by the iteration level $i$. Assumption {\bf (H)} below is stated for the normalized families, and the Norris iteration of Section~\ref{sec:precise} is carried out on the same families, the powers of $\epsilon$ being tracked separately through $\kappa(V)$.

For any $\delta\in(0,1)$, set $\Psi(\delta)=\int_{|u|\leq\delta}|u|^2\nu(du)$ and
\ce
P_{\delta}=(\frac{\int_{|u|\leq\delta}u_iu_j\nu(du)}{\Psi(\delta)})_{m\times m}.
\de

We now state the assumptions, following the notation of \cite{RZ2}, except that we add a Brownian term to the small jumps considered there.

\ba[${\bf L}_k$]
The measure has the form $\nu(du)=\kappa(u)\,du$ and satisfies the following conditions.
\begin{enumerate}
\item $\nu(\cO)=+\infty$.
\item There exists a nonnegative symmetric Borel function $\zeta$ on $\cO$, positive on a deleted neighborhood of the origin, such that $\zeta$ is bounded on every compact subset of $\cO$.
\item $\kappa>0$ on $\cO$ and is locally bounded there.
\item $\kappa,\zeta\in\cC^k(\cO)$.
\item For every $p\geq1$,
\ce
\int_{\cO}\left(|\zeta(u)|^p+|\nabla\zeta(u)|^p+|\zeta(u)\nabla\log\kappa(u)|^p\right)\nu(du)<\infty.
\de
\end{enumerate}
We write $({\bf L}_{\infty})$ when these conditions hold for every $k\in\mN$.
\ea

\ba[{\bf I}]
\begin{enumerate}
\item The measure $\nu$ is symmetric.
\item For some $\alpha\in(0,2)$,
\be\label{inverse}
\lim_{\delta\downarrow0}\delta^{\alpha-2}\Psi(\delta)=:\rho>0.
\ee
\item The family $\{P_{\delta}:\delta\in(0,1)\}$ is uniformly positive definite.
\item The function $\zeta$ is nonnegative and smooth, and satisfies
\ce
\zeta(u)=
\begin{cases}
|u|^3,&|u|\leq\dfrac14,\\[4pt]
0,&|u|>\dfrac12 .
\end{cases}
\de
\item For all $z\in\mR^d$ and $u\in\cO$, $\gamma(z,-u)=-\gamma(z,u)$.
\end{enumerate}
\ea

\br
If $\nu(du)=|u|^{-m-\alpha}du$, then conditions (1)--(3) in Assumption {\bf (I)} are satisfied. A simple sufficient condition for general L\'{e}vy measures, which makes Assumption {\bf (I)}(3) easier to verify, is given in \cite{RZ2}.
\er

\ba[${\bf C}_k$]
The coefficients satisfy the following conditions.
\begin{enumerate}
\item $b\in\cC^k(\mR^d;\mR^d)$, $|b(z)|\leq C(1+|z|)^{\lambda_0}$ for some $\lambda_0\geq0$, and
\ce
\sup_{z\in\mR^d}|\nabla^{\alpha}b(z)|\leq C,
\qquad 1\leq|\alpha|\leq k.
\de
\item $\sigma\in\cC^k(\mR^d;\mR^{d\times n})$ and
\ce
\sup_{z\in\mR^d}|\nabla^{\alpha}\sigma(z)|\leq C,
\qquad 0\leq|\alpha|\leq k.
\de
\item The jump coefficient satisfies $\gamma\in\cC^k(\mR^d\times\cO;\mR^d)$ and
\ce
\sup_{z\in\mR^d}|\nabla_z^{\alpha}\nabla_u^{\beta}\gamma(z,u)|
\leq C|u|^{1-|\beta|},
\qquad 0\leq|\alpha|\leq k,\quad |\beta|=0,1.
\de
Moreover, $\nabla_z\phi_u^{\epsilon}(z)$ is invertible for every $z,u$ and $\epsilon\in(0,1]$, and
\ce
\sup_{z\in\mR^d,\ \epsilon\in(0,1]}|(\nabla_z\phi_u^{\epsilon}(z))^{-1}\gamma(z,u)|
\in\bigcap_{p\geq2}L^p(\cO,\nu).
\de
\end{enumerate}
We write $({\bf C}_{k+2})$ when $({\bf C}_k)$ holds with $k$ replaced by $k+2$, and $({\bf C}_{\infty})$ when $({\bf C}_k)$ holds for every $k\in\mN$.
\ea

For the nondegeneracy estimates, we impose the following uniform local H\"{o}rmander condition on the normalized field families.

\ba[{\bf H}]
There exists $i_0\in\mN_0$ such that, for every $\epsilon\in(0,1]$ and $z\in\mR^d$,
\ce
\operatorname{span}\{V(z):V\in\Sigma_i^{\mathrm n},\ 0\leq i\leq i_0\}=\mR^d.
\de
Moreover, for every $N\geq1$ there is a constant $\varsigma_N>0$, independent of $\epsilon$, such that
\ce
\inf_{|z|\leq N}\inf_{|v|=1}\sum_{i=0}^{i_0}\sum_{V\in\Sigma_i^{\mathrm n}}|v^*V(z)|^2\geq\varsigma_N.
\de
We also assume the quantitative growth condition
\be\label{quantitative Hormander growth}
\varsigma_N\geq c_HN^{-\ell_H},\qquad N\geq1,
\ee
for some constants $c_H>0$ and $\ell_H\geq0$ independent of $N$ and $\epsilon$.
\ea

\br
On each fixed compact ball, the existence of $\varsigma_N>0$ already follows from the preceding local uniform H\"{o}rmander condition and compactness. Thus \eqref{quantitative Hormander growth} is an additional condition only on the possible degeneration at infinity, with $\ell_H=0$ giving a uniform global lower bound and $\ell_H>0$ allowing the lower bound to decay polynomially as $N\to\infty$. This polynomial control is needed only when the localization radius is sent to infinity. In the large-jump argument of Lemma \ref{modify Malliavin covariance matrix}, the Laplace functional is localized on the event where the flow, its inverse and the restart points are bounded by $R$, and then $R=\lambda^\kappa$ is chosen to grow with the Laplace parameter $\lambda$. On that event the effective Laplace parameter is at least $R^{-4}\lambda$, so the fixed-cutoff estimate \eqref{fixed cutoff Laplace} has to be applied on the ball $|z|\leq R$ with $\varsigma_R$ in place of a fixed $\varsigma_N$. Condition \eqref{quantitative Hormander growth} makes the corresponding smallness condition solvable uniformly in $\lambda$, which yields \eqref{quantitative covariance localization} and keeps the error terms bounded as $R=\lambda^\kappa\to\infty$.
\er

Set
\ce
L:=\cC_c^{\infty}(\cO)\quad\text{and}\quad\kappa^{\epsilon}(u):=\epsilon^{-1-m}\kappa(u).
\de
Then the bilinear form (the factor $\epsilon^{-1-m}$ is produced by the change of variables $u\mapsto\epsilon u$ in $\mR^m$)
\ce
e(p,q)&=&\frac{1}{2}\sum_{i=1}^m\int_{\cO}\zeta(\epsilon u)\partial_ip(\epsilon u)\partial_iq(\epsilon u)\epsilon^{-1}\kappa(\epsilon u)du\\
&=&\frac{1}{2}\sum_{i=1}^m\int_{\cO}\zeta(u)\partial_ip(u)\partial_iq(u)\kappa^{\epsilon}(u)du,\quad\forall p,q\in L
\de
is closable and its closure, which will be denoted by $(\mathbf{d},e)$, is a local symmetric Dirichlet form on $L^2(\kappa^{\epsilon}(u)du)$ which admits a carr\'{e} du champ operator $\gamma$ given by
\ce
\quad\gamma[p,q]=\sum_{i=1}^m\zeta\partial_ip\partial_iq,\quad\forall p,q\in\mathbf{d}.
\de
Moreover, it satisfies Assumption \ref{assumption}.

Since
\ce
\gamma[\psi](u)=\zeta(u)\sum_{i=1}^m(\partial_i\psi(u))^2,\quad\forall \psi\in\cC_c^{\infty}(\cO),
\de
and the identity map $j$ belongs to $\mathbf{d}$, we have $\gamma[j,j^*](u)=\zeta(u)I$. Therefore,
\ce
j^{\flat}(u,r)=\zeta^{1/2}(u)\xi(r).
\de
Here
\ce
\xi=
\left(\begin{array}{c}
\xi_1(r) \\
\xi_2(r) \\
\vdots \\
\xi_m(r)
\end{array}\right),
\de
where $\xi_i\in L^2(\rho)$, $i=1,2,\cdots,m$, satisfy
\ce
\int_R\xi_i(r)\rho(dr)=0
\de
and
\ce
\int_R\xi_i(r)\xi_j(r)\rho(dr)=\delta_{ij}
\de
for all $i,j=1,\cdots,m$. Consequently,
\be\label{gradient bottom}
\psi^{\flat}(u,r)=\zeta^{1/2}(u)\sum_{i=1}^m\partial_i\psi(u)\xi_i(r),
\ee
and for any $U(u,r)\in L^2(\nu\times \rho)$ which is $\cC^1$ in the first variable,
\be\label{divergence bottom}
[\delta_\flat U](u)&=&-\int_R[\theta(u,r)U(u,r)+U^{\flat}(u,r)]\rho(dr)\no\\
&=&-\int_R[\theta(u,r)U(u,r)+\zeta^{1/2}(u)\sum_{i=1}^m\partial_iU(u,r)\xi_i(r)]\rho(dr),
\ee
where
\be\label{theta}
\theta(u,r)&=&\sum_{i=1}^m\frac{\partial_i(\kappa^{\epsilon}(u)\zeta^{1/2}(u))}{\kappa^{\epsilon}(u)}\xi_i(r)\no\\
&=&\sum_{i=1}^m(\partial_i\log\kappa^{\epsilon}(u)\zeta^{1/2}(u)+\frac12\zeta^{-1/2}(u)\partial_i\zeta(u))\xi_i(r).
\ee

We denote by $\cH_{\mD}$ the space of real-valued processes which belong to $L^2(\mR^+;\mD)$, and $\cH_{\mD^{k,p},\cP}$ the space of predictable processes which belong to $L^2(\mR^+;\mD^{k,p})$. In a natural way, we set
\ce
\cH_{\mD^{k,\infty},\cP}:=\bigcap_{p\geq1}\cH_{\mD^{k,p},\cP}
\de
and
\ce
\cH_{\mD^{\infty},\cP}:=\bigcap_{k\in\mN}\cH_{\mD^{k,\infty},\cP}.
\de
We also denote by $\cH_{\mD}^d$, $\cH_{\mD^{k,p},\cP}^d$, $\cH_{\mD^{k,\infty},\cP}^d$ and $\cH_{\mD^\infty,\cP}^d$ the spaces of $\mR^d$-valued processes each of whose coordinates belongs, respectively, to $\cH_{\mD}$, $\cH_{\mD^{k,p},\cP}$, $\cH_{\mD^{k,\infty},\cP}$ and $\cH_{\mD^\infty,\cP}$. Each space is equipped with the standard product topology. The same notation without $\cP$ denotes the corresponding space without the predictability requirement.

We consider the following small-noise perturbation of Eq. (\ref{SDE}):

\be\label{perturbation}
\begin{cases}
dX^{\epsilon}(t,x)=b(X^{\epsilon}(t,x))dt+\sqrt{\epsilon}\sigma_k(X^{\epsilon}(t,x))dW^k(t)\\
\quad\quad\quad\quad\quad+\int_{\cO}\gamma(X^{\epsilon}(t-,x),u)(\epsilon N^{\epsilon^{-1}}(dt,du)-\mu(dt,du)),\\
X^{\epsilon}(0,x)=x\in\mR^d.
\end{cases}
\ee

The next theorem records the well-posedness and Malliavin differentiability of the solution to Eq. (\ref{perturbation}). It also establishes the existence and smoothness of the density, and the quantitative estimates that follow are of independent interest. The existence and uniqueness statement is proved in \cite{BD4}, the density statement follows by adapting the argument in \cite[Theorem 3.6]{RZ2}, and the Sobolev bounds follow from the uniform estimates in {\bf Part I} of the proof of Lemma \ref{CLT solution}. Detailed proofs of the density estimates and the bounds of Sobolev norm are given in Appendix \ref{sec:appendix} for completeness.

\bt\label{smoothness}
\begin{enumerate}
\item
Under the assumptions ($\mathbf{L}_\infty$), {\bf (I)} and ($\mathbf{C_{\infty}}$), there exists a unique solution $\{X^{\epsilon}(t,x);t>0,\epsilon\in(0,1]\}$ to Eq. (\ref{perturbation}), which belongs to $\cH_{\mD^{\infty}}^d$.
\item
Moreover, assume ($\mathbf{L}_\infty$), {\bf (I)}, $\mathbf{(C_{\infty})}$ and {\bf (H)}. For any $t\in(0,T]$, $x\in\mR^d$ and $\epsilon\in(0,1]$, the law of $X^{\epsilon}(t,x)$ admits a density $p^{\epsilon}(t,x,y)$. The density is smooth on $(0,\infty)\times\mR^d\times\mR^d$, with bounded derivatives on every time interval bounded away from zero.

Furthermore, for each fixed $k\in\mN$, there exist positive exponents $\gamma_1,\ldots,\gamma_8$, positive integers $N_{k,1},N_{k,2}$, constants $C,c_1,c_2,c_3,c_4>0$ and $\delta_*\in(0,1]$, all independent of $\epsilon$, such that the following estimates hold for every $t>0$, $x\in\mR^d$ and $y\in\mR^d$ for which the right-hand sides are defined:
\ce
\max_{0\leq r+|\alpha|\leq k}|\nabla_t^r\nabla_x^{\alpha}p^{\epsilon}(t,x,x)|
\leq C\epsilon^{-N_{k,1}}\frac{(1+|x|)^{\gamma_1}}{(t\wedge1)^{\gamma_2}}
\de
and
\ce
\begin{cases}
\max_{0\leq r+|\alpha+\beta|\leq k}|(1+|y-x|^2)^{k/2}\nabla_t^r\nabla_x^{\alpha}\nabla_y^{\beta}p^{\epsilon}(t,x,y)|\leq C\epsilon^{-N_{k,2}}\frac{(1+|x|)^{\gamma_3}t^{\gamma_4}}{|y-x|^{\gamma_5}},&\lambda_0\neq0,\\
\max_{0\leq r+|\alpha+\beta|\leq k}|(1+|y-x|^2)^{k/2}\nabla_t^r\nabla_x^{\alpha}
\nabla_y^{\beta}p^{\epsilon}(t,x,y)|\\
\leq C\epsilon^{-N_{k,2}}\frac{(1+|x|)^{\gamma_6}|y-x|^{-\gamma_8}((c_1\exp\{c_2\sqrt{|y-x|}-\frac{(c_3|y-x|)\wedge(c_4|y-x|^{3/2})}{\sqrt{t}}\})\wedge1)}{(t\wedge1)^{\gamma_7}},&\lambda_0=0 .
\end{cases}
\de
The diagonal estimate holds for all $(t,x)\in(0,T]\times\mR^d$. The off-diagonal estimate holds for $y\neq x$ without any additional restriction on $\epsilon$ when $\lambda_0\neq0$. When $\lambda_0=0$, it requires $0<\epsilon\leq\delta_*\sqrt{t}$. For each fixed $t>0$, this restriction holds for all sufficiently small $\epsilon$. The polynomial factors in $\epsilon^{-1}$ arise from the polynomial moment estimates for the inverse of the Malliavin covariance matrix and do not affect the logarithmic small-noise asymptotics.
\item
For every $k\in\mN$, $p\geq1$ and every compact $K\subset\mR^d$,
\ce
\sup_{0<\epsilon\leq1}\sup_{x\in K}\sup_{t\in[0,T]}\|X^{\epsilon}(t,x)\|_{k,p}<\infty .
\de
\end{enumerate}
\et

For the application we restrict attention to deterministic admissible controls. A control $(\psi,\varphi)$ determines a deterministic controlled path $X^{\psi,\varphi}(t,x)$ through the following equation on $[0,T]$:
\be\label{MDE}
\begin{cases}
dX^{\psi,\varphi}(t,x)=b(X^{\psi,\varphi}(t,x))dt+\sigma(X^{\psi,\varphi}(t,x))\psi(t)dt\\
\quad\quad\quad\quad\quad\quad+\int_{\cO}\gamma(X^{\psi,\varphi}(t,x),u)(\varphi(t,u)-1)\mu(dt,du),\\
X^{\psi,\varphi}(0,x)=x\in\mR^d.
\end{cases}
\ee

\bd\label{admissible controls}
A pair $(\psi,\varphi)$ is called an admissible control, denoted by $(\psi,\varphi)\in\cU_{\mathrm{ad}}$, if all of the following conditions hold.
\begin{enumerate}
\item $(\psi,\varphi)\in\cU_b\cap\cU_{\mathrm{det}}$ and it has finite action, $\bar L_T(\psi,\varphi)<\infty$.
\item Eq. \eqref{MDE} has a unique solution.
\item this solution satisfies
\ce
&&\int_0^T\int_{\cO}\big(|\gamma(X^{\psi,\varphi}(s,x),u)|\,|\varphi(s,u)-1|\\
&&\qquad\quad+\|\nabla_z\gamma(X^{\psi,\varphi}(s,x),u)\|\,|\varphi(s,u)-1|\\
&&\qquad\qquad+|\gamma(X^{\psi,\varphi}(s,x),u)|^2\varphi(s,u)\big)\nu(du)ds<\infty .
\de
\end{enumerate}
\ed
\br\label{admissibility integrability}
The three integrability requirements in Definition \ref{admissible controls}(3) have the following roles. First,
\ce
&&\int_0^T\left|\int_{\cO}\gamma(X^{\psi,\varphi}(s,x),u)
(\varphi(s,u)-1)\nu(du)\right|ds\\
&\leq&\int_0^T\int_{\cO}|\gamma(X^{\psi,\varphi}(s,x),u)|
|\varphi(s,u)-1|\nu(du)ds<\infty .
\de
Hence every integral in
\ce
X^{\psi,\varphi}(t,x)&=&x+\int_0^t b(X^{\psi,\varphi}(s,x))ds
+\int_0^t\sigma(X^{\psi,\varphi}(s,x))\psi(s)ds\\
&&+\int_0^t\int_{\cO}\gamma(X^{\psi,\varphi}(s,x),u)
(\varphi(s,u)-1)\nu(du)ds
\de
is well defined, which gives the integral form of Eq. \eqref{MDE}.

Second, put
\ce
A^{\psi,\varphi}(s,x)&:=&\nabla b(X^{\psi,\varphi}(s,x))
+\sum_{k=1}^n\nabla\sigma_k(X^{\psi,\varphi}(s,x))\psi_k(s)\\
&&+\int_{\cO}\nabla_z\gamma(X^{\psi,\varphi}(s,x),u)
(\varphi(s,u)-1)\nu(du).
\de
The integrability requirement on $\nabla_z\gamma$ gives
\ce
\int_0^T\int_{\cO}\|\nabla_z\gamma(X^{\psi,\varphi}(s,x),u)\|
|\varphi(s,u)-1|\nu(du)ds<\infty .
\de
Together with the boundedness of $\nabla b$, $\nabla\sigma_k$ and $\psi$, this yields
\ce
\int_0^T\|A^{\psi,\varphi}(s,x)\|ds<\infty .
\de
Consequently, the matrix equations
\ce
dJ^{\psi,\varphi}(s,x)=A^{\psi,\varphi}(s,x)J^{\psi,\varphi}(s,x)ds,
\qquad J^{\psi,\varphi}(0,x)=I,
\de
and
\ce
dK^{\psi,\varphi}(s,x)=-K^{\psi,\varphi}(s,x)A^{\psi,\varphi}(s,x)ds,
\qquad K^{\psi,\varphi}(0,x)=I
\de
have unique solutions, with $K^{\psi,\varphi}(s,x)=J^{\psi,\varphi}(s,x)^{-1}$. These are the equations used in the variation-of-constants formula in Section~\ref{sec:cov}.

Third, for $t\in[0,T]$, define
\ce
M_t^{\epsilon,\psi,\varphi}:=\sqrt{\epsilon}\int_0^t\int_{\cO}
\gamma(X^{\psi,\varphi}(s,x),u)
\left(N^{\epsilon^{-1}\varphi}(ds,du)
-\epsilon^{-1}\varphi(s,u)\nu(du)ds\right).
\de
Its predictable quadratic variation is
\ce
\langle M^{\epsilon,\psi,\varphi}\rangle_t
=\int_0^t\int_{\cO}\gamma(X^{\psi,\varphi}(s,x),u)
\gamma(X^{\psi,\varphi}(s,x),u)^*\varphi(s,u)\nu(du)ds,
\de
and hence
\be\label{controlled jump quadratic variation}
\mE[|M_t^{\epsilon,\psi,\varphi}|^2]
=\int_0^t\int_{\cO}|\gamma(X^{\psi,\varphi}(s,x),u)|^2
\varphi(s,u)\nu(du)ds<\infty .
\ee
Thus $M^{\epsilon,\psi,\varphi}$ is a square-integrable martingale. Moreover, its Gaussian limit is
\ce
\int_0^t\tilde\sigma(X^{\psi,\varphi}(s,x))d\tilde W(s),
\de
where
\ce
\tilde\sigma(X^{\psi,\varphi}(s,x))
\tilde\sigma(X^{\psi,\varphi}(s,x))^*
=\int_{\cO}\gamma(X^{\psi,\varphi}(s,x),u)
\gamma(X^{\psi,\varphi}(s,x),u)^*\varphi(s,u)\nu(du).
\de
Consequently, the covariance matrix in Eq. \eqref{controlled Gaussian} is given by
\ce
&&\operatorname{Cov}[Z^{\psi,\varphi}(t,x)]\\
&=&J^{\psi,\varphi}(t,x)\biggl(\int_0^tK^{\psi,\varphi}(s,x)
\Big\{\sigma(X^{\psi,\varphi}(s,x))\sigma(X^{\psi,\varphi}(s,x))^*
\\
&&+\int_{\cO}\gamma(X^{\psi,\varphi}(s,x),u)
\gamma(X^{\psi,\varphi}(s,x),u)^*\varphi(s,u)\nu(du)\Big\}
K^{\psi,\varphi}(s,x)^*ds\biggr)J^{\psi,\varphi}(t,x)^*,
\de
which is finite by the preceding estimates. These requirements concern integrability along the fixed path $X^{\psi,\varphi}$ and do not follow from boundedness of the controls alone.
\er

For the Sobolev localization in {\bf (L2)}, define
\be\label{regular controls}
\cU_{\mathrm{ad}}^{\flat}
&:=&\Big\{(\psi,\varphi)\in\cU_{\mathrm{ad}}:
(\log\varphi)(s,\cdot)\in\mathbf d^\infty\ \text{for a.e. }s,\no\\
&&\quad (\log\varphi)^{j\flat}\in
L^1(\varphi\mu\otimes\rho^{\odot j})\cap L^q(\varphi\mu\otimes\rho^{\odot j}),
\quad j\geq0,\ q\geq2\Big\}.
\ee
Here $(\log\varphi)^{0\flat}=\log\varphi$, and $\rho^{\odot0}$ denotes the trivial one-point measure. This regularity is used only in the Sobolev estimate of the Girsanov remainder.

To establish the polynomial nondegeneracy estimates for the controlled SDE \eqref{controlled SDE}, we need a H\"{o}rmander condition formulated in terms of the coefficients of that equation. This condition cannot, in general, be deduced from the original assumption {\bf (H)}. Indeed, changing the drift and the jump intensity modifies the coefficients governing the controlled equation, so assumption {\bf (H)} for the original equation need not remain valid for the resulting controlled equation. For a fixed control $(\psi,\varphi)$, let $\Sigma_i^{\mathrm n,\psi,\varphi}(s)$ be the normalized field families obtained from the recursion defining $\Sigma_i^{\mathrm n}$ after replacing $A_0^\epsilon(z)$ by
\ce
A_0^{\epsilon,\psi,\varphi}(s,z)
:=A_0^\epsilon(z)+\sigma(z)\psi(s)
+\int_{\cO}\gamma(z,u)(\varphi(s,u)-1)\nu(du).
\de
The diffusion and jump vector fields in the recursion are unchanged. We define
\be\label{controlled Hormander controls}
\cU_{\mathrm{ad}}^{\mathrm H}
&:=&\Big\{(\psi,\varphi)\in\cU_{\mathrm{ad}}:\ \text{there are }c_{\psi,\varphi}>0
\text{ and }\ell_{\psi,\varphi}\geq0\text{ such that}\no\\
&&\quad \inf_{\epsilon\in(0,1]}\inf_{s\in[0,T]}\inf_{|z|\leq N}\inf_{|v|=1}
\sum_{i=0}^{i_0}\sum_{V\in\Sigma_i^{\mathrm n,\psi,\varphi}(s)}
|v^*V(s,z)|^2\no\\
&&\qquad\geq c_{\psi,\varphi}N^{-\ell_{\psi,\varphi}}
\text{ for every }N\geq1\Big\}.
\ee
This is the quantitative controlled H\"{o}rmander condition used in the Norris iteration. We also write
\be\label{regular controlled Hormander controls}
\cU_{\mathrm{ad}}^{\flat,\mathrm H}
:=\cU_{\mathrm{ad}}^{\flat}\cap\cU_{\mathrm{ad}}^{\mathrm H}.
\ee

For $f\in\cD([0,T];\mR^d)$, define
\ce
I_0^T(f)=\inf\{\bar{L}_T(\psi,\varphi):(\psi,\varphi)\in\cU_{\mathrm{ad}},\ X^{\psi,\varphi}=f\}.
\de
Here $\cD([0,T];\mR^d)$ denotes the space of c\`{a}dl\`{a}g $\mR^d$-valued paths on $[0,T]$, equipped with the Skorokhod topology.

The following large deviation principle follows from \cite[Theorem 4.3]{BDM}.

\bt\label{large deviation}
Under the assumptions ($\mathbf{L}_\infty$), {\bf (I)} and $\mathbf{(C_{\infty})}$, the family $\{X^\epsilon(\cdot,x)\}_{\epsilon>0}$ satisfies the large deviation principle in $\cD([0,T];\mR^d)$, endowed with the Skorokhod topology, with rate function $I_0^T$, uniformly on compact sets of initial points.
Since every controlled path of finite action is continuous, and evaluation at a fixed time is continuous at continuous paths in the Skorokhod topology, this evaluation map is continuous on the effective domain of $I_0^T$. The contraction principle therefore yields a large deviation principle for $X^{\epsilon}(t,x)$ with rate function $\inf\{I_0^T(f):f(t)=y\}$, which is the fixed-time rate $d(y)$ used below.
\et

\subsection{Main result}

We now state the main result of this section. Let $F^{\epsilon}$ denote the strong solution of Eq. (\ref{perturbation}), so that
\ce
X^{\epsilon}=F^{\epsilon}(W,\epsilon N^{\epsilon^{-1}}).
\de
For an admissible control $(\psi,\varphi)$, we write
\ce
X^{\epsilon,\psi,\varphi}:=F^{\epsilon}(W^{\epsilon^{-1/2}\psi},\epsilon N^{\epsilon^{-1}\varphi}).
\de
Write $\epsilon\widetilde N^{\epsilon^{-1}\varphi}(ds,du)=\epsilon N^{\epsilon^{-1}\varphi}(ds,du)-\varphi(s,u)\mu(ds,du)$. It is easy to check that $X^{\epsilon,\psi,\varphi}$ satisfies the following controlled SDE with jumps
\be\label{controlled SDE}
\begin{cases}
\begin{aligned}
dX^{\epsilon,\psi,\varphi}(t,x)
={}&b(X^{\epsilon,\psi,\varphi}(t,x))dt
+\sigma(X^{\epsilon,\psi,\varphi}(t,x))\psi(t)dt\\
&+\sqrt{\epsilon}\sigma(X^{\epsilon,\psi,\varphi}(t,x))dW(t)\\
&+\int_{\cO}\gamma(X^{\epsilon,\psi,\varphi}(t-,x),u)\epsilon\widetilde N^{\epsilon^{-1}\varphi}(dt,du)\\
&+\int_{\cO}\gamma(X^{\epsilon,\psi,\varphi}(t-,x),u)(\varphi(t,u)-1)\mu(dt,du),
\end{aligned}\\[10pt]
X^{\epsilon,\psi,\varphi}(0,x)=x\in\mR^d .
\end{cases}
\ee
Let $\Phi(\psi,\varphi):=X^{\psi,\varphi}(t,x)$ denote the value of the deterministic controlled path at the fixed point $(t,x)$. The controlled error equation is
\ce
Y^{\epsilon,\psi,\varphi}(t,x):=\frac{X^{\epsilon,\psi,\varphi}(t,x)-X^{\psi,\varphi}(t,x)}{\sqrt{\epsilon}},
\de
and its Gaussian limit is defined by
\ce
Z^{\psi,\varphi}(t,x):=\lim_{\epsilon\downarrow0}Y^{\epsilon,\psi,\varphi}(t,x),
\de
where the convergence is in distribution. The limiting vector $Z^{\psi,\varphi}(t,x)$ is given explicitly by the linear Gaussian equation \eqref{controlled Gaussian} in Section~\ref{sec:clt}, and its covariance matrix is computed in Theorem~\ref{rate function} in Section~\ref{sec:cov}. The deterministic limit of the Malliavin covariance matrix of the controlled error process is
\ce
\cG_\Gamma^{\psi,\varphi}(t,x):=\lim_{\epsilon\downarrow0}\bar{\Gamma}[Y^{\epsilon,\psi,\varphi}(t,x)],
\de
where the convergence is in probability. Its explicit expression and a sufficient condition for its positive definiteness are given in Section~\ref{sec:cov}.

The two matrices play different roles. Only the condition $\det \operatorname{Cov}[Z^{\psi,\varphi}(t,x)]>0$ enters the abstract definition of $d_R$ in Theorem \ref{lower bound}. For the application to SDEs with jumps, we write $d_R^\Gamma$ for the rate obtained by minimizing over the regular controls in $\cU_{\mathrm{ad}}^{\flat,\mathrm H}$ for which both matrices are positive definite. The quantitative controlled H\"{o}rmander condition defining $\cU_{\mathrm{ad}}^{\mathrm H}$ is used to obtain polynomial nondegeneracy estimates for the controlled SDEs with jumps. The additional condition on $\cG_\Gamma^{\psi,\varphi}$ allows us to upgrade these estimates to uniform bounds for the controlled error process via the Malliavin integration-by-parts formula. Neither restriction is an additional requirement of the abstract Theorem~\ref{lower bound}, as both are part of the particular way in which we verify {\bf (L1)} and {\bf (L2)} here. Since the corresponding infimum is taken over a smaller class of controls, $d_R^\Gamma(y)\geq d(y)$. Consequently, these technical restrictions can weaken only the lower bound in part (a) while leaving the rate $d(y)$ and the upper bound in part (b) unchanged. The action-density assumption in part (c) is precisely the condition that no action is lost through these restrictions.

\bt\label{main result}
Let $\{X^{\epsilon}(t,x);t\in[0,T],\epsilon>0\}$ be the solution to Eq. (\ref{perturbation}) and denote by $p^{\epsilon}(t,x,y)$ the density of the law of $X^{\epsilon}(t,x)$.
\begin{enumerate}
\item[(a)]
Let $\nu(du)=\eta(u)|u|^{-m-\alpha}du$, where $\eta\in\cC_b^{\infty}(\cO)$, $0\leq\eta(u)\leq1$, $\eta$ is symmetric, $\operatorname{supp}\eta=\overline{\cO}$ and $\eta(u)=1$ for $|u|\leq1/2$. Under the assumptions ($\mathbf{L}_\infty$), {\bf (I)}, ($\mathbf{C_{\infty}}$) and ($\mathbf{H}$), for every $t\in(0,T]$, $x\in\mR^d$ and $y\in\mR^d$,
\ce
\liminf_{\epsilon\downarrow0}\epsilon\log p^{\epsilon}(t,x,y)\geq-d_R^\Gamma(y),
\de
where
\ce
d_R^\Gamma(y):=\inf\left\{\bar{L}_T(\psi,\varphi):
\begin{array}{l}
(\psi,\varphi)\in\cU_{\mathrm{ad}}^{\flat,\mathrm H},\ X^{\psi,\varphi}(t,x)=y,\\
\det \operatorname{Cov}[Z^{\psi,\varphi}(t,x)]>0,\quad
\det\cG_\Gamma^{\psi,\varphi}(t,x)>0
\end{array}
\right\}.
\de
\item[(b)]
Under the assumptions ($\mathbf{L}_\infty$), {\bf (I)}, ($\mathbf{C_{\infty}}$) and ($\mathbf{H}$), for every $t\in(0,T]$, $x\in\mR^d$ and $y\in\mR^d$,
\ce
\limsup_{\epsilon\downarrow0}\epsilon\log p^{\epsilon}(t,x,y)\leq-d(y),
\de
where
\ce
d(y):=\inf\{\bar{L}_T(\psi,\varphi):(\psi,\varphi)\in\cU_{\mathrm{ad}},\ X^{\psi,\varphi}(t,x)=y\}.
\de
\item[(c)]
Under the assumptions of part (a), suppose in addition that every $(\psi,\varphi)\in\cU_{\mathrm{ad}}$ with $X^{\psi,\varphi}(t,x)=y$ satisfies $\det \operatorname{Cov}[Z^{\psi,\varphi}(t,x)]>0$ and $\det\cG_\Gamma^{\psi,\varphi}(t,x)>0$, and that the infimum over the controls in $\cU_{\mathrm{ad}}^{\flat,\mathrm H}$ defining $d_R^\Gamma(y)$ equals the infimum defining $d(y)$ (the action-density assumption). Then for every $t\in(0,T]$ and $x\in\mR^d$,
\ce
\lim_{\epsilon\downarrow0}\epsilon\log p^{\epsilon}(t,x,y)=-d(y).
\de
For a fixed admissible control $(\psi,\varphi)$, Theorem \ref{rate function} gives a simple sufficient condition for positive definiteness of $\cG^{\psi,\varphi}$, namely uniform ellipticity of $\sigma\sigma^*+\tilde\sigma\tilde\sigma^*$ on an interval $[0,\eta]$ with $\eta>0$. Theorem \ref{Malliavin Gramian positive definite} gives an analogous condition for $\cG_\Gamma^{\psi,\varphi}$. These conditions must be stated separately because the jump contributions to the two matrices are different. The higher-order H\"{o}rmander condition {\bf (H)} alone does not ensure that either matrix is positive definite along every controlled path, as Remark \ref{Hormander controlled counterexample} shows.
\end{enumerate}
\et

\begin{proof}
Theorem \ref{smoothness} shows that the law of $X^{\epsilon}(t,x)$ admits a density $p^{\epsilon}(t,x,\cdot)$. The classical Yamada--Watanabe theorem then gives
\ce
X^{\epsilon,\psi,\varphi}=F^{\epsilon}(W^{\epsilon^{-1/2}\psi},\epsilon N^{\epsilon^{-1}\varphi})
\de
and
\ce
X^{\psi,\varphi}(t,x)=\Phi(\psi,\varphi).
\de
Theorem \ref{CLT density} therefore gives
\ce
p_{\frac{F^{\epsilon}(W^{\epsilon^{-1/2}\psi},\epsilon N^{\epsilon^{-1}\varphi})-\Phi(\psi,\varphi)}{\sqrt{\epsilon}}}(0)\rightarrow p_{Z^{\psi,\varphi}}(0),\quad\text{as}\quad\epsilon\rightarrow0,
\de
where $Z^{\psi,\varphi}(t,x)$ is the Gaussian limit introduced above. Theorem \ref{CLT density} verifies both {\bf (L1)} and {\bf (L2)} for every control in $\cU_{\mathrm{ad}}^{\flat,\mathrm H}$ satisfying $\det \operatorname{Cov}[Z^{\psi,\varphi}(t,x)]>0$ and $\det\cG_\Gamma^{\psi,\varphi}(t,x)>0$. Since this class consists of bounded deterministic controls, Theorem \ref{lower bound} applies with $\cU_{\mathrm{loc}}$ equal to this subclass. With this choice of $\cU_{\mathrm{loc}}$, the abstract rate in Theorem \ref{lower bound} is precisely $d_R^\Gamma$, which proves part (a). Hypothesis {\bf (U1)} follows from Theorem \ref{smoothness}(3), and hypothesis {\bf (U3)} from Theorem \ref{large deviation}. Hypothesis {\bf (U2)} follows from Theorem \ref{precise estimate}. Theorem \ref{upper bound} therefore proves part (b). Finally, the additional controlled-path nondegeneracy and action-density hypotheses in part (c) imply that the infima defining $d_R^\Gamma(y)$ and $d(y)$ coincide, and the two-sided bounds yield the asserted limit.
\end{proof}

We next prove the central limit theorem for the density of the solution to SDEs with jumps (Theorem \ref{CLT density}), estimate the Malliavin covariance matrix (Theorem \ref{precise estimate}), and analyze the deterministic covariance matrices associated with the linearized control equation and the controlled error process (Theorems \ref{rate function} and \ref{Malliavin Gramian positive definite}).

\section{Central limit theorem for the density of SDEs with jumps}\label{sec:clt}

The purpose of this section is to verify hypotheses {\bf (L1)} and {\bf (L2)} for the SDEs with jumps along each fixed controlled path. We first prove that the controlled error process converges in distribution to the solution of the linearized control equation. We then show that its density at zero converges to the corresponding Gaussian density. This step uses positive definiteness of the limiting Malliavin covariance matrix to obtain uniform integration-by-parts estimates. Finally, we establish the three estimates required by hypothesis {\bf (L2)}. The first is the exponential negligibility \eqref{Girsanov exponential negligibility} of the localized Girsanov remainder $G_T^{\epsilon}(\psi,\varphi)$. The second is the polynomial bound \eqref{controlled Dirac polynomial bound} for $\delta_0(Y^{\epsilon,\psi,\varphi}(t,x))$, where $\delta_0$ is the Dirac delta at the origin composed with the controlled error process $Y^{\epsilon,\psi,\varphi}(t,x)$ as a generalized Wiener--Poisson functional, and this negative Sobolev norm controls the density of $Y^{\epsilon,\psi,\varphi}(t,x)$ at zero. The third consists of the uniform Sobolev bound \eqref{Girsanov Sobolev bound} and its polynomial version \eqref{Girsanov polynomial Sobolev bound} for $G_T^{\epsilon}(\psi,\varphi)$. Together, these results provide exactly the inputs required by Theorem \ref{lower bound}.

Throughout this section, fix $(\psi,\varphi)\in\cU_{\mathrm{ad}}$, where $\cU_{\mathrm{ad}}$ is the class in Definition \ref{admissible controls}. The controlled process $X^{\epsilon,\psi,\varphi}$ below is driven by the Brownian motion $W$ and the controlled Poisson random measure. Its limit $Z^{\psi,\varphi}$, however, contains both $W$ and a second, independent Brownian motion $\tilde W$, which represents the Gaussian limit of the compensated jump fluctuations. To define the two driving terms on the same space, we enlarge the original Wiener space to a product Wiener space carrying independent Brownian motions $W$ and $\tilde W$.

Accordingly, let $D^W$ and $D^{\tilde W}$ be the Malliavin derivatives with respect to $W$ and $\tilde W$, respectively, and write $D=(D^W,D^{\tilde W})$. Denote by $\delta$ the adjoint of $D$. The operator $\sharp$ remains unchanged. As in Section~\ref{sec:prelim}, we write $\cD=\sharp\oplus D$, $\bar\Gamma[F]=\|\cD F\|_{\bH}^2$ and $\bar\delta=\delta_\sharp\oplus\delta$. For a functional $F$ on this product space, the Brownian component of $\cD F$ is $DF=(D^WF,D^{\tilde W}F)$. If $F$ is independent of $\tilde W$, then $D^{\tilde W}F=0$. This applies in particular to the original process $X^\epsilon$, for which these definitions reduce to those in Section~\ref{sec:prelim}. Finally, since $(\psi,\varphi)$ is deterministic, the controlled path $X^{\psi,\varphi}$ is deterministic, and therefore all its Malliavin derivatives vanish:
\ce
\cD^k X^{\psi,\varphi}(t,x)=0,\qquad k\geq1.
\de

Recall from Section~\ref{sec:app} that $X^{\epsilon,\psi,\varphi}$ satisfies Eq. (\ref{controlled SDE}). The jump integral in the original equation \eqref{perturbation} is
\ce
\int_0^t\int_{\cO}\gamma(X^\epsilon(s-,x),u)
\left(\epsilon N^{\epsilon^{-1}}(ds,du)-\mu(ds,du)\right).
\de
After the control is introduced, the corresponding integral in Eq. (\ref{controlled SDE}) is
\ce
\int_0^t\int_{\cO}\gamma(X^{\epsilon,\psi,\varphi}(s-,x),u)
\left(\epsilon N^{\epsilon^{-1}\varphi}(ds,du)-\mu(ds,du)\right).
\de
By the definition $\epsilon\widetilde N^{\epsilon^{-1}\varphi}(ds,du)
=\epsilon N^{\epsilon^{-1}\varphi}(ds,du)-\varphi(s,u)\mu(ds,du)$, this integral equals
\ce
&&\int_0^t\int_{\cO}\gamma(X^{\epsilon,\psi,\varphi}(s-,x),u)
\epsilon\widetilde N^{\epsilon^{-1}\varphi}(ds,du)\\
&&+\int_0^t\int_{\cO}\gamma(X^{\epsilon,\psi,\varphi}(s-,x),u)
(\varphi(s,u)-1)\mu(ds,du).
\de
The first integral is stochastic and is driven by $\epsilon N^{\epsilon^{-1}\varphi}-\varphi\mu$. The second integral is the deterministic term appearing in the controlled-path equation \eqref{MDE}. After centering at $X^{\psi,\varphi}$, dividing by $\sqrt\epsilon$ and passing to the limit, the first integral gives the term $\tilde\sigma(X^{\psi,\varphi}(t,x))d\tilde W(t)$ in the linearized control equation \eqref{controlled Gaussian}. Linearizing the second integral gives
\ce
\int_{\cO}\nabla_z\gamma(X^{\psi,\varphi}(t,x),u)
Z^{\psi,\varphi}(t,x)(\varphi(t,u)-1)\mu(dt,du),
\de
which is the corresponding term in the same linearized control equation. When $\varphi\equiv1$, the second integral vanishes and $\epsilon\widetilde N^{\epsilon^{-1}}=\epsilon N^{\epsilon^{-1}}-\mu$, so the jump integral reduces to the one in Eq. \eqref{perturbation}.

For the Poisson component of the Malliavin derivative, we use the mark space $(R,\rho)$ associated with the $\flat$-gradient in Section~\ref{sec:prelim}. This space serves a different purpose from the interval $[0,\infty)$ used to construct $N^{\epsilon^{-1}\varphi}$ by thinning in Section~\ref{sec:main}. We attach to every jump of $N^{\epsilon^{-1}\varphi}$ an independent mark $r\in R$ with law $\rho$, independently of all other randomness, and denote the resulting Poisson random measure on $[0,T]\times\cO\times R$ by $N^{\epsilon^{-1}\varphi}\odot\rho$. Its compensator is $\epsilon^{-1}\varphi(s,u)\mu(ds,du)\rho(dr)$. Consequently, $\epsilon(N^{\epsilon^{-1}\varphi}\odot\rho)$ has compensator $\varphi(s,u)\mu(ds,du)\rho(dr)$, which is the intensity used in the gradient formulas below.

Denote
\ce
\nabla\sigma(X^{\psi,\varphi}(t,x))Z^{\psi,\varphi}(t,x)\psi(t):=\sum_{k=1}^n\nabla\sigma_k(X^{\psi,\varphi}(t,x))Z^{\psi,\varphi}(t,x)\psi_k(t).
\de
Let $Z^{\psi,\varphi}$ solve the following linear Gaussian SDE:
\be\label{controlled Gaussian}
\begin{cases}
dZ^{\psi,\varphi}(t,x)=\nabla b(X^{\psi,\varphi}(t,x))Z^{\psi,\varphi}(t,x)dt+\nabla\sigma(X^{\psi,\varphi}(t,x))Z^{\psi,\varphi}(t,x)\psi(t)dt\\
\quad\quad\quad\quad\quad\quad+\int_{\cO}\nabla\gamma(X^{\psi,\varphi}(t,x),u)Z^{\psi,\varphi}(t,x)(\varphi(t,u)-1)\mu(dt,du)\\
\quad\quad\quad\quad\quad\quad+\sigma(X^{\psi,\varphi}(t,x))dW(t)+\tilde{\sigma}(X^{\psi,\varphi}(t,x))d\tilde{W}(t),\\
Z^{\psi,\varphi}(0,x)=0\in\mR^d,
\end{cases}
\ee
where
\ce
\tilde{\sigma}(X^{\psi,\varphi}(t,x))
&:=&\left(\int_{\cO}\gamma(X^{\psi,\varphi}(t,x),u)
(\gamma(X^{\psi,\varphi}(t,x),u))^*\varphi(t,u)\nu(du)\right)^{1/2},
\de
and the square root is the symmetric nonnegative-definite one. The process $\{\tilde{W}(t),t\in[0,T]\}$ is a $d$-dimensional standard Brownian motion on $(\mR^d,\cB(\mR^d))$, independent of $\{W(t),t\in[0,T]\}$. Let also $Z^{\epsilon,\psi,\varphi}$ solve the following SDE with jumps:
\ce
\begin{cases}
dZ^{\epsilon,\psi,\varphi}(t,x)=\nabla b(X^{\psi,\varphi}(t,x))Z^{\epsilon,\psi,\varphi}(t,x)dt+\nabla\sigma(X^{\psi,\varphi}(t,x))Z^{\epsilon,\psi,\varphi}(t,x)\psi(t)dt\\
\quad\quad\quad\quad\quad\quad\quad+\int_{\cO}\nabla\gamma(X^{\psi,\varphi}(t,x),u)Z^{\epsilon,\psi,\varphi}(t,x)(\varphi(t,u)-1)\mu(dt,du)\\
\quad\quad\quad\quad\quad\quad\quad+\sigma(X^{\psi,\varphi}(t,x))dW(t)+\frac{\int_{\cO}\gamma(X^{\psi,\varphi}(t-,x),u)\epsilon\widetilde N^{\epsilon^{-1}\varphi}(dt,du)}{\sqrt{\epsilon}},\\
Z^{\epsilon,\psi,\varphi}(0,x)=0\in\mR^d.
\end{cases}
\de

We now verify hypotheses {\bf (L1)} and {\bf (L2)} of Theorem \ref{lower bound} for the controlled error process $Y^{\epsilon,\psi,\varphi}(t,x)$.

\bt\label{CLT density}
Let $\nu(du)=\eta(u)|u|^{-m-\alpha}du$, where $\eta\in\cC_b^{\infty}(\cO)$, $0\leq\eta(u)\leq1$, $\eta$ is symmetric, $\operatorname{supp}\eta=\overline{\cO}$ and $\eta(u)=1$ for $|u|\leq1/2$. Assume ($\mathbf{L}_\infty$), {\bf (I)}, ($\mathbf{C_{\infty}}$) and ($\mathbf{H}$). Fix $t\in(0,T]$, $x\in\mR^d$ and $(\psi,\varphi)\in\cU_{\mathrm{ad}}^{\flat,\mathrm H}$ satisfying $\det \operatorname{Cov}[Z^{\psi,\varphi}(t,x)]>0$ and $\det\cG_\Gamma^{\psi,\varphi}(t,x)>0$, and recall the controlled error equation introduced in Section~\ref{sec:app}:
\ce
Y^{\epsilon,\psi,\varphi}(t,x)
=\frac{X^{\epsilon,\psi,\varphi}(t,x)-X^{\psi,\varphi}(t,x)}{\sqrt\epsilon}
\de
Then the following assertions hold.
\begin{enumerate}[{\rm (i)}]
\item The densities at zero converge, and the limit is strictly positive:
\ce
\lim_{\epsilon\downarrow0}p_{Y^{\epsilon,\psi,\varphi}(t,x)}(0)
=p_{Z^{\psi,\varphi}(t,x)}(0)>0.
\de
\item The Girsanov remainder is defined by
\be\label{controlled Girsanov remainder}
G_T^{\epsilon}(\psi,\varphi)
=\sqrt{\epsilon}\int_0^T\psi(s)dW(s)
+\int_{(0,T]\times\Xi}\log(\varphi(s,x))
\epsilon\widetilde N^{\epsilon^{-1}\varphi}(ds,dx).
\ee
It is exponentially negligible in the sense that, for every $\eta>0$,
\be\label{Girsanov exponential negligibility}
\limsup_{\epsilon\downarrow0}\epsilon\log
\mP(|G_T^{\epsilon}(\psi,\varphi)|>\eta)<0.
\ee
Moreover, there are $k\in\mN$, $r>1$ and $N,C>0$ such that, for all sufficiently small $\epsilon$,
\be\label{controlled Dirac polynomial bound}
\|\delta_0(Y^{\epsilon,\psi,\varphi}(t,x))\|_{-2k,r}
\leq C\epsilon^{-N}.
\ee
With $r'=r/(r-1)$, the Girsanov remainder also satisfies
\be\label{Girsanov Sobolev bound}
\sup_{0<\epsilon\leq1}
\|G_T^{\epsilon}(\psi,\varphi)\|_{2k,2r'}<\infty .
\ee
In particular, after enlarging $N$ if necessary,
\be\label{Girsanov polynomial Sobolev bound}
\|G_T^{\epsilon}(\psi,\varphi)\|_{2k,2r'}\leq C\epsilon^{-N}.
\ee
\end{enumerate}
Thus hypotheses {\bf (L1)} and {\bf (L2)} of Theorem \ref{lower bound} hold for every such control in $\cU_{\mathrm{ad}}^{\flat,\mathrm H}$.
\et

\subsection{Central limit theorem for the solution to Eq. (\ref{perturbation})}

The proof of Theorem \ref{CLT density} uses the following central limit theorem for the solution to Eq. (\ref{perturbation}).

\bl\label{CLT solution}
Under the assumptions ($\mathbf{L}_\infty$), {\bf (I)} and ($\mathbf{C_{\infty}}$), fix $t\in[0,T]$, $x\in\mR^d$ and $(\psi,\varphi)\in\cU_{\mathrm{ad}}$. Then $Y^{\epsilon,\psi,\varphi}(t,x)$ converges in distribution to $Z^{\psi,\varphi}(t,x)$ as $\epsilon\downarrow0$. Moreover, for every $k\in\mN$ and $p\geq2$,
\ce
\|Y^{\epsilon,\psi,\varphi}(t,x)-Z^{\epsilon,\psi,\varphi}(t,x)\|_{k,p}\rightarrow0.
\de
\el

To prove Lemma \ref{CLT solution}, we recall a sufficient condition for the tightness of a sequence of stochastic processes, known as the Aldous criterion. Denote by $\cD(\mR^+;\mR^d)$ the space of all c\`{a}dl\`{a}g paths from $\mR^+$ to $\mR^d$, endowed with the Skorokhod topology.

\bl[Theorem 1 in \cite{A1}]\label{Aldous}
Let $(X^n,n\in\mN)$ be a sequence of random elements in $\cD(\mR^+;\mR^d)$. Suppose that
\begin{enumerate}
\item
for each sequence $(\tau_n,\delta_n)_{n\in\mN}$ satisfying the following conditions:
\begin{itemize}
\item[(i)]
for each $n\in\mN$, $\tau_n$ is a stopping time with respect to the natural $\sigma$-fields, and takes only finitely many values.
\item[(ii)]
the constant $\delta_n\in[0,1]$ is such that $\delta_n\rightarrow0$ as $n\rightarrow\infty$,
\end{itemize}
\ce
X^n(\tau_n+\delta_n)-X^n(\tau_n)\xrightarrow{\mP}0,
\de
\item
either $\{X^n(0),n\in\mN\}$ or $\{J(X^n),n\in\mN\}$ is tight in $\mR$, where $J(f)$ denotes the maximum of the jumps $|f(t)-f(t-)|$, or $\{X^n(t),n\in\mN\}$ is tight in $\mR$ for each $t\in\mR^+$.
\end{enumerate}
Then the sequence of processes $(X^n)_{n\in\mN}$ is tight in $\cD(\mR^+;\mR^d)$.
\el

\begin{proof}[Proof of Lemma \ref{CLT solution}]
We divide the proof into two parts, each consisting of several steps.

{\bf Part I:}

For every $t\in[0,T]$ and $x\in\mR^d$, we have
\ce
\lim_{\epsilon\downarrow0}\|Y^{\epsilon,\psi,\varphi}(t,x)-Z^{\epsilon,\psi,\varphi}(t,x)\|_{k,p}=0
\de
for any $1\leq p<\infty$, $k\in\mN$ and $(\psi,\varphi)\in\cU_{\mathrm{ad}}$.

{\bf Step 1:}

For any $p\geq1$,
\ce
\sup_{\epsilon\in(0,1]}\mE\Big[\sup_{t\in[0,T]}|X^{\epsilon,\psi,\varphi}(t,x)|^p\Big]<\infty
\de
and
\ce
\sup_{\epsilon\in(0,1]}\mE\Big[\sup_{t\in[0,T]}|X^{\psi,\varphi}(t,x)|^p\Big]<\infty.
\de
Indeed,
\ce
&&X^{\epsilon,\psi,\varphi}(t,x)\\
&=&x+\int_0^tb(X^{\epsilon,\psi,\varphi}(s,x))ds\\
&&+\int_0^t\sigma(X^{\epsilon,\psi,\varphi}(s,x))\psi(s)ds\\
&&+\sqrt{\epsilon}\int_0^t\sigma(X^{\epsilon,\psi,\varphi}(s,x))dW(s)\\
&&+\int_0^t\int_{\cO}\gamma(X^{\epsilon,\psi,\varphi}(s-,x),u)\epsilon\widetilde N^{\epsilon^{-1}\varphi}(ds,du)\\
&&+\int_0^t\int_{\cO}\gamma(X^{\epsilon,\psi,\varphi}(s-,x),u)(\varphi(s,u)-1)\mu(ds,du).
\de
The first assertion follows from Assumption ($\mathbf{C_{\infty}}$), the H\"{o}lder inequality, the Burkholder--Davis--Gundy (BDG) inequality, and the Gronwall inequality. The second follows similarly.

{\bf Step 2:}

For any $p\geq1$,
\ce
\lim_{\epsilon\downarrow0}\mE\Big[\sup_{t\in[0,T]}|X^{\epsilon,\psi,\varphi}(t,x)-X^{\psi,\varphi}(t,x)|^p\Big]=0.
\de

In fact, since
\ce
&&X^{\epsilon,\psi,\varphi}(t,x)-X^{\psi,\varphi}(t,x)\\
&=&\int_0^t(b(X^{\epsilon,\psi,\varphi}(s,x))-b(X^{\psi,\varphi}(s,x)))ds\\
&&+\int_0^t(\sigma(X^{\epsilon,\psi,\varphi}(s,x))-\sigma(X^{\psi,\varphi}(s,x)))\psi(s)ds\\
&&+\sqrt{\epsilon}\int_0^t\sigma(X^{\epsilon,\psi,\varphi}(s,x))dW(s)\\
&&+\int_0^t\int_{\cO}\gamma(X^{\epsilon,\psi,\varphi}(s-,x),u)\epsilon\widetilde N^{\epsilon^{-1}\varphi}(ds,du)\\
&&+\int_0^t\int_{\cO}(\gamma(X^{\epsilon,\psi,\varphi}(s,x),u)-\gamma(X^{\psi,\varphi}(s,x),u))(\varphi(s,u)-1)\mu(ds,du),
\de
the assertion follows from Assumption ($\mathbf{C_{\infty}}$), the H\"{o}lder inequality, the BDG inequality, the Gronwall inequality, and the following martingale estimates:
\ce
\sqrt{\epsilon}\sup_{t\in[0,T]}|\int_0^t\sigma(X^{\epsilon,\psi,\varphi}(s,x))dW(s)|&\rightarrow&0,\\
\sup_{t\in[0,T]}|\int_0^t\int_{\cO}\gamma(X^{\epsilon,\psi,\varphi}(s-,x),u)\epsilon\widetilde N^{\epsilon^{-1}\varphi}(ds,du)|&\rightarrow&0
\de
in $\mP$-probability, as $\epsilon$ tends to $0$.

{\bf Step 3:}

For any $p\geq1$,
\ce
\sup_{\epsilon\in(0,1]}\mE\Big[\sup_{t\in[0,T]}|Y^{\epsilon,\psi,\varphi}(t,x)|^p\Big]<\infty.
\de

Indeed, noting that
\ce
&&Y^{\epsilon,\psi,\varphi}(t,x)\\
&=&\int_0^t\frac{b(X^{\epsilon,\psi,\varphi}(s,x))-b(X^{\psi,\varphi}(s,x))}{\sqrt{\epsilon}}ds\\
&&+\int_0^t\frac{\sigma(X^{\epsilon,\psi,\varphi}(s,x))-\sigma(X^{\psi,\varphi}(s,x))}{\sqrt{\epsilon}}\psi(s) ds\\
&&+\int_0^t\sigma(X^{\epsilon,\psi,\varphi}(s,x))dW(s)\\
&&+\int_0^t\int_{\cO}\frac{\gamma(X^{\epsilon,\psi,\varphi}(s-,x),u)}{\sqrt{\epsilon}}\epsilon\widetilde N^{\epsilon^{-1}\varphi}(ds,du)\\
&&+\int_0^t\int_{\cO}\frac{\gamma(X^{\epsilon,\psi,\varphi}(s,x),u)-\gamma(X^{\psi,\varphi}(s,x),u)}{\sqrt{\epsilon}}(\varphi(s,u)-1)\mu(ds,du),
\de
the required estimate follows from Assumption ($\mathbf{C_{\infty}}$), the H\"{o}lder inequality, the BDG inequality, the Gronwall inequality, and standard martingale estimates.

{\bf Step 4:}

For any $p\geq1$,
\ce
\lim_{\epsilon\downarrow0}\mE\Big[\sup_{t\in[0,T]}|Y^{\epsilon,\psi,\varphi}(t,x)-Z^{\epsilon,\psi,\varphi}(t,x)|^p\Big]=0,
\de
which implies that the assertion holds in the case of $k=0$. In fact, by Taylor's formula, there exist $\lambda_b,\lambda_{\sigma,k},\lambda_\gamma\in(0,1)$, possibly depending on $\epsilon,t,x$ and, in the last case, on $u$, such that
\ce
&&\frac{b(X^{\epsilon,\psi,\varphi}(t,x))-b(X^{\psi,\varphi}(t,x))}{\sqrt{\epsilon}}-\nabla b(X^{\psi,\varphi}(t,x))Z^{\epsilon,\psi,\varphi}(t,x)\\
&=&\nabla b(X^{\psi,\varphi}(t,x))(Y^{\epsilon,\psi,\varphi}(t,x)-Z^{\epsilon,\psi,\varphi}(t,x))\\
&&+\frac{1}{2}\nabla^2b(\lambda_b X^{\epsilon,\psi,\varphi}(t,x)+(1-\lambda_b)X^{\psi,\varphi}(t,x))\<X^{\epsilon,\psi,\varphi}(t,x)-X^{\psi,\varphi}(t,x),Y^{\epsilon,\psi,\varphi}(t,x)\>,
\de
\ce
&&\frac{\sigma_k(X^{\epsilon,\psi,\varphi}(t,x))-\sigma_k(X^{\psi,\varphi}(t,x))}{\sqrt{\epsilon}}-\nabla\sigma_k(X^{\psi,\varphi}(t,x))Z^{\epsilon,\psi,\varphi}(t,x)\\
&=&\nabla\sigma_k(X^{\psi,\varphi}(t,x))(Y^{\epsilon,\psi,\varphi}(t,x)-Z^{\epsilon,\psi,\varphi}(t,x))\\
&&+\frac{1}{2}\nabla^2\sigma_k(\lambda_{\sigma,k} X^{\epsilon,\psi,\varphi}(t,x)+(1-\lambda_{\sigma,k})X^{\psi,\varphi}(t,x))\<X^{\epsilon,\psi,\varphi}(t,x)-X^{\psi,\varphi}(t,x),Y^{\epsilon,\psi,\varphi}(t,x)\>
\de
and
\ce
&&\frac{\gamma(X^{\epsilon,\psi,\varphi}(t,x),u)-\gamma(X^{\psi,\varphi}(t,x),u)}{\sqrt{\epsilon}}-\nabla\gamma(X^{\psi,\varphi}(t,x),u)Z^{\epsilon,\psi,\varphi}(t,x)\\
&=&\nabla\gamma(X^{\psi,\varphi}(t,x),u)(Y^{\epsilon,\psi,\varphi}(t,x)-Z^{\epsilon,\psi,\varphi}(t,x))\\
&&+\frac{1}{2}\nabla^2\gamma(\lambda_\gamma X^{\epsilon,\psi,\varphi}(t,x)+(1-\lambda_\gamma)X^{\psi,\varphi}(t,x),u)\<X^{\epsilon,\psi,\varphi}(t,x)-X^{\psi,\varphi}(t,x),Y^{\epsilon,\psi,\varphi}(t,x)\>.
\de
Then we have
\ce
&&Y^{\epsilon,\psi,\varphi}(t,x)-Z^{\epsilon,\psi,\varphi}(t,x)\\
&=&\int_0^t(\frac{b(X^{\epsilon,\psi,\varphi}(s,x))-b(X^{\psi,\varphi}(s,x))}{\sqrt{\epsilon}}-\nabla b(X^{\psi,\varphi}(s,x))Z^{\epsilon,\psi,\varphi}(s,x))ds\\
&&+\int_0^t(\frac{\sigma(X^{\epsilon,\psi,\varphi}(s,x))-\sigma(X^{\psi,\varphi}(s,x))}{\sqrt{\epsilon}}-\nabla\sigma(X^{\psi,\varphi}(s,x))Z^{\epsilon,\psi,\varphi}(s,x))\psi(s) ds\\
&&+\int_0^t(\sigma(X^{\epsilon,\psi,\varphi}(s,x))-\sigma(X^{\psi,\varphi}(s,x)))dW(s)\\
&&+\int_0^t\int_{\cO}\frac{\gamma(X^{\epsilon,\psi,\varphi}(s-,x),u)-\gamma(X^{\psi,\varphi}(s-,x),u)}{\sqrt{\epsilon}}\epsilon\widetilde N^{\epsilon^{-1}\varphi}(ds,du)\\
&&+\int_0^t\int_{\cO}(\frac{(\gamma(X^{\epsilon,\psi,\varphi}(s,x),u)-\gamma(X^{\psi,\varphi}(s,x),u))}{\sqrt{\epsilon}}\\
&&-\nabla\gamma(X^{\psi,\varphi}(s,x),u)Z^{\epsilon,\psi,\varphi}(s,x))(\varphi(s,u)-1)\mu(ds,du).
\de
Therefore, in view of Assumption ($\mathbf{C_{\infty}}$), the H\"{o}lder inequality and the BDG inequality, the Gronwall inequality, the results in {\bf Steps 1--3}, and standard martingale estimates, the assertion in {\bf Step 4} follows.

{\bf Step 5:}

For any $p\geq1$,
\ce
\sup_{\epsilon\in(0,1]}\mE\Big[\sup_{t\in[0,T]}\|\cD Y^{\epsilon,\psi,\varphi}(t,x)\|_{\bH\otimes\mR^d}^p\Big]<\infty.
\de

Indeed, since
\ce
&&\cD X^{\epsilon,\psi,\varphi}(t,x)\\
&=&\int_0^t\nabla b(X^{\epsilon,\psi,\varphi}(s,x))\cD X^{\epsilon,\psi,\varphi}(s,x)ds\\
&&+\int_0^t\nabla\sigma(X^{\epsilon,\psi,\varphi}(s,x))\cD X^{\epsilon,\psi,\varphi}(s,x)\psi(s)ds\\
&&+\sqrt{\epsilon}\int_0^{t\wedge\cdot}\sigma(X^{\epsilon,\psi,\varphi}(s,x))ds\\
&&+\sqrt{\epsilon}\int_0^t\nabla\sigma(X^{\epsilon,\psi,\varphi}(s,x))\cD X^{\epsilon,\psi,\varphi}(s,x)dW(s)\\
&&+\int_0^t\int_{\cO}\int_R\gamma^{\flat}(X^{\epsilon,\psi,\varphi}(s-,x),u,r)\epsilon (N^{\epsilon^{-1}\varphi}\odot\rho)(ds,du,dr)\\
&&+\int_0^t\int_{\cO}\nabla\gamma(X^{\epsilon,\psi,\varphi}(s-,x),u)\cD X^{\epsilon,\psi,\varphi}(s-,x)\epsilon\widetilde N^{\epsilon^{-1}\varphi}(ds,du)\\
&&+\int_0^t\int_{\cO}\nabla\gamma(X^{\epsilon,\psi,\varphi}(s-,x),u)\cD X^{\epsilon,\psi,\varphi}(s-,x)(\varphi(s,u)-1)\mu(ds,du),
\de
using the H\"{o}lder inequality, the BDG inequality, the Gronwall inequality, and standard martingale estimates, we obtain
\ce
\sup_{\epsilon\in(0,1]}\mE\Big[\sup_{t\in[0,T]}\|\cD X^{\epsilon,\psi,\varphi}(t,x)\|_{\bH\otimes\mR^d}^p\Big]<\infty.
\de
Since $X^{\psi,\varphi}$ is deterministic, $\cD X^{\psi,\varphi}=0$ and hence $\cD Y^{\epsilon,\psi,\varphi}=\cD X^{\epsilon,\psi,\varphi}/\sqrt\epsilon$. Dividing the preceding display by $\sqrt\epsilon$ therefore gives
\ce
&&\cD Y^{\epsilon,\psi,\varphi}(t,x)\\
&=&\int_0^t\frac{\nabla b(X^{\epsilon,\psi,\varphi}(s,x))
\cD X^{\epsilon,\psi,\varphi}(s,x)}{\sqrt\epsilon}ds\\
&&+\int_0^t\frac{\nabla\sigma(X^{\epsilon,\psi,\varphi}(s,x))
\cD X^{\epsilon,\psi,\varphi}(s,x)}{\sqrt\epsilon}\psi(s)ds\\
&&+\int_0^{t\wedge\cdot}\sigma(X^{\epsilon,\psi,\varphi}(s,x))ds
+\int_0^t\nabla\sigma(X^{\epsilon,\psi,\varphi}(s,x))
\cD X^{\epsilon,\psi,\varphi}(s,x)dW(s)\\
&&+\frac1{\sqrt\epsilon}\int_0^t\int_{\cO}\int_R
\gamma^\flat(X^{\epsilon,\psi,\varphi}(s-,x),u,r)
\epsilon(N^{\epsilon^{-1}\varphi}\odot\rho)(ds,du,dr)\\
&&+\int_0^t\int_{\cO}\frac{\nabla\gamma(X^{\epsilon,\psi,\varphi}(s-,x),u)
\cD X^{\epsilon,\psi,\varphi}(s-,x)}{\sqrt\epsilon}\epsilon\widetilde N^{\epsilon^{-1}\varphi}(ds,du)\\
&&+\int_0^t\int_{\cO}\frac{\nabla\gamma(X^{\epsilon,\psi,\varphi}(s,x),u)
\cD X^{\epsilon,\psi,\varphi}(s,x)}{\sqrt\epsilon}(\varphi(s,u)-1)\mu(ds,du).
\de
The assertion then follows from the H\"{o}lder inequality, the BDG inequality, the Gronwall inequality, and standard martingale estimates.

{\bf Step 6:}

For any $p\geq1$,
\ce
\lim_{\epsilon\downarrow0}\mE\Big[\sup_{t\in[0,T]}\|\cD(Y^{\epsilon,\psi,\varphi}(t,x)-Z^{\epsilon,\psi,\varphi}(t,x))\|_{\bH\otimes\mR^d}^p\Big]=0.
\de

In fact, since
\ce
&&\cD Y^{\epsilon,\psi,\varphi}(t,x)-\cD Z^{\epsilon,\psi,\varphi}(t,x)\\
&=&\int_0^t(\frac{\nabla b(X^{\epsilon,\psi,\varphi}(s,x))\cD X^{\epsilon,\psi,\varphi}(s,x)-\nabla b(X^{\psi,\varphi}(s,x))\cD X^{\psi,\varphi}(s,x)}{\sqrt{\epsilon}}\\
&&-\nabla^2b(X^{\psi,\varphi}(s,x))Z^{\epsilon,\psi,\varphi}(s,x)\cD X^{\psi,\varphi}(s,x)-\nabla b(X^{\psi,\varphi}(s,x))\cD Z^{\epsilon,\psi,\varphi}(s,x))ds\\
&&+\int_0^t(\frac{\nabla\sigma(X^{\epsilon,\psi,\varphi}(s,x))\cD X^{\epsilon,\psi,\varphi}(s,x)-\nabla\sigma(X^{\psi,\varphi}(s,x))\cD X^{\psi,\varphi}(s,x)}{\sqrt{\epsilon}}\\
&&-\nabla^2\sigma(X^{\psi,\varphi}(s,x))Z^{\epsilon,\psi,\varphi}(s,x)\cD X^{\psi,\varphi}(s,x)\\
&&-\nabla\sigma(X^{\psi,\varphi}(s,x))\cD Z^{\epsilon,\psi,\varphi}(s,x))\psi(s)ds\\
&&+\int_0^{t\wedge\cdot}(\sigma(X^{\epsilon,\psi,\varphi}(s,x))-\sigma(X^{\psi,\varphi}(s,x)))ds\\
&&+\int_0^t(\nabla\sigma(X^{\epsilon,\psi,\varphi}(s,x))\cD X^{\epsilon,\psi,\varphi}(s,x)-\nabla\sigma(X^{\psi,\varphi}(s,x))\cD X^{\psi,\varphi}(s,x))dW(s)\\
&&+\int_0^t\int_{\cO}\int_R\frac{\gamma^{\flat}(X^{\epsilon,\psi,\varphi}(s-,x),u,r)-\gamma^{\flat}(X^{\psi,\varphi}(s-,x),u,r)}{\sqrt{\epsilon}}\epsilon (N^{\epsilon^{-1}\varphi}\odot\rho)(ds,du,dr)\\
&&+\int_0^t\int_{\cO}\frac{\nabla\gamma(X^{\epsilon,\psi,\varphi}(s-,x),u)\cD X^{\epsilon,\psi,\varphi}(s-,x)-\nabla\gamma(X^{\psi,\varphi}(s-,x),u)\cD X^{\psi,\varphi}(s-,x)}{\sqrt{\epsilon}}\\
&&\epsilon\widetilde N^{\epsilon^{-1}\varphi}(ds,du)\\
&&+\int_0^t\int_{\cO}(\frac{\nabla\gamma(X^{\epsilon,\psi,\varphi}(s,x),u)\cD X^{\epsilon,\psi,\varphi}(s,x)-\nabla\gamma(X^{\psi,\varphi}(s,x),u)\cD X^{\psi,\varphi}(s,x)}{\sqrt{\epsilon}}\\
&&-\nabla^2\gamma(X^{\psi,\varphi}(s,x),u)Z^{\epsilon,\psi,\varphi}(s,x)\cD X^{\psi,\varphi}(s,x)\\
&&-\nabla\gamma(X^{\psi,\varphi}(s,x),u)\cD Z^{\epsilon,\psi,\varphi}(s,x))(\varphi(s,u)-1)\mu(ds,du).
\de
As in the preceding steps, the assertion follows from the H\"{o}lder inequality, the BDG inequality, and the Gronwall inequality.

{\bf Step 7:}

For arbitrary $k\in\mN$, iterating the preceding argument and using Assumption ($\mathbf{C_{\infty}}$), the H\"{o}lder inequality, the BDG inequality, the Gronwall inequality, and standard martingale estimates yield, for every $p\geq1$,
\ce
\lim_{\epsilon\downarrow0}\mE\Big[\sup_{t\in[0,T]}\|\cD^k(Y^{\epsilon,\psi,\varphi}(t,x)-Z^{\epsilon,\psi,\varphi}(t,x))\|_{\bH^k\otimes\mR^d}^p\Big]=0.
\de
This proves {\bf Part I}.

{\bf Part II:}

For every $t\in[0,T]$, $x\in\mR^d$ and $(\psi,\varphi)\in\cU_{\mathrm{ad}}$, we prove that
\ce
Z^{\epsilon,\psi,\varphi}(t,x)\quad\text{converges in distribution to}\quad Z^{\psi,\varphi}(t,x),
\qquad \epsilon\downarrow0.
\de

{\bf Step 1:}

In this part, without loss of generality, we may assume that $\epsilon=1/n$. Let $(U^{\epsilon,\psi,\varphi},P^{\epsilon,\psi,\varphi})$ be the solution of the following SDEs with jumps:
\ce
\begin{cases}
dU^{\epsilon,\psi,\varphi}(t,x)=\nabla b(X^{\psi,\varphi}(t,x))U^{\epsilon,\psi,\varphi}(t,x)dt\\
\quad+\nabla\sigma(X^{\psi,\varphi}(t,x))U^{\epsilon,\psi,\varphi}(t,x)\psi(t)dt\\
\quad+\int_{\cO}\nabla\gamma(X^{\psi,\varphi}(t,x),u)U^{\epsilon,\psi,\varphi}(t,x)(\varphi(t,u)-1)\mu(dt,du)\\
\quad+dP^{\epsilon,\psi,\varphi}(t,x),\\
dP^{\epsilon,\psi,\varphi}(t,x)=\int_{\cO}\frac{\gamma(X^{\psi,\varphi}(t-,x),u)}{\sqrt{\epsilon}}\epsilon\widetilde N^{\epsilon^{-1}\varphi}(dt,du),\\
U^{\epsilon,\psi,\varphi}(0,x)=P^{\epsilon,\psi,\varphi}(0,x)=0\in\mR^d.
\end{cases}
\de
We first prove the convergence in distribution of $(U^{\epsilon,\psi,\varphi},P^{\epsilon,\psi,\varphi})$ to $(U^{\psi,\varphi},P^{\psi,\varphi})$. The limiting pair satisfies the following SDEs:
\be\label{SDE limit}
\begin{cases}
dU^{\psi,\varphi}(t,x)=\nabla b(X^{\psi,\varphi}(t,x))U^{\psi,\varphi}(t,x)dt+\nabla\sigma(X^{\psi,\varphi}(t,x))U^{\psi,\varphi}(t,x)\psi(t)dt\\
\quad\quad\quad\quad\quad\quad+\int_{\cO}\nabla\gamma(X^{\psi,\varphi}(t,x),u)U^{\psi,\varphi}(t,x)(\varphi(t,u)-1)\mu(dt,du)+dP^{\psi,\varphi}(t,x),\\
dP^{\psi,\varphi}(t,x)=\tilde{\sigma}(X^{\psi,\varphi}(t,x))d\tilde{W}(t),\\
U^{\psi,\varphi}(0,x)=P^{\psi,\varphi}(0,x)=0\in\mR^d.
\end{cases}
\ee

{\bf Step 2:}

Let $(\widetilde{N}_i^{\varphi},i\in\mN)$ be independent copies of $\widetilde{N}^{\varphi}$ on some probability space $(\tilde{\Omega},\tilde{\sF},\tilde{\mP})$. For each $i\in\mN$, let $(U_i^{\psi,\varphi},P_i^{\psi,\varphi})$ solve the following SDEs with jumps:
\ce
\begin{cases}
dU_i^{\psi,\varphi}(t,x)=\nabla b(X^{\psi,\varphi}(t,x))U_i^{\psi,\varphi}(t,x)dt+\nabla\sigma(X^{\psi,\varphi}(t,x))U_i^{\psi,\varphi}(t,x)\psi(t)dt\\
\quad\quad\quad\quad\quad\quad+\int_{\cO}\nabla\gamma(X^{\psi,\varphi}(t,x),u)U_i^{\psi,\varphi}(t,x)(\varphi(t,u)-1)\mu(dt,du)+dP_i^{\psi,\varphi}(t,x),\\
dP_i^{\psi,\varphi}(t,x)=\int_{\cO}\gamma(X^{\psi,\varphi}(t-,x),u)\widetilde{N}_i^{\varphi}(dt,du),\\
U_i^{\psi,\varphi}(0,x)=P_i^{\psi,\varphi}(0,x)=0\in\mR^d.
\end{cases}
\de
Then the compensated Poisson random measure $\widetilde N^{\epsilon^{-1}\varphi}=N^{\epsilon^{-1}\varphi}-\epsilon^{-1}\varphi\mu$ and $\sum_{i=1}^n\widetilde{N}_i^{\varphi}$ have the same distribution. This implies that $(U^{\epsilon,\psi,\varphi},P^{\epsilon,\psi,\varphi})$ is identically distributed with
\ce
\sqrt{\epsilon}\sum_{i=1}^n(U_i^{\psi,\varphi},P_i^{\psi,\varphi}).
\de

{\bf Step 3:}

The quantity
\ce
\mE[|P_i^{\psi,\varphi}(t,x)|^2]=\int_0^t\int_{\cO}|\gamma(X^{\psi,\varphi}(s,x),u)|^2\varphi(s,u)\mu(ds,du)
\de
is finite and continuous. Therefore, according to the central limit theorem for semimartingales (cf. \cite[Chapter VIII, Theorem 3.46]{JS}), $\sqrt{\epsilon}\sum_{i=1}^nP_i^{\psi,\varphi}$ converges in distribution to a continuous Gaussian martingale with quadratic variation
\ce
\int_0^t\tilde{\sigma}(X^{\psi,\varphi}(s,x))(\tilde{\sigma}(X^{\psi,\varphi}(s,x)))^*ds.
\de

{\bf Step 4:}

We now prove that $U^{\epsilon,\psi,\varphi}$ is tight in $\cD(\mR^+;\mR^d)$. The argument in {\bf Part I} gives
\ce
\sup_{\epsilon\in(0,1]}\mE[|U^{\epsilon,\psi,\varphi}(0,x)|]<\infty,
\de
and hence the family $\{U^{\epsilon,\psi,\varphi}(0,x)\}_{\epsilon\in(0,1]}$ is tight in $\mR^d$. Moreover,
\ce
&&U^{\epsilon,\psi,\varphi}(\tau_n+\delta_n,x)-U^{\epsilon,\psi,\varphi}(\tau_n,x)\\
&=&\int_{\tau_n}^{\tau_n+\delta_n}\nabla b(X^{\psi,\varphi}(s,x))U^{\epsilon,\psi,\varphi}(s,x)ds\\
&&+\int_{\tau_n}^{\tau_n+\delta_n}\nabla\sigma(X^{\psi,\varphi}(s,x))U^{\epsilon,\psi,\varphi}(s,x)\psi(s) ds\\
&&+\int_{\tau_n}^{\tau_n+\delta_n}\int_{\cO}\nabla\gamma(X^{\psi,\varphi}(s,x),u)U^{\epsilon,\psi,\varphi}(s,x)(\varphi(s,u)-1)\mu(ds,du)\\
&&+\int_{\tau_n}^{\tau_n+\delta_n}\int_{\cO}\frac{\gamma(X^{\psi,\varphi}(s-,x),u)}{\sqrt{\epsilon}}\epsilon\widetilde N^{\epsilon^{-1}\varphi}(ds,du).
\de
Let
\ce
A^{\psi,\varphi}(s,x)&:=&\nabla b(X^{\psi,\varphi}(s,x))
+\sum_{k=1}^n\nabla\sigma_k(X^{\psi,\varphi}(s,x))\psi_k(s)\no\\
&&+\int_{\cO}\nabla\gamma(X^{\psi,\varphi}(s,x),u)(\varphi(s,u)-1)\nu(du).
\de
Admissibility gives $A^{\psi,\varphi}(\cdot,x)\in L^1([0,T];\mR^{d\times d})$, and the same moment estimates as in {\bf Part I} give $\sup_{\epsilon}\mE\Big[\sup_{s\leq T}|U^{\epsilon,\psi,\varphi}(s,x)|^2\Big]<\infty$. Hence, uniformly over intervals $I$ with $|I|\leq\delta_n$,
\ce
\mE\left[\left|\int_I A^{\psi,\varphi}(s,x)U^{\epsilon,\psi,\varphi}(s,x)ds\right|^2\right]
\leq C\left(\int_I\|A^{\psi,\varphi}(s,x)\|ds\right)^2\longrightarrow0
\de
by absolute continuity of the Lebesgue integral. For the martingale term, the BDG inequality and Definition \ref{admissible controls}(3) give
\ce
\mE\left[\left|\int_I\int_{\cO}\frac{\gamma(X^{\psi,\varphi}(s-,x),u)}{\sqrt{\epsilon}}
\epsilon\widetilde N^{\epsilon^{-1}\varphi}(ds,du)\right|^2\right]
\leq C|I|.
\de
Thus the Aldous increments tend to zero in probability, and tightness follows from Lemma \ref{Aldous}.

{\bf Step 5:}

By {\bf Steps 3 and 4}, every sequence has a subsequence along which $(U^{\epsilon,\psi,\varphi},P^{\epsilon,\psi,\varphi})$ converges in distribution to a limit $(\bar{U}^{\psi,\varphi},\bar{P}^{\psi,\varphi})$. We now identify every such limit with $(U^{\psi,\varphi},P^{\psi,\varphi})$ in law.

By Skorokhod's representation theorem, we can construct these processes on a new probability space $(\tilde{\Omega},\tilde{\sF},\tilde{\mP})$. The resulting processes $(\tilde{U}^{\epsilon,\psi,\varphi},\tilde{P}^{\epsilon,\psi,\varphi})$ and $(\tilde{U}^{\psi,\varphi},\tilde{P}^{\psi,\varphi})$ have the following properties:

\begin{enumerate}
\item
$(\tilde{U}^{\epsilon,\psi,\varphi},\tilde{P}^{\epsilon,\psi,\varphi})$ converges in $\cD(\mR^+;\mR^{2d})$ to $(\tilde{U}^{\psi,\varphi},\tilde{P}^{\psi,\varphi})$, $\tilde\mP$-a.s.
\item
$(\tilde{U}^{\epsilon,\psi,\varphi},\tilde{P}^{\epsilon,\psi,\varphi})$ has the same law as $(U^{\epsilon,\psi,\varphi},P^{\epsilon,\psi,\varphi})$.
\item
The pair $(\tilde{U}^{\psi,\varphi},\tilde{P}^{\psi,\varphi})$ has the same law as $(\bar{U}^{\psi,\varphi},\bar{P}^{\psi,\varphi})$.
\end{enumerate}

As can be seen from {\bf Step 3}, $\bar{P}^{\psi,\varphi}$ is a continuous Gaussian martingale with quadratic variation
\ce
\int_0^t\tilde{\sigma}(X^{\psi,\varphi}(s,x))(\tilde{\sigma}(X^{\psi,\varphi}(s,x)))^*ds,
\de
and hence $\tilde{P}^{\psi,\varphi}$ is also a continuous Gaussian martingale with the same quadratic variation. In particular, $\tilde{P}^{\psi,\varphi}$ has a continuous version. Therefore since
\ce
\lim_{\epsilon\downarrow0}\tilde{P}^{\epsilon,\psi,\varphi}=\tilde{P}^{\psi,\varphi}\quad\text{in}\quad\cD(\mR^+;\mR^d),\quad\text{$\tilde{\mP}$-a.s.},
\de
in view of \cite[Chapter VI, Proposition 1.17]{JS}, we have
\ce
\lim_{\epsilon\downarrow0}\sup_{t\in[0,T]}|\tilde{P}^{\epsilon,\psi,\varphi}(t,x)-\tilde{P}^{\psi,\varphi}(t,x)|=0,\quad\text{$\tilde{\mP}$-a.s.}
\de
Similarly, we also have
\ce
\lim_{\epsilon\downarrow0}|\tilde{U}^{\epsilon,\psi,\varphi}(t_0,x)-\tilde{U}^{\psi,\varphi}(t_0,x)|=0,\quad\text{$\tilde{\mP}$-a.s.}
\de
for any $t_0\in\cS:=\{t\in[0,T]:\tilde{U}^{\psi,\varphi}(t+,x)=\tilde{U}^{\psi,\varphi}(t-,x)\}$.

{\bf Step 6:}

Passing to the limit along the selected subsequence in the preceding equations gives
\ce
\begin{cases}
\tilde{U}^{\psi,\varphi}(t_0,x)=\int_0^{t_0}\nabla b(X^{\psi,\varphi}(s,x))\tilde{U}^{\psi,\varphi}(s,x)ds\\
\quad+\int_0^{t_0}\nabla\sigma(X^{\psi,\varphi}(s,x))\tilde{U}^{\psi,\varphi}(s,x)\psi(s)ds\\
\quad+\int_0^{t_0}\int_{\cO}\nabla\gamma(X^{\psi,\varphi}(s,x),u)\tilde{U}^{\psi,\varphi}(s,x)(\varphi(s,u)-1)\mu(ds,du)\\
\quad+\tilde{P}^{\psi,\varphi}(t_0,x),\\
\tilde{P}^{\psi,\varphi}(t_0,x)=\int_0^{t_0}\tilde{\sigma}(X^{\psi,\varphi}(s,x))d\tilde{W}(s).
\end{cases}
\de
Since $\cS$ is dense in $[0,T]$, right-continuity extends these identities to every $t\in[0,T]$. Pathwise uniqueness for Eq. (\ref{SDE limit}) therefore identifies every subsequential limit in law with the unique solution $(U^{\psi,\varphi},P^{\psi,\varphi})$. This proves that $(U^{\epsilon,\psi,\varphi},P^{\epsilon,\psi,\varphi})$ converges in distribution to $(U^{\psi,\varphi},P^{\psi,\varphi})$, which is the conclusion stated in {\bf Part II}, {\bf Step 1}.

{\bf Step 7:}

Now let $V^{\psi,\varphi}$ be the solution of the following SDE:
\ce
\begin{cases}
dV^{\psi,\varphi}(t,x)=\nabla b(X^{\psi,\varphi}(t,x))V^{\psi,\varphi}(t,x)dt+\nabla\sigma(X^{\psi,\varphi}(t,x))V^{\psi,\varphi}(t,x)\psi(t)dt\\
\quad\quad\quad\quad\quad\quad+\int_{\cO}\nabla\gamma(X^{\psi,\varphi}(t,x),u)V^{\psi,\varphi}(t,x)(\varphi(t,u)-1)\mu(dt,du)+dQ^{\psi,\varphi}(t,x),\\
dQ^{\psi,\varphi}(t,x)=\sigma(X^{\psi,\varphi}(t,x))dW(t),\\
V^{\psi,\varphi}(0,x)=Q^{\psi,\varphi}(0,x)=0\in\mR^d.
\end{cases}
\de

We apply the Skorokhod representation theorem jointly to $(U^\epsilon,P^\epsilon)$ and the Brownian motions $W$ and $\tilde W$, so that all processes below are defined on a common probability space with their joint laws preserved. Now set $\tilde{Z}^{\epsilon,\psi,\varphi}=\tilde{U}^{\epsilon,\psi,\varphi}+V^{\psi,\varphi}$ and $\tilde{Z}^{\psi,\varphi}=\tilde{U}^{\psi,\varphi}+V^{\psi,\varphi}$. By {\bf Step 5}, $\tilde Z^{\epsilon,\psi,\varphi}$ and $\tilde Z^{\psi,\varphi}$ have the same laws as $Z^{\epsilon,\psi,\varphi}$ and $Z^{\psi,\varphi}$, respectively, and $\tilde Z^{\epsilon,\psi,\varphi}$ converges in distribution to $\tilde Z^{\psi,\varphi}$. Consequently, $Z^{\epsilon,\psi,\varphi}$ converges in distribution to $Z^{\psi,\varphi}$.

{\bf Step 8:}

For arbitrary $k\in\mN$ and $p\geq2$, {\bf Part I} gives
\ce
\|Y^{\epsilon,\psi,\varphi}(t,x)-Z^{\epsilon,\psi,\varphi}(t,x)\|_{k,p}\rightarrow0.
\de
Together with {\bf Step 7}, this proves the two assertions of Lemma \ref{CLT solution}. No convergence of the $\sharp$-component of the Malliavin derivative to its $D$-component is required.
\end{proof}

For the proof of Theorem \ref{CLT density}, we also need quantitative nondegeneracy estimates for the controlled error process. The proof of the following lemma is given in Appendix~\ref{sec:appendix nondegeneracy}.

\bl\label{controlled nondegeneracy}
Assume ($\mathbf{L}_\infty$), {\bf (I)}, ($\mathbf{C_{\infty}}$) and ($\mathbf{H}$). Fix $t\in(0,T]$, $x\in\mR^d$ and $(\psi,\varphi)\in\cU_{\mathrm{ad}}^{\mathrm H}$ satisfying $\det \operatorname{Cov}[Z^{\psi,\varphi}(t,x)]>0$ and $\det\cG_\Gamma^{\psi,\varphi}(t,x)>0$. Then there exists $\epsilon_0\in(0,1]$ such that the following assertions hold for $0<\epsilon\leq\epsilon_0$, with constants that may depend on $t$, $x$ and the fixed control $(\psi,\varphi)$, but not on $\epsilon$.
\begin{enumerate}[{\rm (i)}]
\item The random vector $Y^{\epsilon,\psi,\varphi}(t,x)$ is nondegenerate. More precisely, for every $p>1$, there exist $C_p>0$ and $N_p<\infty$ such that the inverse of the determinant of the Malliavin covariance matrix of $Y^{\epsilon,\psi,\varphi}(t,x)$ satisfies
\ce
\|(\det\bar\Gamma[Y^{\epsilon,\psi,\varphi}(t,x)])^{-1}\|_p
\leq C_p\epsilon^{-N_p}.
\de
\item For every $k\in\mN$ and $r>1$, there are $C_{k,r}>0$ and $N_{k,r}<\infty$ such that
\ce
\|Y^{\epsilon,\psi,\varphi}(t,x)\|_{k,r}
\leq C_{k,r}\epsilon^{-N_{k,r}}.
\de
Likewise, for every multi-index $\alpha$, there are $C_{\alpha,r}>0$ and $N_{\alpha,r}<\infty$ such that
\ce
\|H_{\alpha}(Y^{\epsilon,\psi,\varphi}(t,x),1)\|_r
\leq C_{\alpha,r}\epsilon^{-N_{\alpha,r}}.
\de
Consequently, there are $k\in\mN$, $r>1$ and $N,C>0$ for which
\ce
\|\delta_0(Y^{\epsilon,\psi,\varphi}(t,x))\|_{-2k,r}
\leq C\epsilon^{-N}.
\de
\item For every multi-index $\alpha$ and every $r>1$, the following uniform estimate holds:
\ce
\sup_{0<\epsilon\leq\epsilon_0}
\|H_{\alpha}(Y^{\epsilon,\psi,\varphi}(t,x),1)\|_r<\infty.
\de
In particular, the random variables $H_{\alpha}(Y^{\epsilon,\psi,\varphi}(t,x),1)$, indexed by $0<\epsilon\leq\epsilon_0$, are uniformly integrable.
\end{enumerate}
\el

\subsection{Completion of the proof of Theorem \ref{CLT density}}

Fix $t\in(0,T]$, $x\in\mR^d$ and $(\psi,\varphi)\in\cU_{\mathrm{ad}}^{\flat,\mathrm H}$ with $\det \operatorname{Cov}[Z^{\psi,\varphi}(t,x)]>0$ and $\det\cG_\Gamma^{\psi,\varphi}(t,x)>0$. We first prove the convergence of the density in part (i), and then establish \eqref{Girsanov exponential negligibility}, \eqref{controlled Dirac polynomial bound}, \eqref{Girsanov Sobolev bound} and \eqref{Girsanov polynomial Sobolev bound} in part (ii), in that order.

For $Y^{\epsilon,\psi,\varphi}(t,x)$, part (ii) of Lemma \ref{controlled nondegeneracy} gives $Y^{\epsilon,\psi,\varphi}(t,x)\in\mD^{\infty}(\mR^d)$, and part (i) gives $\|(\det\bar\Gamma[Y^{\epsilon,\psi,\varphi}(t,x)])^{-1}\|_p<\infty$ for every $p$. Thus $Y^{\epsilon,\psi,\varphi}(t,x)$ is nondegenerate, and Lemma \ref{criterion} shows that its law has a smooth density. The vector $Z^{\psi,\varphi}(t,x)$ is centered Gaussian with the invertible covariance computed in Theorem \ref{rate function}. In particular,
\ce
p_{Z^{\psi,\varphi}(t,x)}(0)
=(2\pi)^{-d/2}\big(\det \operatorname{Cov}[Z^{\psi,\varphi}(t,x)]\big)^{-1/2}>0.
\de

For any $\xi\in\mR^d$, define the characteristic functions
\ce
\widehat p_{Y^{\epsilon,\psi,\varphi}}(\xi)
&:=&\mE\Big[\exp\big\{i\langle\xi,Y^{\epsilon,\psi,\varphi}(t,x)\rangle\big\}\Big],\\
\widehat p_{Z^{\psi,\varphi}}(\xi)
&:=&\mE\Big[\exp\big\{i\langle\xi,Z^{\psi,\varphi}(t,x)\rangle\big\}\Big].
\de
{\bf Part I} of the proof of Lemma \ref{CLT solution} gives
\ce
\lim_{\epsilon\downarrow0}
\|Y^{\epsilon,\psi,\varphi}(t,x)-Z^{\epsilon,\psi,\varphi}(t,x)\|_p=0,
\de
while {\bf Part II} gives $Z^{\epsilon,\psi,\varphi}(t,x)\Longrightarrow Z^{\psi,\varphi}(t,x)$. Hence $Y^{\epsilon,\psi,\varphi}(t,x)\Longrightarrow Z^{\psi,\varphi}(t,x)$ and
\be\label{characteristic convergence}
\widehat p_{Y^{\epsilon,\psi,\varphi}}(\xi)\longrightarrow\widehat p_{Z^{\psi,\varphi}}(\xi),
\qquad \xi\in\mR^d .
\ee
For every multi-index $\alpha$, Lemma \ref{IPF} yields
\ce
\xi^\alpha\widehat p_{Y^{\epsilon,\psi,\varphi}}(\xi)
=(-i)^{|\alpha|}\mE\Big[
\exp\big\{i\langle\xi,Y^{\epsilon,\psi,\varphi}(t,x)\rangle\big\}
H_\alpha(Y^{\epsilon,\psi,\varphi}(t,x),1)\Big].
\de
Consequently, part (iii) of Lemma \ref{controlled nondegeneracy} implies that, for every $k\in\mN$, there is $C_k>0$ such that
\ce
\sup_{0<\epsilon\leq\epsilon_0}
(1+|\xi|^2)^k|\widehat p_{Y^{\epsilon,\psi,\varphi}}(\xi)|\leq C_k,
\qquad \xi\in\mR^d .
\de
Choosing $k>d/2$, we have $(1+|\xi|^2)^{-k}\in L^1(\mR^d)$ and obtain the following bound, uniform in $\epsilon$:
\ce
|\widehat p_{Y^{\epsilon,\psi,\varphi}}(\xi)|\leq C_k(1+|\xi|^2)^{-k},
\qquad 0<\epsilon\leq\epsilon_0 .
\de
The Fourier inversion, \eqref{characteristic convergence} and the dominated convergence therefore theorem yield
\ce
p_{Y^{\epsilon,\psi,\varphi}(t,x)}(0)
&=&(2\pi)^{-d}\int_{\mR^d}\widehat p_{Y^{\epsilon,\psi,\varphi}}(\xi)d\xi\\
&\longrightarrow&(2\pi)^{-d}\int_{\mR^d}\widehat p_{Z^{\psi,\varphi}}(\xi)d\xi
=p_{Z^{\psi,\varphi}(t,x)}(0).
\de
This proves part (i) and verifies hypothesis {\bf (L1)} with $Z^{\psi,\varphi}(t,x)$ in the role of $\cN[\psi,\varphi]$.

Now we are in a position to prove part (ii). First, we prove the exponential-tail estimate \eqref{Girsanov exponential negligibility}. It is easy to see that the stochastic integral $\sqrt{\epsilon}\int_0^T\psi(s)dW(s)$ in \eqref{controlled Girsanov remainder} is centered Gaussian with variance $\epsilon\int_0^T\|\psi(s)\|^2ds$. If this variance is nonzero, the Gaussian tail estimate gives
\ce
\mP\left(\left|\sqrt{\epsilon}\int_0^T\psi(s)dW(s)\right|>\eta\right)
\leq2\exp\left\{-\frac{\eta^2}{2\epsilon\int_0^T\|\psi(s)\|^2ds}\right\}.
\de
If the variance is zero, the probability on the left vanishes. For the jump term, the moment-generating function of the compensated Poisson integral satisfies
\ce
&&\log\mE\Big[\exp\big\{\lambda\int_{(0,T]\times\Xi}
\log(\varphi(s,x))\epsilon\widetilde N^{\epsilon^{-1}\varphi}(ds,dx)\big\}\Big]\\
&=&\epsilon^{-1}\int_{(0,T]\times\Xi}
\big(e^{\epsilon\lambda\log\varphi(s,x)}-1
-\epsilon\lambda\log\varphi(s,x)\big)
\varphi(s,x)\mu(ds,dx).
\de
Whenever $\epsilon|\lambda|\,\|\log\varphi\|_\infty\leq1$, the inequality $e^u-1-u\leq e u^2/2$ for $|u|\leq1$ bounds the right-hand side by
\ce
\frac e2\epsilon\lambda^2
\int_{(0,T]\times\Xi}(\log\varphi(s,x))^2
\varphi(s,x)\mu(ds,dx).
\de
Because $(\psi,\varphi)$ is a bounded deterministic admissible control, $\log\varphi$ is bounded and vanishes outside a set of finite $\mu$-measure, so this integral is finite. The Chernoff inequality with $\lambda=c/\epsilon$, for a sufficiently small constant $c>0$, applied to both $\log\varphi$ and $-\log\varphi$, therefore gives constants $c_\eta,C_\eta>0$ such that
\ce
\mP\left(\left|\int_{(0,T]\times\Xi}\log(\varphi(s,x))
\epsilon\widetilde N^{\epsilon^{-1}\varphi}(ds,dx)\right|>\eta\right)
\leq C_\eta e^{-c_\eta/\epsilon}.
\de
Set
\ce
G_{T,W}^{\epsilon}(\psi)&:=&\sqrt{\epsilon}\int_0^T\psi(s)dW(s),\\
G_{T,N}^{\epsilon}(\varphi)&:=&\int_{(0,T]\times\Xi}
\log(\varphi(s,x))\epsilon\widetilde N^{\epsilon^{-1}\varphi}(ds,dx).
\de
Then $G_T^{\epsilon}(\psi,\varphi)=G_{T,W}^{\epsilon}(\psi)+G_{T,N}^{\epsilon}(\varphi)$, and hence
\ce
\{|G_T^{\epsilon}(\psi,\varphi)|>\eta\}
\subset\{|G_{T,W}^{\epsilon}(\psi)|>\eta/2\}
\cup\{|G_{T,N}^{\epsilon}(\varphi)|>\eta/2\}.
\de
Combining this inclusion with the two tail estimates above yields
\ce
\limsup_{\epsilon\downarrow0}\epsilon\log
\mP(|G_T^{\epsilon}(\psi,\varphi)|>\eta)<0,
\de
which proves \eqref{Girsanov exponential negligibility}.

Second, we prove the Dirac estimate \eqref{controlled Dirac polynomial bound}. Part (ii) of Lemma \ref{controlled nondegeneracy} provides $k\in\mN$, $r>1$ and $N,C>0$ such that
\ce
\|\delta_0(Y^{\epsilon,\psi,\varphi}(t,x))\|_{-2k,r}
\leq C\epsilon^{-N},
\de
which is precisely \eqref{controlled Dirac polynomial bound}.

Third, we prove the Sobolev bound \eqref{Girsanov Sobolev bound}. The Gaussian tail estimate for $G_{T,W}^{\epsilon}(\psi)$ and the exponential-moment bound for $G_{T,N}^{\epsilon}(\varphi)$ give, for every $q\geq2$,
\be\label{Girsanov zeroth order estimate}
\sup_{0<\epsilon\leq1}\|G_T^{\epsilon}(\psi,\varphi)\|_q<\infty .
\ee
Next, we estimate the $2r'$-moments of the higher-order Malliavin derivatives $\cD^jG_T^{\epsilon}(\psi,\varphi)$ by computing their components in the decomposition $\cD=\sharp\oplus D$. For the Brownian component, it is obvious that
\be\label{Girsanov Malliavin Wiener component}
D^WG_T^{\epsilon}(\psi,\varphi)=\sqrt\epsilon\,\psi,
\qquad (D^W)^jG_T^{\epsilon}(\psi,\varphi)=0\quad(j\geq2).
\ee
The $D^{\tilde W}$-term is zero because $G_T^{\epsilon}(\psi,\varphi)$ is independent of $\tilde W$. For the Poisson component, the definition of $\sharp$ gives, for every $j\geq1$,
\be\label{Girsanov Malliavin Poisson component}
(G_T^{\epsilon}(\psi,\varphi))^{j\sharp}
&=&\epsilon\int_{(0,T]\times\Xi\times R^j}
(\log\varphi)^{j\flat}(s,x)\no\\
&&\qquad\times(N^{\epsilon^{-1}\varphi}\odot\rho^{\odot j})(ds,dx,dr).
\ee
All mixed components of the higher-order Malliavin derivatives vanish. Indeed, applying $\sharp$ to the stochastic integral $\sqrt{\epsilon}\int_0^T\psi(s)dW(s)$ gives zero, while applying $D^W$ or $D^{\tilde W}$ to the Poisson integral gives zero. Iterating these observations shows that every mixed component of $\cD^jG_T^{\epsilon}(\psi,\varphi)$ vanishes. For $q\geq2$, decomposing the uncompensated integral on the right of \eqref{Girsanov Malliavin Poisson component} into a compensated integral and its compensator, and applying the BDG inequality, gives
\be\label{Girsanov moment estimate}
&&\left\|\epsilon\int_{(0,T]\times\Xi\times R^j}h(s,x,r)
(N^{\epsilon^{-1}\varphi}\odot\rho^{\odot j})(ds,dx,dr)\right\|_q\no\\
&\leq&\|h\|_{L^1(\varphi\mu\otimes\rho^{\odot j})}
+C_q\sqrt\epsilon\,\|h\|_{L^2(\varphi\mu\otimes\rho^{\odot j})}
+C_q\epsilon^{1-1/q}\|h\|_{L^q(\varphi\mu\otimes\rho^{\odot j})}.
\ee
Taking $h=(\log\varphi)^{j\flat}$ and $q=2r'$ in \eqref{Girsanov moment estimate}, and using \eqref{regular controls}, bounds the Poisson components in \eqref{Girsanov Malliavin Poisson component} in $L^{2r'}$ uniformly in $\epsilon$. Combining this with \eqref{Girsanov zeroth order estimate} and \eqref{Girsanov Malliavin Wiener component} proves \eqref{Girsanov Sobolev bound}.

Finally, the uniform bound \eqref{Girsanov Sobolev bound} implies \eqref{Girsanov polynomial Sobolev bound} by enlarging $C$ and using any positive exponent $N$, for example the exponent in \eqref{controlled Dirac polynomial bound}. The estimates \eqref{Girsanov exponential negligibility}, \eqref{controlled Dirac polynomial bound}, \eqref{Girsanov Sobolev bound} and \eqref{Girsanov polynomial Sobolev bound} verify hypothesis {\bf (L2)} and complete the proof of Theorem \ref{CLT density}.

\section{Precise estimate on the Malliavin covariance matrix}\label{sec:precise}

In this section, we derive the following estimate for the Malliavin covariance matrix $\bar{\Gamma}[X^\epsilon(t,x)]$.

\bt\label{precise estimate}
Under the assumptions ($\mathbf{L}_\infty$), {\bf (I)}, ($\mathbf{C_{\infty}}$) and ($\mathbf{H}$), for every $t\in(0,T]$, $x\in\mR^d$ and $1\leq p<\infty$ there exists $1\leq N_p<\infty$ such that $\|(\det\bar{\Gamma}[X^{\epsilon}(t,x)])^{-1}\|_p\leq\epsilon^{-N_p}$.
\et

The proof uses several auxiliary results.

\subsection{Auxiliary results}

Let $J^{\epsilon}(t,x):=\nabla X^{\epsilon}(t,x)$ be the Jacobian matrix of $X^{\epsilon}(t,x)$, which solves the following linear matrix-valued SDE with jumps:
\be\label{Jacobian}
J^{\epsilon}(t,x)&=&I+\int_0^t\nabla b(X^{\epsilon}(s,x))J^{\epsilon}(s,x)ds+\sqrt{\epsilon}\int_0^t\nabla \sigma_k(X^{\epsilon}(s,x))J^{\epsilon}(s,x)dW^k(s)\no\\
&&+\int_0^t\int_{\cO}\nabla_z\gamma(X^{\epsilon}(s-,x),u)J^{\epsilon}(s-,x)(\epsilon N^{\epsilon^{-1}}(ds,du)-\mu(ds,du)).
\ee
Under Assumption $\mathbf{(C_{\infty})}$, the matrix $J^{\epsilon}(t,x)$ is invertible. Let $K^\epsilon(t,x)$ denote its inverse. It\^{o}'s formula shows that $K^\epsilon(t,x)$ solves the following linear matrix-valued SDE with jumps:
\ce
K^{\epsilon}(t,x)&=&I-\int_0^tK^{\epsilon}(s,x)(\nabla b(X^{\epsilon}(s,x))-\epsilon(\nabla\sigma_k)^2(X^{\epsilon}(s,x)))ds\\
&&-\sqrt{\epsilon}\int_0^tK^{\epsilon}(s,x)\nabla\sigma_k(X^{\epsilon}(s,x))dW^k(s)\\
&&+\int_0^t\int_{\cO}K^{\epsilon}(s-,x)([\nabla\phi_u^{\epsilon}(X^{\epsilon}(s-,x))]^{-1}-I)(N^{\epsilon^{-1}}(ds,du)-\epsilon^{-1}\mu(ds,du))\\
&&-\int_0^t\int_{\cO}K^{\epsilon}(s-,x)([\nabla\phi_u^{\epsilon}(X^{\epsilon}(s-,x))]^{-1}-I)\nabla_z\gamma(X^{\epsilon}(s-,x),u)\mu(ds,du).
\de

Fixing $\delta\in(0,1)$, we define
\ce
L_{\delta}^{\epsilon}(t):=\int_{|u|\leq\delta}u(N^{\epsilon^{-1}}(t,du)-\epsilon^{-1}\mu(t,du)),\quad \widehat{L}_{\delta}^{\epsilon}(t):=\int_{|u|>\delta}uN^{\epsilon^{-1}}(t,du).
\de
Clearly, $L_{\delta}^{\epsilon}(t)$ and $\widehat{L}_{\delta}^{\epsilon}(t)$ are independent. Let us fix a path $\hbar$ with finitely many jumps on any finite time interval. Let $X_{\delta}^{\epsilon,\hbar}(t,x)$ solve the following SDE with jumps:
\ce
&&X_{\delta}^{\epsilon,\hbar}(t,x)\\
&=&x+\int_0^tb(X_{\delta}^{\epsilon,\hbar}(s,x))ds+\sqrt{\epsilon}\int_0^t\sigma_k(X_{\delta}^{\epsilon,\hbar}(s,x))dW^k(s)\\
&&+\epsilon\sum_{s\in[0,t]}\gamma(X_{\delta}^{\epsilon,\hbar}(s-,x),\Delta\hbar(s))+\int_0^t\int_{|u|\leq\delta}\gamma(X_{\delta}^{\epsilon,\hbar}(s-,x),u)(\epsilon N^{\epsilon^{-1}}(ds,du)-\mu(ds,du)).
\de
Let also $K_{\delta}^{\epsilon,\hbar}(t,x):=[\nabla X_{\delta}^{\epsilon,\hbar}(t,x)]^{-1}$. Then, $X^{\epsilon}(t,x)=X_{\delta}^{\epsilon,\hbar}(t,x)|_{\hbar=\widehat{L}_{\delta}^{\epsilon}}$ and $K^{\epsilon}(t,x)=K_{\delta}^{\epsilon,\hbar}(t,x)|_{\hbar=\widehat{L}_{\delta}^{\epsilon}}$. Now we set
\ce
X_{\delta}^{\epsilon}(t,x):=X_{\delta}^{\epsilon,0}(t,x),\quad K_{\delta}^{\epsilon}(t,x):=K_{\delta}^{\epsilon,0}(t,x).
\de
The processes $X_{\delta}^{\epsilon}(t,x)$ and $K_{\delta}^{\epsilon}(t,x)$ solve the following SDEs with jumps, respectively:
\ce
X_{\delta}^{\epsilon}(t,x)&=&x+\int_0^tb(X_{\delta}^{\epsilon}(s,x))ds+\sqrt{\epsilon}\int_0^t\sigma_k(X_{\delta}^{\epsilon}(s,x))dW^k(s)\\
&&+\int_0^t\int_{|u|\leq\delta}\gamma(X_{\delta}^{\epsilon}(s-,x),u)(\epsilon N^{\epsilon^{-1}}(ds,du)-\mu(ds,du))
\de
and
\ce
K_{\delta}^{\epsilon}(t,x)&=&I-\int_0^tK_{\delta}^{\epsilon}(s,x)(\nabla b(X_{\delta}^{\epsilon}(s,x))-\epsilon(\nabla\sigma_k)^2(X_{\delta}^{\epsilon}(s,x)))ds\\
&&-\sqrt{\epsilon}\int_0^tK_{\delta}^{\epsilon}(s,x)\nabla\sigma_k(X_{\delta}^{\epsilon}(s,x))dW^k(s)\\
&&+\int_0^t\int_{|u|\leq\delta}K_{\delta}^{\epsilon}(s-,x)((\nabla\phi_u^{\epsilon}(X_{\delta}^{\epsilon}(s-,x)))^{-1}-I)(N^{\epsilon^{-1}}(ds,du)-\epsilon^{-1}\mu(ds,du))\\
&&-\int_0^t\int_{|u|\leq\delta}K_{\delta}^{\epsilon}(s-,x)([\nabla\phi_u^{\epsilon}(X_{\delta}^{\epsilon}(s-,x))]^{-1}-I)\nabla_z\gamma(X_{\delta}^{\epsilon}(s-,x),u)\mu(ds,du).
\de

We also use the following explicit formula for the carr\'{e} du champ matrix of $X^\epsilon(t,x)$.

\bl\label{carre du champ operator}
For all $t\in[0,1]$,
\ce
&&\bar{\Gamma}[X^{\epsilon}(t,x)]\\
&=&J^{\epsilon}(t,x)(\epsilon\int_0^tK^{\epsilon}(s,x)\sigma(X^{\epsilon}(s,x))(\sigma(X^{\epsilon}(s,x)))^*(K^{\epsilon}(s,x))^*ds\\
&&+\epsilon^2\int_0^t\int_{\cO}K^{\epsilon}(s-,x)\nabla_u\gamma(X^{\epsilon}(s-,x),u)\\
&&(\nabla_u\gamma(X^{\epsilon}(s-,x),u))^*(K^{\epsilon}(s-,x))^*\zeta(u)N^{\epsilon^{-1}}(ds,du))(J^{\epsilon}(t,x))^*.
\de
\el

\begin{proof}
Let $(\alpha,u)\in[0,T]\times\cO$ and set $X_{(\alpha,u)}^{\epsilon}(t,x)=\varepsilon_{(\alpha,u)}^+X^{\epsilon}(t,x)$. Then
\ce
X_{(\alpha,u)}^{\epsilon}(t,x)&=&x+\epsilon\gamma(X_{(\alpha,u)}^{\epsilon}(\alpha-,x),u)+\int_{(\alpha,t]}b(X_{(\alpha,u)}^{\epsilon}(s,x))ds\\
&&+\sqrt{\epsilon}\int_{(\alpha,t]}\sigma(X_{(\alpha,u)}^{\epsilon}(s,x))dW(s)\\
&&+\int_{(\alpha,t]}\int_{\cO}\gamma(X_{(\alpha,u)}^{\epsilon}(s-,x),u')(\epsilon N^{\epsilon^{-1}}(ds,du')-\mu(ds,du'))\\
&&+\int_0^{\alpha}b(X_{(\alpha,u)}^{\epsilon}(s,x))ds\\
&&+\sqrt{\epsilon}\int_0^{\alpha}\sigma(X_{(\alpha,u)}^{\epsilon}(s,x))dW(s)\\
&&+\int_0^{\alpha}\int_{\cO}\gamma(X_{(\alpha,u)}^{\epsilon}(s-,x),u')(\epsilon N^{\epsilon^{-1}}(ds,du')-\mu(ds,du')).
\de
Note that $X_{(\alpha,u)}^{\epsilon}(t,x)=X^{\epsilon}(t,x)$ for $t<\alpha$. Consequently,
\ce
&&(X_{(\alpha,u)}^{\epsilon}(t,x))^{\flat}\\
&=&\epsilon \gamma(X_{(\alpha,u)}^{\epsilon}(\alpha-,x),u)^{\flat}+\int_{(\alpha,t]}(b(X_{(\alpha,u)}^{\epsilon}(s,x))^{\flat}ds\\
&&+\sqrt{\epsilon}\int_{(\alpha,t]}\sigma(X_{(\alpha,u)}^{\epsilon}(s,x))^{\flat}dW(s)\\
&&+\int_{(\alpha,t]}\int_{\cO}\gamma(X_{(\alpha,u)}^{\epsilon}(s-,x),u)^{\flat}(\epsilon N^{\epsilon^{-1}}(ds,du')-\mu(ds,du')).
\de
Now define $J_{(\alpha,u)}^{\epsilon}(t,x)=\varepsilon_{(\alpha,u)}^+J^{\epsilon}(t,x)$ which satisfies the following SDE with jumps:
\ce
&&J_{(\alpha,u)}^{\epsilon}(t,x)\\
&=&I+\int_0^t\nabla b(X_{(\alpha,u)}^{\epsilon}(s,x))J_{(\alpha,u)}^{\epsilon}(s,x)ds+\sqrt{\epsilon}\int_0^t\nabla \sigma_k(X_{(\alpha,u)}^{\epsilon}(s,x))J_{(\alpha,u)}^{\epsilon}(s,x)dW^k(s)\no\\
&&+\int_0^t\int_{\cO}\nabla_z\gamma(X_{(\alpha,u)}^{\epsilon}(s-,x),u')J_{(\alpha,u)}^{\epsilon}(s-,x)(\epsilon N^{\epsilon^{-1}}(ds,du')-\mu(ds,du')),
\de
and its inverse $K_{(\alpha,u)}^{\epsilon}(t,x)=(J_{(\alpha,u)}^{\epsilon}(t,x))^{-1}$. Then for $(\alpha,u)\in[0,T]\times\cO$, the following relation is satisfied:
\ce
(X_{(\alpha,u)}^{\epsilon}(t,x))^{\flat}=J_{(\alpha,u)}^{\epsilon}(t,x)K_{(\alpha,u)}^{\epsilon}(\alpha-,x)\epsilon\gamma(X_{(\alpha,u)}^{\epsilon}(\alpha-,x),u)^{\flat}.
\de
Applying the annihilation operator $\varepsilon_{(\alpha,u)}^-$ now gives
\ce \varepsilon_{(\alpha,u)}^-(X_{(\alpha,u)}^{\epsilon}(t,x))^{\flat}=J^{\epsilon}(t,x)K^{\epsilon}(\alpha-,x)\epsilon\gamma(X^{\epsilon}(\alpha-,x),u)^{\flat}.
\de
Similarly, we also have
\ce
D_{\alpha}(X^{\epsilon}(t,x))=J^{\epsilon}(t,x)K^{\epsilon}(\alpha,x)\sqrt{\epsilon}\sigma(X^{\epsilon}(\alpha,x)).
\de
Finally, Proposition \ref{lent particle} and (\ref{gradient bottom}) yield
\ce
&&\bar{\Gamma}[X^{\epsilon}(t,x)]\\
&=&\|\cD X^{\epsilon}(t,x)\|_{\bH}^2\\
&=&\|DX^{\epsilon}(t,x)\|_{\bH_2}^2+\|X^{\epsilon,\sharp}(t,x)\|_{\bH_1}^2\\
&=&J^{\epsilon}(t,x)(\epsilon\int_0^tK^{\epsilon}(s,x)\sigma(X^{\epsilon}(s,x))(\sigma(X^{\epsilon}(s,x)))^*(K^{\epsilon}(s,x))^*ds\\
&&+\epsilon^2\int_0^t\int_{\cO}K^{\epsilon}(s-,x)\nabla_u\gamma(X^{\epsilon}(s-,x),u)\\
&&\times(\nabla_u\gamma(X^{\epsilon}(s-,x),u))^*(K^{\epsilon}(s-,x))^*\zeta(u)N^{\epsilon^{-1}}(ds,du))(J^{\epsilon}(t,x))^*,
\de
which proves the asserted formula.
\end{proof}

The following result follows from It\^{o}'s formula.

\bl\label{Ito formula}
Let $V$ be a vector field of class $\cC_p^{\infty}$. Then
\ce
&&K_{\delta}^{\epsilon}(t,x)V(X_{\delta}^{\epsilon}(t,x))\\
&=&V(x)+\int_0^tK_{\delta}^{\epsilon}(s,x)\cL_{\delta}^{\epsilon}V(X_{\delta}^{\epsilon}(s,x))ds\\
&&+\int_0^tK_{\delta}^{\epsilon}(s,x)[A_k^{\epsilon},V](X_{\delta}^{\epsilon}(s,x))dW^k(s)\\
&&+\int_0^t\int_{|u|\leq\delta}K_{\delta}^{\epsilon}(s-,x)([\nabla\phi_u^{\epsilon}(X_{\delta}^{\epsilon}(s-,x))]^{-1}V(\phi_u^{\epsilon}(X_{\delta}^{\epsilon}(s-,x)))\\
&&-V(X_{\delta}^{\epsilon}(s-,x)))(N^{\epsilon^{-1}}(ds,du)-\epsilon^{-1}\mu(ds,du)).
\de
\el

Write $J_\delta^\epsilon(t,x):=\nabla X_\delta^\epsilon(t,x)=(K_\delta^\epsilon(t,x))^{-1}$. The first bound below is obtained by applying the BDG inequality and the Gronwall inequality to the equations for $X^\epsilon$, $J^\epsilon$ and $K^\epsilon$. The second bound also uses the short-time exit probability estimates established in \cite[Lemma 3.1]{K2}.

\bl\label{moment estimate}
Under the assumption $\mathbf{(C_{\infty})}$, for any $p\geq1$ and $N\in\mN$, there exists a constant $C_N>0$ such that
\ce
\sup_{x\in\mR^d}\mE\Biggl[\sup_{t\in[0,1]}\biggl(\frac{|X^{\epsilon}(t,x)|^p}{(1+|x|)^p}+|J^{\epsilon}(t,x)|^p+|K^{\epsilon}(t,x)|^p\biggr)\Biggr]<\infty,
\de
and, for every $t\in[0,1]$,
\ce
\sup_{|x|\leq N}\mE\Big[\sup_{s\in[0,t]}\big(|X_{\delta}^{\epsilon}(s,x)-x|^p+|J_{\delta}^{\epsilon}(s,x)-I|^p\big)\Big]\leq C_Nt^{p/2}.
\de
It is worth noting that the restriction $|x|\leq N$ in the second estimate is essential, since under the present linear-growth assumptions the shift $X_\delta^\epsilon(s,x)-x$ cannot be estimated uniformly over all $x\in\mR^d$.
\el

This moment estimate yields the following stopping-time bound.

\bl\label{stopping time}
Define the stopping time
\ce
\tau_{\delta,R}^{\epsilon}(x):=\inf\{s\in[0,t];|X_{\delta}^{\epsilon}(s,x)-x|\geq R,~\text{or}~|J_{\delta}^{\epsilon}(s,x)-I|\geq\frac{1}{2}\}\wedge t.
\de
Then under the assumption $\mathbf{(C_{\infty})}$, for any $R>0$, $N\in\mN$ and $p\geq2$ there exists a positive constant $C$, depending only on $N$, $R$ and $p$, such that
\ce
\sup_{|x|\leq N}\mP(\tau_{\delta,R}^{\epsilon}(x)<s_0)\leq Cs_0^{p/2},
\qquad 0<s_0\leq t,\quad 0<\epsilon<1.
\de
In particular, taking $s_0=\epsilon^{\beta}$ gives $\mP(\tau_{\delta,R}^{\epsilon}(x)<\epsilon^{\beta})\leq C\epsilon^{(\beta p)/2}$ for every $\beta>0$.
\el

We need the following two lemmas. The first follows by the argument used to prove \cite[Lemma 2.5]{Z3}.

\bl\label{Zhang}
Let $h(s,u)$ and $\eta(s)$ be left-continuous $\sF_s$-adapted processes satisfying
\ce
0\leq h(s,u)\leq\eta(s),\quad|h(s,u)-h(s,0)|\leq\eta(s)|u|,\quad\forall|u|\leq1,
\de
and for any $p\geq2$,
\ce
\mE\Big[\sup_{s\in[0,1]}|\eta(s)|^p\Big]<\infty.
\de
Let $g(s)$ be a nonnegative measurable adapted process. Then under the assumption {\bf (I)}, there exist constants $c,\theta\in(0,1)$, $C_1,C_2\geq1$ such that for all $\lambda,p\geq1$ and $t\in(0,1)$,
\ce
&&\mE\Big[\exp\big\{-\lambda\int_0^tg(s)ds-\lambda\int_0^t\int_{\cO}h(s,u)\zeta(u)N^{\epsilon^{-1}}(ds,du)\big\}\Big]\\
&\leq&C_1\biggl(\mE\Big[\exp\big\{-c\lambda^{\theta}\int_0^t(g(s)+\epsilon^{-1}h(s,0))ds\big\}\Big]\biggr)^{1/2}+C_2\lambda^{-p}.
\de
\el

The following lemma is taken from \cite[Theorem 4.2]{Z2}. Its constants depend on the fixed small-jump variance $\int_{|u|\leq1}|u|^2\nu(du)$. Therefore its stated form is not uniform under the replacement $\nu\mapsto\epsilon^{-1}\nu$, and the scaling of the jump coefficient required here is carried out in the proof of Lemma~\ref{Norris lemma}.

\bl\label{Komatsu-Takeuchi estimate}
Let $(\Upsilon(t),t\geq0)$ and $(f(t),t\geq0)$ be two $d$-dimensional semimartingales given by
\ce
\Upsilon(t)=\Upsilon(0)+\int_0^{t\wedge\tau}f(s)ds+\int_0^tf_k(s)dW^k(s)+\int_0^t\int_{|u|\leq\delta}g(s,u)\widetilde{N}^{\epsilon^{-1}}(ds,du),\\
f(t)=f(0)+\int_0^{t\wedge\tau}f^0(s)ds+\int_0^tf_{0k}(s)dW^k(s)+\int_0^t\int_{|u|\leq\delta}g^0(s,u)\widetilde{N}^{\epsilon^{-1}}(ds,du),
\de
where $\delta\in(0,1]$, $\tau$ is a stopping time and $\Upsilon(t)$, $f(t)$, $f^0(t)$ and $g(t,u)$, $g^0(t,u)$ are c\`{a}dl\`{a}g $\sF_t$-adapted processes. Assume that for some $\iota\geq1$,
\ce
|\Upsilon(t)|^2\vee|f(t)|^2\vee|f^0(t)|^2\vee|f_k(t)|^2\vee|f_{0,k}(t)|^2\vee\sup_u\frac{|g(t,u)|^2\vee|g^0(t,u)|^2}{1\wedge|u|^2}\leq\iota.
\de
Then for any $\varepsilon,T\in(0,1]$, there exist positive random variables $\zeta_1$ and $\zeta_2$, with $\mE[\zeta_1]\leq1$ and $\mE[\zeta_2]\leq1$, such that
\ce
&&c_1\int_0^{T\wedge\tau}|f(t)|^2dt+c_2\int_0^T|f_k(t)|^2dt+c_3\int_0^T\int_{|u|\leq\delta}|g(t,u)|^2\nu(du)dt\\
&\leq&(\delta^{-1}+\varepsilon^{-1}+\delta^{-3/2}+\varepsilon^{-3/2})\int_0^T|\Upsilon(t)|^2dt\\
&&+\iota\delta^{1/2}(\log\zeta_1+\log\zeta_2)+\iota(\varepsilon+T\delta+\varepsilon\delta^{-1/2}+\varepsilon^{1/2}+T\delta^{1/2}),
\de
where $c_1,c_2,c_3\in(0,1)$ depend only on $\int_{|u|\leq1}|u|^2\nu(du)$.
\el

\subsection{Main estimates}

For a given vector field $V(z)$, we set
\ce
\Upsilon_{V,v,\delta}^{\epsilon}(t,x):=v^*K_{\delta}^{\epsilon}(t,x)V(X_{\delta}^{\epsilon}(t,x)).
\de
By Lemma \ref{Ito formula}, $\Upsilon_{V,v,\delta}^{\epsilon}(t,x)$ has the representation
\ce
\Upsilon_{V,v,\delta}^{\epsilon}(t,x)&=&y_{V,v,\delta}(x)+\int_0^tf_{V,v,\delta}^{\epsilon}(s,x)ds+\int_0^tg_{V,v,\delta,k}^{\epsilon}(s,x)dW^k(s)\\
&&+\int_0^t\int_{|u|\leq\delta}h_{V,v,\delta}^{\epsilon}(s,x,u)\widetilde{N}^{\epsilon^{-1}}(ds,du),
\de
where
\ce
y_{V,v,\delta}(x)&=&v^*V(x),\\
f_{V,v,\delta}^{\epsilon}(s,x)&=&v^*K_{\delta}^{\epsilon}(s,x)\cL_{\delta}^{\epsilon}V(X_{\delta}^{\epsilon}(s,x)),\\
g_{V,v,\delta,k}^{\epsilon}(s,x)&=&v^*K_{\delta}^{\epsilon}(s,x)[A_k^{\epsilon},V](X_{\delta}^{\epsilon}(s,x)),\\
h_{V,v,\delta}^{\epsilon}(s,x,u)&=&v^*K_{\delta}^{\epsilon}(s-,x)([\nabla\phi_u^{\epsilon}(X_{\delta}^{\epsilon}(s-,x))]^{-1}V(\phi_u^{\epsilon}(X_{\delta}^{\epsilon}(s-,x)))-V(X_{\delta}^{\epsilon}(s-,x))).
\de
Define
\ce
g_{V,v,\delta}^{\epsilon}&:=&(g_{V,v,\delta,1}^{\epsilon},\ldots,g_{V,v,\delta,n}^{\epsilon}),
\de
then
\ce
\qquad |g_{V,v,\delta}^{\epsilon}|^2:=\sum_{k=1}^n|g_{V,v,\delta,k}^{\epsilon}|^2.
\de
Let
\ce
\tilde{h}_{V,v,\delta}^{\epsilon}(s,x)=\nabla_uh_{V,v,\delta}^{\epsilon}(s,x,u)|_{u=0}.
\de
Direct calculation gives
\ce
|\tilde{h}_{V,v,\delta}^{\epsilon}(s,x)|^2=\sum_{j=1}^m|v^*K_{\delta}^{\epsilon}(s-,x)[\tilde{A}_j^{\epsilon},V](X_{\delta}^{\epsilon}(s-,x))|^2.
\de
It\^{o}'s formula also gives
\ce
f_{V,v,\delta}^{\epsilon}(t,x)&=&z_{V,v,\delta}(x)+\int_0^tf_{V,v,\delta}^{\epsilon,0}(s,x)ds+\int_0^tg_{V,v,\delta,k}^{\epsilon,0}(s,x)dW^k(s)\\
&&+\int_0^t\int_{|u|\leq\delta}h_{V,v,\delta}^{\epsilon,0}(s,x,u)\widetilde{N}^{\epsilon^{-1}}(ds,du),
\de
where
\ce
z_{V,v,\delta}(x)&=&v^*\cL_{\delta}^{\epsilon}V(x),\\
f_{V,v,\delta}^{\epsilon,0}(s,x)&=&v^*K_{\delta}^{\epsilon}(s,x)\cL_{\delta}^{\epsilon}(\cL_{\delta}^{\epsilon}V(X_{\delta}^{\epsilon}(s,x))),\\
g_{V,v,\delta,k}^{\epsilon,0}(s,x)&=&v^*K_{\delta}^{\epsilon}(s,x)[A_k^{\epsilon},\cL_{\delta}^{\epsilon}V](X_{\delta}^{\epsilon}(s,x)),\\
h_{V,v,\delta}^{\epsilon,0}(s,x,u)&=&v^*K_{\delta}^{\epsilon}(s-,x)([\nabla\phi_u^{\epsilon}(X_{\delta}^{\epsilon}(s-,x))]^{-1}\cL_{\delta}^{\epsilon}V(\phi_u^{\epsilon}(X_{\delta}^{\epsilon}(s-,x)))-\cL_{\delta}^{\epsilon}V(X_{\delta}^{\epsilon}(s-,x))).
\de

Taylor expansion about $u=0$ shows that there exists $\delta_0>0$ such that, for $0\leq|u|\leq\delta_0$,
\ce
h_{V,v,\delta}^{\epsilon}(t,x,u)=\tilde{h}_{V,v,\delta}^{\epsilon}(t,x)u+r_{V,v,\delta}^{\epsilon}(t,x,u),
\de
where $r_{V,v,\delta}^{\epsilon}(t,x,u)/|u|^2$ is bounded for any $0\leq|u|\leq\delta_0$. For $\varrho\in(0,1)$, define a stopping time
\ce
\tau_{v,\delta}^{\epsilon}(x):=\inf\{s\geq0;|v^*K_{\delta}^{\epsilon}(s,x)|^2\vee|X_{\delta}^{\epsilon}(s,x)|^{2n}>\delta^{-\varrho/2}\}.
\de
By estimate (\ref{order estimate}), there is a constant $\iota_0\geq1$ such that, for all $t\in[0,\tau_{v,\delta}^{\epsilon}(x)]$ and $0\leq|u|\leq1$,
\ce
|\Upsilon_{V,v,\delta}^{\epsilon}(t,x)|^2\leq\iota_0\delta^{-\varrho},\\
|f_{V,v,\delta}^{\epsilon}(t,x)|^2\leq\iota_0\delta^{-\varrho},\\
|g_{V,v,\delta,k}^{\epsilon}(t,x)|^2\leq\iota_0\delta^{-\varrho},\\
|h_{V,v,\delta}^{\epsilon}(t,x,u)|^2\leq\iota_0\delta^{-\varrho}|u|^2,\\
|f_{V,v,\delta}^{\epsilon,0}(t,x)|^2\leq\iota_0\delta^{-\varrho},\\
|g_{V,v,\delta,k}^{\epsilon,0}(t,x)|^2\leq\iota_0\delta^{-\varrho},\\
|h_{V,v,\delta}^{\epsilon,0}(t,x,u)|^2\leq\iota_0\delta^{-\varrho}|u|^2,\\
|r_{V,v,\delta}^{\epsilon}(t,x,u)|^2\leq\iota_0\delta^{-\varrho}|u|^4.
\de

The next result is a Norris-type estimate for $t\mapsto\Upsilon_{V,v,\delta}^{\epsilon}(t,x)$. For brevity, the indices $\epsilon,V,v,\delta$ are suppressed in $\Upsilon,f,g,h,\tilde h,r$.

\bl\label{Norris lemma}
Assume $\mathbf{(L_{\infty})}$, {\bf (I)} and $\mathbf{(C_{\infty})}$. There exist exponents $\beta_1,\beta_3\in(0,1)$ and $\beta_2\geq1$, depending only on $\alpha$, together with constants $C_1,c>0$ and $C_2(p)>0$, independent of $\epsilon,\delta,t,x$ and $v$, such that, for every $0\leq i\leq i_0$, $V\in\Sigma^{\mathrm n}_{\delta,i}$, $\delta\in(0,\delta_0)$, $t\in(0,1)$, $x\in\mR^d$, $|v|=1$ and $p\geq1$, the following estimates hold:
\begin{enumerate}[{\rm (i)}]
\item
\be\label{basic Norris}
&&\mP\biggl(\Big\{\int_0^t(|f|^2+|g|^2+|\tilde h|^2)ds\geq(t+1)\delta^{\beta_1}\Big\}\no\\
&&\qquad\cap\Big\{\int_0^t|\Upsilon|^2ds\leq(t+1)\delta^{\beta_2}\Big\}\biggr)\no\\
&\leq&C_1e^{-c(t+1)\delta^{-\beta_3}}+C_2(p)\delta^p .
\ee
\item For every $a\in(0,1]$, there exists $q_0=q_0(a,i)>0$ such that
\be\label{weighted Norris}
&&\mP\biggl(\Big\{\int_0^t(|f|^2+\epsilon^{-1}|g|^2+\epsilon^{-2}|\tilde h|^2)ds
\geq(t+1)\delta^{a^{i+1}\beta_1}\Big\}\no\\
&&\qquad\cap\Big\{\int_0^t|\Upsilon|^2ds\leq(t+1)\delta^{a^{i+1}\beta_2}\Big\}\biggr)\no\\
&\leq&C_1\exp\{-c\epsilon^{q_0}(t+1)\delta^{-a^{i+1}\beta_3}\}
+C_2(p)\epsilon^{-q_0}\delta^{a^{i+1}p}.
\ee
\end{enumerate}
All constants may be chosen uniformly over the finite normalized families, and $q_0$ may be chosen uniformly over the iteration.
\el

\begin{proof}
Write $m(\nu):=\int_{|u|\leq1}|u|^2\nu(du)$. With $\epsilon^{-1}\nu$ in place of $\nu$, the constants in Lemma \ref{Komatsu-Takeuchi estimate} may be chosen so that $c_1,c_2$ are independent of $m(\nu)$, while the jump coefficient satisfies the lower bound
\ce
c_3(\nu)\geq c\,m(\nu)^{-1},
\de
where $c>0$ is independent of $\epsilon$ and of the scaling $\nu\mapsto\epsilon^{-1}\nu$. Since the compensator of $N^{\epsilon^{-1}}$ on $|u|\leq\delta$ is $\epsilon^{-1}\mu=dt\,\nu_\epsilon(du)$ with $\nu_\epsilon:=\epsilon^{-1}\nu$, Lemma \ref{Komatsu-Takeuchi estimate} is applied to $\nu_\epsilon$. Moving the factor $\epsilon^{-1}$ in $\nu_\epsilon$ into the coefficient of the jump term gives
\ce
c_{3,\epsilon}:=c_3(\nu_\epsilon)\,\epsilon^{-1}
\geq c\,m(\nu_\epsilon)^{-1}\epsilon^{-1}
=c\,(\epsilon^{-1}m(\nu))^{-1}\epsilon^{-1}
=\frac{c}{m(\nu)},
\de
independently of $\epsilon$. The factor $\epsilon^{-1}$ of the compensator is thus absorbed, and no net power of $\epsilon$ enters. The functions $f,g,\tilde{h}$ and the constant $\iota_0$ already refer to the original process and are estimated uniformly in $\epsilon$ by \eqref{order estimate}.

Assumption {\bf (I)} implies that $\Psi(\delta)\geq C\delta^{2-\alpha}$ for sufficiently small $\delta$. Let $\eta_\delta$ be the minimum eigenvalue of $P_\delta$. Assumption {\bf (I)} also provides $\eta>0$ such that $\eta_\delta>\eta$.

Since $h(t,u)=\tilde{h}(t)u+r(t,u)$ with $r(t,u)=O(\epsilon|u|^2)$, we have for any $t\in[0,\tau]$ and $\delta\in(0,\delta_0]$
\ce
&&\int_{|u|\leq\delta}|h(t,u)|^2\nu(du)\\
&\geq&\frac{1}{2}\int_{|u|\leq\delta}|\tilde{h}(t)u|^2\nu(du)-\int_{|u|\leq\delta}|r(t,u)|^2\nu(du)\\
&\geq&\frac{1}{2}\Psi(\delta)\tilde{h}(t)P_{\delta}\tilde{h}^*(t)-\delta^2\epsilon^2\int_{|u|\leq\delta}\left|\frac{r(t,u)}{\epsilon|u|^2}\right|^2|u|^2\nu(du)\\
&\geq&C_1\delta^{2-\alpha}|\tilde{h}(t)|^2-C_2\epsilon^2\delta^{4-\alpha-\varrho}.
\de
Then using Lemma \ref{Komatsu-Takeuchi estimate} with
\ce
\Upsilon(t)&:=&\Upsilon(t\wedge\tau),\\
f(t)&:=&f(t\wedge\tau),\\
g(t)&:=&g(t)\mathbf1_{t\in[0,\tau]},\\
h(t,u)&:=&h(t,u)\mathbf1_{t\in[0,\tau]},\\
f^0(t)&:=&f^0(t\wedge\tau),\\
g^0(t)&:=&g^0(t)\mathbf1_{t\in[0,\tau]},\\
h^0(t,u)&:=&h^0(t,u)\mathbf1_{t\in[0,\tau]},\\
\iota&:=&\iota_0\delta^{-\varrho},
\de
we have for any $t\in[0,\tau]$ and $\delta\in(0,\delta_0]$
\ce
&&c_1\int_0^t|f(s)|^2ds+c_2\int_0^t|g(s)|^2ds+c_{3,\epsilon}C_1\delta^{2-\alpha}\int_0^t|\tilde{h}(s)|^2ds-C_3\epsilon^2\delta^{4-\alpha-\varrho}\\
&\leq&c_1\int_0^t|f(s)|^2ds+c_2\int_0^t|g(s)|^2ds+c_{3,\epsilon}\int_0^t\int_{|u|\leq\delta}|h(s,u)|^2\nu(du)ds\\
&\leq&(\delta^{-1}+\theta^{-1}+\delta^{-3/2}+\theta^{-3/2})\int_0^t|\Upsilon(s)|^2ds\\
&&+\iota_0\delta^{(1/2)-\varrho}(\log\zeta_1+\log\zeta_2)+\iota_0\delta^{-\varrho}(\theta+t\delta+\theta\delta^{-1/2}+\theta^{1/2}+t\delta^{1/2}),
\de
where $\theta\in(0,1]$ is the auxiliary parameter of Lemma \ref{Komatsu-Takeuchi estimate}, and $c_{3,\epsilon}$ is the coefficient defined above, which is bounded below independently of $\epsilon$. The error term carries the factor $\epsilon^2$ and is negligible.
Taking $\theta=\delta^5$, we obtain, for any $t\in[0,\tau]$ and $\delta\in(0,\delta_0]$,
\ce
&&c_1\int_0^t|f(s)|^2ds+c_2\int_0^t|g(s)|^2ds+c_{3,\epsilon}C_1\delta^{2-\alpha}\int_0^t|\tilde{h}(s)|^2ds-C_3\epsilon^2\delta^{4-\alpha-\varrho}\\
&\leq&4\iota_0\delta^{-15/2}\int_0^t|\Upsilon(s)|^2ds+\iota_0\delta^{(1/2)-\varrho}(\log\zeta_1+\log\zeta_2)+3\iota_0\delta^{(5/2)-\varrho}+2\iota_0t\delta^{(1/2)-\varrho}.
\de
Using $\epsilon\leq1$ and dividing both sides by $4\iota_0\delta^{(1/2)-\varrho}$ yields
\be\label{important inequality}
&&c_4\delta^{\varrho-(1/2)}\int_0^t|f(s)|^2ds+c_5\delta^{\varrho-(1/2)}\int_0^t|g(s)|^2ds+c_6\delta^{(3/2)+\varrho-\alpha}\int_0^t|\tilde{h}(s)|^2ds-C_3\delta^{(7/2)-\alpha}\no\\
&\leq&\delta^{\varrho-8}\int_0^t|\Upsilon(s)|^2ds+\frac{1}{4}(\log\zeta_1+\log\zeta_2)+\frac{3}{4}\delta^2+\frac{t}{2},
\ee
where $c_4,c_5,c_6>0$ are suitable constants. It follows by the H\"{o}lder inequality that
\ce
&&\sup_{x\in\mR^d}\sup_{|v|=1}\mE\Big[\exp\big\{
c_4\delta^{\varrho-1/2}\int_0^t|f(s)|^2ds\no\\
&&\qquad+c_5\delta^{\varrho-1/2}\int_0^t|g(s)|^2ds
+c_6\delta^{3/2+\varrho-\alpha}\int_0^t|\tilde h(s)|^2ds\no\\
&&\qquad-\delta^{\varrho-8}\int_0^t|\Upsilon(s)|^2ds\big\}
\mathbf1_{t\in[0,\tau]}\Big]\no\\
&\leq&\exp\{C_4\delta^{2\wedge(7/2-\alpha)}+t/2\}.
\de

The Chebyshev inequality now gives, for any $\beta\in(0,1)$,
\ce
&&\mP\biggl(\Big\{c_4\delta^{\varrho-(1/2)}\int_0^t|f(s)|^2ds+c_5\delta^{\varrho-(1/2)}\int_0^t|g(s)|^2ds+c_6\delta^{(3/2)+\varrho-\alpha}\int_0^t|\tilde{h}(s)|^2ds\\
&&\quad-\delta^{\varrho-8}\int_0^t|\Upsilon(s)|^2ds\geq(t+1)\delta^{-\beta/2}\Big\}\cap\Big\{t\in[0,\tau]\Big\}\biggr)\\
&\leq&\exp\{C_4\delta^{2\wedge((7/2)-\alpha)}+\frac{t}{2}-(t+1)\delta^{-\beta/2}\}.
\de
On the other hand, in view of Lemma \ref{moment estimate}, for any $p\geq1$,
\ce
\mP(t\geq\tau)&=&\mP\Big(\sup_{s\in[0,t]}\big(|v^*K_{\delta}^{\epsilon}(s,x)|^2\vee|X_{\delta}^{\epsilon}(s,x)|^{2n}\big)>\delta^{-\varrho/2}\Big)\\
&\leq&\delta^p\mE\Big[\sup_{s\in[0,t]}\big(|v^*K_{\delta}^{\epsilon}(s,x)|^2\vee|X_{\delta}^{\epsilon}(s,x)|^{2n}\big)^{2p/\varrho}\Big]\\
&\leq&C_5\delta^p.
\de
Consequently, for any $\beta\in(0,1)$, there exists a $\delta_0\in(0,1)$ such that for all $\delta\in(0,\delta_0)$, $t\in(0,1)$, $x\in\mR^d$, $|v|=1$ and $p\geq1$,
\ce
&&\mP\Big(\int_0^t|f(s)|^2ds+\int_0^t|g(s)|^2ds+\int_0^t|\tilde{h}(s)|^2ds\geq 2(t+1)\frac{\delta^{-\big((\varrho-(1/2))\wedge((3/2)+\varrho-\alpha)\big)-(\beta/2)}}{c_4\wedge c_5\wedge c_6},\\
&&\quad\int_0^t|\Upsilon(s)|^2ds\leq(t+1)\delta^{8-(\beta/2)-\varrho}\Big)\\
&\leq&\exp\{C_4\delta^{2\wedge((7/2)-\alpha)}+\frac{t}{2}-(t+1)\delta^{-\beta/2}\}+C_5\delta^p.
\de
Adjusting the constants and rescaling $\delta$, we have
\ce
&&\mP\Big(\int_0^t\big(|f(s)|^2+|g(s)|^2+|\tilde{h}(s)|^2\big)ds\geq (t+1)\delta^{\beta_1},\quad
\int_0^t|\Upsilon(s)|^2ds\leq(t+1)\delta^{\beta_2}\Big)\\
&\leq&C_6\exp\{C_4\delta^{\beta_0}-c(t+1)\delta^{-\beta_3}\}+C_7\delta^p,
\de
where $\beta_0=2\wedge((7/2)-\alpha)$ and $\beta_1,\beta_2,\beta_3$ are the exponents of the statement, obtained by the rescaling of $\delta$ from the original exponents
\ce
\kappa_1&=&-\big((\varrho-(1/2))\wedge((3/2)+\varrho-\alpha)\big)-(\beta/2),\\
\kappa_2&=&8-(\beta/2)-\varrho,\\
\kappa_3&=&\frac{\beta}{2}.
\de
Since $\alpha<2$, the minimum in $\kappa_1$ equals $\varrho-\frac12$, so that $\kappa_1=\frac12-\varrho-\frac\beta2$. Choosing $\varrho\in(0,\frac12)$ and $\beta\in(0,1)$ with $\varrho+\frac\beta2<\frac12$ gives $\kappa_1,\kappa_3\in(0,1)$ and $\kappa_2\geq1$, and since the rescaling of $\delta$ used above multiplies the exponents by a common positive factor, the exponents of the statement may be arranged to satisfy $\beta_1,\beta_3\in(0,1)$ and $\beta_2\geq1$. This proves (i).

For (ii), set $A:=(t+1)\delta^{a^{i+1}\beta_1}$ and $D:=(t+1)\delta^{a^{i+1}\beta_2}$. Since $\epsilon\leq1$,
\ce
&&\Big\{\int_0^t(|f|^2+\epsilon^{-1}|g|^2+\epsilon^{-2}|\tilde h|^2)ds\geq A\Big\}\no\\
&\subset&\Big\{\int_0^t|f|^2ds\geq A/3\Big\}
\cup\Big\{\int_0^t|g|^2ds\geq\epsilon A/3\Big\}
\cup\Big\{\int_0^t|\tilde h|^2ds\geq\epsilon^2A/3\Big\}.
\de
Let
\ce
\Lambda&:=&c_4\delta^{\varrho-(1/2)}\int_0^t|f|^2ds+c_5\delta^{\varrho-(1/2)}\int_0^t|g|^2ds
+c_6\delta^{(3/2)+\varrho-\alpha}\int_0^t|\tilde h|^2ds\no\\
&&-\delta^{\varrho-8}\int_0^t|\Upsilon|^2ds,
\de
that is, the exponent in the H\"{o}lder step of (i), where the small-jump cutoff is still $\delta$. The Chebyshev inequality and the stopping-time estimate of (i) give, for every $B>0$ and $p\geq1$,
\ce
\mP\biggl(\Big\{\Lambda\geq B\Big\}\cap\Big\{t\leq\tau\Big\}\biggr)\leq\exp\{C_4\delta^{\beta_0}+\tfrac t2-B\},
\qquad \mP(t\geq\tau)\leq C_5\delta^p,
\de
with constants uniform in $\delta$. Applying this with the rescaled parameter $\delta^{a^{i+1}}$, which only multiplies the exponents $\beta_0,\beta_1,\beta_2,\beta_3$ and $p$ by $a^{i+1}$, and using $\int_0^t|\Upsilon|^2ds\leq D$, the three events above force $\Lambda$ to exceed, respectively,
\ce
B_1=c(t+1)\delta^{-a^{i+1}\beta_3},\qquad B_2=c\epsilon(t+1)\delta^{-a^{i+1}\beta_3},\qquad B_3=c\epsilon^2(t+1)\delta^{-a^{i+1}\beta_3},
\de
because the weights $\epsilon^{-1},\epsilon^{-2}$ lower the thresholds by $\epsilon,\epsilon^2$. The Chebyshev inequality with $B=B_1,B_2,B_3$, together with $\epsilon\leq1$, $\delta^{a^{i+1}\beta_0}\leq1$ and $t<1$, then yields
\ce
&&\mP\biggl(\Big\{\int_0^t(|f|^2+\epsilon^{-1}|g|^2+\epsilon^{-2}|\tilde h|^2)ds\geq A\Big\}
\cap\Big\{\int_0^t|\Upsilon|^2ds\leq D\Big\}\biggr)\no\\
&\leq&C_1\exp\{-c\epsilon^2(t+1)\delta^{-a^{i+1}\beta_3}\}+C_5\epsilon^{-2}\delta^{a^{i+1}p},
\de
where $\epsilon^{-2}$ accounts for the two weights in the moment estimates and, since $\epsilon^{-2}\geq1$, also dominates the stopping-time term. Taking $q_0=2$ gives \eqref{weighted Norris}. The constants are uniform over $i$ because only finitely many normalized vector fields occur in the iteration, so $q_0$ may be chosen uniformly. This proves (ii).
\end{proof}

Let
\ce
\widetilde{\Theta}[X_{\delta}^{\epsilon,\hbar}(t,x)]&=&\int_0^tK_{\delta}^{\epsilon,\hbar}(s,x)(\sigma(X_{\delta}^{\epsilon,\hbar}(s,x))(\sigma(X_{\delta}^{\epsilon,\hbar}(s,x)))^*\\
&&+\nabla_u\gamma(X_{\delta}^{\epsilon,\hbar}(s,x),0)(\nabla_u\gamma(X_{\delta}^{\epsilon,\hbar}(s,x),0))^*)(K_{\delta}^{\epsilon,\hbar}(s,x))^*ds.
\de
In particular,
\ce
\widetilde{\Theta}[X^{\epsilon}(t,x)]&=&\int_0^tK^{\epsilon}(s,x)(\sigma(X^{\epsilon}(s,x))(\sigma(X^{\epsilon}(s,x)))^*\\
&&+\nabla_u\gamma(X^{\epsilon}(s,x),0)(\nabla_u\gamma(X^{\epsilon}(s,x),0))^*)(K^{\epsilon}(s,x))^*ds
\de
and
\ce
\widetilde{\Theta}[X_{\delta}^{\epsilon}(t,x)]&=&\int_0^tK_{\delta}^{\epsilon}(s,x)(\sigma(X_{\delta}^{\epsilon}(s,x))(\sigma(X_{\delta}^{\epsilon}(s,x)))^*\\
&&+\nabla_u\gamma(X_{\delta}^{\epsilon}(s,x),0)(\nabla_u\gamma(X_{\delta}^{\epsilon}(s,x),0))^*)(K_{\delta}^{\epsilon}(s,x))^*ds.
\de

The following lemma estimates the modified Malliavin covariance matrix $\widetilde{\Theta}[X_{\delta}^{\epsilon}(t,x)]$.

\bl\label{modify Malliavin covariance matrix small}
Under the assumptions $\mathbf{(L_{\infty})}$, {\bf (I)}, $\mathbf{(C_{\infty})}$ and {\bf (H)}, for every $N\in\mN$, there exist constants $\gamma\in(0,1)$, $q_0>0$, $\lambda_*>1$, $C_1,C_2\geq1$ and $c\in(0,1)$ such that, for all $t\in(0,1)$, $|x|\leq N$, $\lambda\geq\lambda_*$ and $p\geq1$,
\ce
&&\sup_{|v|=1}\mE\Big[\exp\big\{-\lambda v^*\widetilde{\Theta}
[X_{\lambda^{-(1-\gamma)/\beta_1}}^{\epsilon}(t,x)]v\big\}\Big]\no\\
&\leq&C_1\exp\{-c\epsilon^{q_0}(t+1)\lambda^{\gamma}\}
+C_2\epsilon^{-q_0}\lambda^{-p}.
\de
\el
\begin{proof}
This is the small-noise analogue of \cite[Lemma 4.8]{RZ2}. Define the full drift operator
\ce
\cL_0V=[A_0^{\epsilon},V]+\frac12\sum_{k=1}^n[A_k^{\epsilon},[A_k^{\epsilon},V]]
\de
and recursively
\ce
\Sigma_{0,0}&=&\Sigma_0,\\
\Sigma_{0,i}&=&\{\cL_0V,[A_k^{\epsilon},V],[\tilde A_j^{\epsilon},V]:
k=1,\ldots,n,\ j=1,\ldots,m,\ V\in\Sigma_{0,i-1}\}.
\de
Let $\Sigma_{0,i}^{\mathrm n}$ be given by the same recursion after replacing $A_k^\epsilon$ and $\tilde A_j^\epsilon$ by $\sigma_k$ and $\tilde\gamma_{\cdot,j}$ in all brackets, while retaining $A_0^\epsilon$ in the drift. Then $\Sigma_{0,i}^{\mathrm n}=\Sigma_i^{\mathrm n}$ for every $i$, so Assumption {\bf (H)} gives $\varsigma_N>0$ such that
\be\label{Hormander}
\sum_{i=0}^{i_0}\sum_{V\in\Sigma_{0,i}^{\mathrm n}}|v^*V(z)|^2
\geq\varsigma_N|v|^2,\qquad |z|\leq N,\quad |v|=1.
\ee
We use the normalized families in the iteration. This is consistent with Lemma \ref{Norris lemma}, which is stated for precisely these normalized fields and their associated semimartingales $\Upsilon_{V,v,\delta}^{\epsilon}$. The second estimate in \eqref{order estimate} gives
\ce
\left|[\nabla\phi_u^{\epsilon}(z)]^{-1}V(\phi_u^{\epsilon}(z))
-V(z)-\epsilon[\gamma(z,u),V(z)]\right|
\leq C\epsilon^2(1+|z|^n)|u|^2 .
\de
Multiplying this inequality by $\epsilon^{-1}$ and integrating over $|u|\leq\delta$ yields
\ce
|\cL_\delta^\epsilon V(z)-\cL_0V(z)|
&\leq&C\epsilon(1+|z|^n)\int_{|u|\leq\delta}|u|^2\nu(du)\\
&=&C\epsilon(1+|z|^n)\Psi(\delta),
\de
with $C$ independent of $\epsilon$ and $\delta$. Hence $\cL_\delta^\epsilon V\to\cL_0V$ locally uniformly as $\delta\downarrow0$, uniformly in $\epsilon$, and after shrinking $\delta_N$ we obtain, for $0<\delta<\delta_N$,
\be\label{Hormander modify}
\sum_{i=0}^{i_0}\sum_{V\in\Sigma_{\delta,i}^{\mathrm n}}|v^*V(z)|^2
\geq\varsigma_N'|v|^2,\qquad |z|\leq N,\quad |v|=1.
\ee

Fix $R=1$ and write $\tau:=\tau_{\delta,1}^{\epsilon}(x)$, where $\tau_{\delta,R}^{\epsilon}(x)$ is the stopping time in Lemma \ref{stopping time}. Thus, on $[0,\tau]$, we have $|X_\delta^\epsilon(s,x)-x|\leq1$ and $\|J_\delta^\epsilon(s,x)-I\|\leq\frac12$. In particular, $X_\delta^\epsilon(s,x)$ remains in the ball of radius $N+1$ when $|x|\leq N$. Put $a:=\beta_1/\beta_2\leq1$ and define
\ce
E_i:=\left\{\sum_{V\in\Sigma_{\delta,i}^{\mathrm n}}\int_0^t
|\Upsilon_{V,v,\delta}^{\epsilon}(s,x)|^2ds
\leq(t+1)\delta^{a^{i+1}\beta_2}\right\},
\qquad i=0,\ldots,i_0.
\de
Then
\ce
\mP(E_0)\leq\sum_{i=0}^{i_0-1}\mP(E_i\cap E_{i+1}^c)
+\mP(E_0\cap\cdots\cap E_{i_0}).
\de
On $E_i\cap E_{i+1}^c$, the definitions of the two events give
\ce
\sum_{V\in\Sigma_{\delta,i}^{\mathrm n}}
\int_0^t|\Upsilon_{V,v,\delta}^{\epsilon}(s,x)|^2ds
&\leq&(t+1)\delta^{a^{i+1}\beta_2},\\
\sum_{V\in\Sigma_{\delta,i+1}^{\mathrm n}}
\int_0^t|\Upsilon_{V,v,\delta}^{\epsilon}(s,x)|^2ds
&>&(t+1)\delta^{a^{i+2}\beta_2}.
\de
The first inequality implies that, for every $V\in\Sigma_{\delta,i}^{\mathrm n}$,
\ce
\int_0^t|\Upsilon_{V,v,\delta}^{\epsilon}(s,x)|^2ds
\leq(t+1)\delta^{a^{i+1}\beta_2}.
\de
Since $a=\beta_1/\beta_2$, we have $a^{i+2}\beta_2=a^{i+1}\beta_1$, so the second inequality above reads
\ce
\sum_{W\in\Sigma_{\delta,i+1}^{\mathrm n}}
\int_0^t|\Upsilon_{W,v,\delta}^{\epsilon}(s,x)|^2ds
>(t+1)\delta^{a^{i+1}\beta_1}.
\de
The fields at level $i+1$ are given by the drift, diffusion and jump coefficients associated with the fields at level $i$. Distributing the sum over this finite family and absorbing the fixed multiplicative constants into $c_i>0$ therefore give
\ce
E_i\cap E_{i+1}^c
&\subset&\bigcup_{V\in\Sigma_{\delta,i}^{\mathrm n}}
\biggl(\Big\{\int_0^t\big(|f_{V,v,\delta}^{\epsilon}|^2
+\epsilon^{-1}|g_{V,v,\delta}^{\epsilon}|^2
+\epsilon^{-2}|\tilde h_{V,v,\delta}^{\epsilon}|^2\big)ds
\geq c_i(t+1)\delta^{a^{i+1}\beta_1}\Big\}\\
&&\qquad\cap\Big\{\int_0^t|\Upsilon_{V,v,\delta}^{\epsilon}(s,x)|^2ds
\leq(t+1)\delta^{a^{i+1}\beta_2}\Big\}\biggr).
\de
The two events in each member of this union are precisely those in \eqref{weighted Norris} at level $i$, up to the constant $c_i$, which can be absorbed by rescaling $\delta$. Applying the weighted Norris estimate level by level, enlarging the finitely many exponents to a common $q_N>0$ and, since $p\geq1$ is arbitrary, renaming the polynomial exponent $p$ so that $a^{i+1}p$ is again called $p$, gives
\ce
\mP(E_i\cap E_{i+1}^c)
\leq C_1\exp\{-c\epsilon^{q_N}(t+1)\delta^{-a^{i+1}\beta_3}\}
+C_2\epsilon^{-q_N}\delta^p,
\de
and hence
\ce
\sum_{i=0}^{i_0-1}\mP(E_i\cap E_{i+1}^c)
\leq C_3\exp\{-c\epsilon^{q_N}(t+1)\delta^{-\beta_4}\}
+C_4\epsilon^{-q_N}\delta^p,
\de
where
\ce
\beta_4:=a^{i_0}\beta_3.
\de

On $E_0\cap\cdots\cap E_{i_0}$, the estimate \eqref{Hormander modify}, applied on the ball of radius $N+1$, and the definition of $\tau$ imply
\ce
(t+1)(i_0+1)\delta^{a^{i_0+1}\beta_2}
\geq\varsigma_{N+1}'\int_0^{\tau}|v^*K_\delta^\epsilon(s,x)|^2ds
\geq\frac49\varsigma_{N+1}'\tau,
\de
where the last bound uses $|v^*K_\delta^\epsilon(s,x)|=|K_\delta^\epsilon(s,x)^*v|\geq\frac23$ for $s\leq\tau$, a consequence of $\|J_\delta^\epsilon(s,x)-I\|\leq\frac12$ on $[0,\tau]$.
Lemma \ref{stopping time} therefore gives, after renaming $p$,
\ce
\mP(E_0\cap\cdots\cap E_{i_0})\leq C_5\epsilon^{-q_N}\delta^p.
\de
Combining the two estimates yields
\ce
\mP\Big(v^*\widetilde\Theta[X_\delta^\epsilon(t,x)]v
\leq(t+1)\delta^{\beta_1}\Big)
\leq C_6\exp\{-c\epsilon^{q_N}(t+1)\delta^{-\beta_4}\}
+C_7\epsilon^{-q_N}\delta^p.
\de
Choose $\delta=\lambda^{-1/(\beta_1+\beta_4)}$. The elementary inequality $\mE e^{-\lambda S_\delta}\leq e^{-\lambda(t+1)\delta^{\beta_1}}+\mP(S_\delta\leq(t+1)\delta^{\beta_1})$, with $S_\delta=v^*\widetilde\Theta[X_\delta^\epsilon(t,x)]v$, now gives
\ce
\mE\Big[\exp\big\{-\lambda v^*\widetilde\Theta[X_\delta^\epsilon(t,x)]v\big\}\Big]
\leq C_8\exp\{-c\epsilon^{q_N}(t+1)\lambda^\gamma\}
+C_9\epsilon^{-q_N}\lambda^{-p},
\de
where
\ce
\gamma:=\frac{\beta_4}{\beta_1+\beta_4}.
\de
Taking the supremum over $|v|=1$ and setting $q_0=q_N$ proves the assertion.
\end{proof}

For the large-jump argument below, we record the fixed-cutoff form of the preceding proof and its dependence on $N$. If $S_\delta:=v^*\widetilde\Theta[X_\delta^\epsilon(t,x)]v$, the elementary inequality $\mE e^{-\Lambda S_\delta}\leq e^{-\Lambda a}+\mP(S_\delta\leq a)$, applied with $a=(t+1)\delta^{\beta_1}$, gives
\be\label{fixed cutoff Laplace}
&&\mE\Big[\exp\big\{-\Lambda v^*\widetilde\Theta[X_\delta^\epsilon(t,x)]v\big\}\Big]\no\\
&\leq&\exp\{-\Lambda(t+1)\delta^{\beta_1}\}
+C_1\exp\{-c\epsilon^{q_0}(t+1)\delta^{-\beta_4}\}\no\\
&&\quad+C_2(N,p)\epsilon^{-q_0}\delta^p ,
\ee
for every $\Lambda\geq1$, $|x|\leq N$, $|v|=1$ and $\delta<\delta_N$. The exponents $\beta_1,\beta_4$ and the constants $C_1,c$ come from Lemma \ref{Norris lemma}, and $q_0$ is the common exponent obtained after the renaming $q_0=q_N$ above. By the uniform choice of $q_0$ over the iteration in Lemma \ref{Norris lemma}, it may be taken independent of $N$, so that all $N$-dependence is recorded in $\delta_N$ and $C_2(N,p)$. By \eqref{inverse}, there is $C>0$ such that $\Psi(\delta)\leq C\delta^{2-\alpha}$ for all sufficiently small $\delta$. In the proof above, the smallness needed to preserve \eqref{Hormander modify} can therefore be written as
\ce
C(1+N)^{r_0}\Psi(\delta)\leq \tfrac12\varsigma_N,
\de
where the fixed exponent $r_0$ comes from the finitely many coefficient derivatives entering the brackets. Combining this with \eqref{quantitative Hormander growth} shows that we may choose $\delta_N$ and $C_2(N,p)$ so that, for some $L,L_p\geq0$,
\be\label{quantitative covariance localization}
\delta_N\geq cN^{-L},
\qquad C_2(N,p)\leq C_pN^{L_p},\qquad N\geq1 .
\ee
The polynomial bound for $C_2(N,p)$ follows from the same coefficient estimates and the Norris and stopping-time bounds used above.

The next estimate follows from Lemma \ref{modify Malliavin covariance matrix small} and the Markov property.

\bl\label{modify Malliavin covariance matrix}
Under the assumptions $\mathbf{(L_{\infty})}$, {\bf (I)}, $\mathbf{(C_{\infty})}$ and {\bf (H)}, for any $N\in\mN$, there exist constants $\gamma\in(0,1)$, $q_0>0$, $\lambda_1>1$, $C_0,C\geq1$, $c\in(0,1)$ such that for all $t\in(0,1)$, $|x|\leq N$, $\lambda\geq\lambda_1$ and $p\geq1$ (we enlarge $\lambda_1$ if necessary so that $\lambda_1\geq\lambda_*$, where $\lambda_*$ is the threshold of Lemma \ref{modify Malliavin covariance matrix small}),
\be\label{modified covariance Laplace bound}
&&\sup_{|v|=1}\mE\Big[\exp\big\{-\lambda v^*\widetilde{\Theta}[X^{\epsilon}(t,x)]v\big\}\Big]\no\\
&\leq&C_0\exp\{-ct\epsilon^{q_0}\lambda^{\gamma}\}
+C\epsilon^{-(q_0+1)}\lambda^{-p}.
\ee
\el

\begin{proof}
For any $t\in(0,1)$ and $v\in\mR^d$ with $|v|=1$, define
\ce
\cM_{\lambda,v}^{\epsilon,\hbar}(t,x):=\exp\{-\lambda v^*\widetilde{\Theta}[X_{\delta_\lambda}^{\epsilon,\hbar}(t,x)]v\},
\qquad
\delta_\lambda:=\lambda^{-(1-\gamma)/\beta_1}.
\de
We suppress the superscript $\hbar$ when $\hbar=\widehat L_{\delta_\lambda}^{\epsilon}$, and hence $\cM_{\lambda,v}^{\epsilon}(t,x)$ denotes the Laplace functional of the full process.
Let $0=t_0<t_1<\cdots<t_n\leq t_{n+1}=t$ be the jump times of $\hbar$. For $s\in[0,t_{j+1}-t_j)$, put
\ce
z_j:=X_{\delta_\lambda}^{\epsilon,\hbar}(t_j-,x),\qquad
y_j:=\phi_{\Delta\hbar_{t_j}}^\epsilon(z_j),\qquad
B_j:=[\nabla\phi_{\Delta\hbar_{t_j}}^\epsilon(z_j)]^{-1}.
\de
The flow relation and differentiation through the jump give
\ce
X_{\delta_\lambda}^{\epsilon,\hbar}(s+t_j,x)
=X_{\delta_\lambda}^{\epsilon,0}(s,y_j)
\de
and
\ce
K_{\delta_\lambda}^{\epsilon,\hbar}(s+t_j,x)
=K_{\delta_\lambda}^{\epsilon,\hbar}(t_j-,x)B_j
K_{\delta_\lambda}^{\epsilon,0}(s,y_j).
\de
For $R\geq1$, let $\Omega_R$ be the event on which the path, the Jacobian and its inverse, the jump derivatives and the restart points satisfy
\ce
\sup_{s\leq t}|X_{\delta_\lambda}^{\epsilon,\hbar}(s,x)|\leq R,\qquad
\sup_{s\leq t}\|J_{\delta_\lambda}^{\epsilon,\hbar}(s,x)\|\leq R,\qquad
\sup_{s\leq t}\|K_{\delta_\lambda}^{\epsilon,\hbar}(s,x)\|\leq R,
\de
and
\ce
\max_{0\leq j\leq n}(\|B_j\|\vee\|B_j^{-1}\|\vee|y_j|)\leq R .
\de
The moment estimates for the flow and the polynomial moments of the jump measure give $\mP(\Omega_R^c)\leq C_pR^{-p}$ for every $p\geq1$. In the conditional recursion below, we use the nested events obtained by imposing these bounds only up to the current interval, with their indices suppressed for readability.

Set
\ce
V_j:=K_{\delta_\lambda}^{\epsilon,\hbar}(t_j-,x)^*v,\qquad
w_j:=\frac{B_j^*V_j}{|B_j^*V_j|},\qquad
\lambda_j:=\lambda|B_j^*V_j|^2 .
\de
On $\Omega_R$ we have $|y_j|\leq R$ and, since $J_{\delta_\lambda}^{\epsilon,\hbar}K_{\delta_\lambda}^{\epsilon,\hbar}=I$ and $B_j^{-1}B_j=I$,
\be\label{conditional Laplace parameter bound}
\lambda_j\geq R^{-4}\lambda .
\ee
Moreover, the contribution of the interval $[t_j,t_{j+1})$ to the exponent of $\cM_{\lambda,v}^{\epsilon,\hbar}$ is exactly the modified covariance matrix of the small-jump process restarted at $y_j$, contracted with $w_j$ and multiplied by $\lambda_j$. We can therefore apply the fixed-cutoff estimate \eqref{fixed cutoff Laplace} with localization radius $R$, cutoff $\delta_\lambda$ and Laplace parameter $\lambda_j$, provided $\lambda\geq R^4$ so that $\lambda_j\geq1$. Conditional on $\sF_{t_j}$, this yields
\ce
\mE[\cM_{\lambda,v}^{\epsilon,\hbar}(t_{j+1},x)\mid\sF_{t_j}]
\leq \cM_{\lambda,v}^{\epsilon,\hbar}(t_j,x)(a_j+b)
\de
on the corresponding localized event, where
\ce
a_j&:=&C_1\exp\{-c\epsilon^{q_0}(t_{j+1}-t_j+1)R^{-4}\lambda^\gamma\},\\
b&:=&C_p\epsilon^{-q_0}R^{L_p}\delta_\lambda^p .
\de
Indeed, $\delta_\lambda^{\beta_1}=\lambda^{-(1-\gamma)}$ and \eqref{conditional Laplace parameter bound} give
\ce
\lambda_j(t_{j+1}-t_j+1)\delta_\lambda^{\beta_1}
\geq(t_{j+1}-t_j+1)R^{-4}\lambda^\gamma .
\de
The first exponential on the right of \eqref{fixed cutoff Laplace} is consequently bounded by the first exponential defining $a_j$, after making $c$ smaller if necessary. Since $R^{-4}\leq1$, the second exponential in \eqref{fixed cutoff Laplace} has the same bound. The remaining term is $b$ by \eqref{quantitative covariance localization}. Consequently, the fixed-cutoff estimate \eqref{fixed cutoff Laplace} applies with the conditional Laplace parameters $\lambda_j$ and the cutoff $\delta_\lambda$.

Put
\ce
z_R:=\epsilon^{q_0}R^{-4}\lambda^\gamma .
\de
Iterating the conditional estimate and using the product-difference bound as in the small-jump case give, for a path $\hbar$ with $n$ jumps,
\ce
\mE[\cM_{\lambda,v}^{\epsilon,\hbar}(t,x)\mathbf1_{\Omega_R}]
&\leq&C_1^{n+1}e^{-(n+1)cz_R-ctz_R}+C_2(n+1)b .
\de
On $\Omega_R^c$ we use $\cM_{\lambda,v}^{\epsilon,\hbar}\leq1$. Consequently, after averaging over $\hbar$,
\be\label{localized full Laplace recursion}
\mE[\cM_{\lambda,v}^{\epsilon}(t,x)]
&\leq&\mE\Big[C_1^{N_{\delta_\lambda}^{\epsilon}(t)+1}
e^{-(N_{\delta_\lambda}^{\epsilon}(t)+1)cz_R-ctz_R}\Big]\no\\
&&\quad+C_2b\,\mE[N_{\delta_\lambda}^{\epsilon}(t)+1]+C_pR^{-p} ,
\ee
where $N_{\delta_\lambda}^{\epsilon}(t)$ is Poisson with intensity
\ce
\vartheta_\lambda^\epsilon
=\epsilon^{-1}\int_{|u|>\delta_\lambda}\nu(du)
\leq C\epsilon^{-1}\lambda^{\alpha(1-\gamma)/\beta_1}.
\de

We now choose $R=\lambda^\kappa$. The exponent $\kappa$ is fixed so small that
\be\label{kappa localization choice}
0<\kappa<\frac{\gamma}{4},
\qquad
\frac{\kappa L\beta_1}{1-\gamma}<1 .
\ee
The second condition, together with $\delta_R\geq cR^{-L}$, ensures that $\delta_\lambda<\delta_R$ for all sufficiently large $\lambda$. Set $\bar\gamma:=\gamma-4\kappa>0$, so that $z_R=\epsilon^{q_0}\lambda^{\bar\gamma}$. After renaming the auxiliary polynomial exponent,
\ce
R^{L_p}\delta_\lambda^p
=\lambda^{\kappa L_p-(1-\gamma)p/\beta_1}
\leq C\lambda^{-p},
\qquad R^{-p}=\lambda^{-\kappa p}\leq C\lambda^{-p},
\de
where the two occurrences of $p$ on the right are the desired new exponent. Thus $b\leq C_p\epsilon^{-q_0}\lambda^{-p}$ and $R^{-p}\leq C_p\lambda^{-p}$.

Evaluating the Poisson generating function in \eqref{localized full Laplace recursion} yields
\be\label{full Laplace bound}
&&\mE[\cM_{\lambda,v}^{\epsilon}(t,x)]\no\\
&\leq&C_1e^{-cz_R}
\exp\{-ctz_R+(C_1e^{-cz_R}-1)t\vartheta_\lambda^\epsilon\}\no\\
&&+C_3\epsilon^{-q_0}\lambda^{-p}(1+t\vartheta_\lambda^\epsilon)
+C_p\lambda^{-p}.
\ee
If $C_1e^{-cz_R}+b\geq1$, the desired estimate is trivial. For $b\geq1/2$, the polynomial term is at least one after enlarging its constant, while for $b<1/2$ we have $z_R\leq c^{-1}\log(2C_1)$ and the exponential term is at least one after enlarging $C_0$. If $C_1e^{-cz_R}+b<1$, then $C_1e^{-cz_R}<1$, so the term containing $\vartheta_\lambda^\epsilon$ in the first exponential is nonpositive. The bound on $\vartheta_\lambda^\epsilon$ absorbs $1+t\vartheta_\lambda^\epsilon$ into the polynomial term after one further renaming of $p$. Replacing $\bar\gamma$ by $\gamma$ in \eqref{full Laplace bound} gives \eqref{modified covariance Laplace bound} and proves the lemma.
\end{proof}

By Lemma \ref{carre du champ operator},
\ce
&&\Theta[X^{\epsilon}(t,x)]\\
&:=&\epsilon\int_0^tK^\epsilon(s,x)\sigma(X^\epsilon(s,x))
\sigma(X^\epsilon(s,x))^*(K^\epsilon(s,x))^*ds\\
&&+\epsilon^2\int_0^t\int_{\cO}K^\epsilon(s-,x)
\nabla_u\gamma(X^\epsilon(s-,x),u)\\
&&\times(\nabla_u\gamma(X^\epsilon(s-,x),u))^*
(K^\epsilon(s-,x))^*\zeta(u)N^{\epsilon^{-1}}(ds,du).
\de

We now estimate the Malliavin covariance matrix $\Theta[X^{\epsilon}(t,x)]$.

\bl\label{Malliavin covariance matrix}
Under the assumptions $\mathbf{(L_{\infty})}$, {\bf (I)}, $\mathbf{(C_{\infty})}$ and {\bf (H)}, for any $N\in\mN$, there exist constants $\gamma,\theta\in(0,1)$, $C\geq1$, $c\in(0,1)$ such that, for every $p\geq1$, there is a finite $N_p\geq p+1$ for which
\ce
&&\sup_{|x|\leq N}\mE\Big[\sup_{|v|=1}\exp\big\{-\lambda v^*\Theta[X^{\epsilon}(t,x)]v\big\}\Big]\no\\
&\leq&C\lambda(\exp\{-ct\epsilon^{\gamma}\lambda^{\theta\gamma}\}+\epsilon^{-N_p}(\lambda^{\theta})^{-p}),\qquad t\in(0,1),\quad\lambda\geq\lambda_1 .
\de
\el

\begin{proof}
Assumption $\mathbf{(C_\infty)}$ yields a constant $C$ such that, for all $z\in\mR^d$,
\ce
|\nabla_u\gamma(z,u)|\leq C
\de
and
\ce
|\nabla_u\gamma(z,u)-\nabla_u\gamma(z,0)|\leq C|u|.
\de
For brevity, put
\ce
g_\epsilon(s)&:=&|v^*K^\epsilon(s,x)\sigma(X^\epsilon(s,x))|^2,\\
h_\epsilon(s,u)&:=&|v^*K^\epsilon(s-,x)\nabla_u\gamma(X^\epsilon(s-,x),u)|^2 .
\de
Applying Lemma \ref{Zhang} with parameters $\lambda\epsilon$ and $\epsilon h_\epsilon$, and then using Lemma \ref{modify Malliavin covariance matrix}, yields
\be\label{important inequality 2}
&&\mE\Big[\exp\big\{-\lambda v^*\Theta[X^{\epsilon}(t,x)]v\big\}\Big]\no\\
&=&\mE\Big[\exp\big\{-\lambda\epsilon\int_0^tg_\epsilon(s)ds
-\lambda\epsilon^2\int_0^t\int_{\cO}h_\epsilon(s,u)\zeta(u)N^{\epsilon^{-1}}(ds,du)\big\}\Big]\no\\
&\leq&C_1\biggl(\mE\Big[\exp\big\{-c(\epsilon\lambda)^\theta
\int_0^t(g_\epsilon(s)+h_\epsilon(s,0))ds\big\}\Big]\biggr)^{1/2}
+C_2(\epsilon\lambda)^{-p}\no\\
&\leq&C_1\exp\{-\tfrac12c_1t\epsilon^{q_0+\theta\gamma}\lambda^{\theta\gamma}\}
+C_3\epsilon^{-(q_0+1)}(\epsilon\lambda)^{-\theta p}
+C_2\epsilon^{-p}\lambda^{-p}\no\\
&\leq&C_1\exp\{-c_2t\epsilon^{\gamma}\lambda^{\theta\gamma}\}
+C_4\epsilon^{-N_p}(\lambda^\theta)^{-p}.
\ee
For the last step, choose the auxiliary exponent in Lemma \ref{modify Malliavin covariance matrix} sufficiently large relative to the desired final exponent, use $\lambda\geq\lambda_1>1$ to replace both polynomial factors by $(\lambda^\theta)^{-p}$, and then relabel the final exponent. The resulting $\epsilon$-power is finite and is denoted by $N_p$. We also use $0<\epsilon,t<1$ and replace $\gamma$ by a smaller positive constant if necessary so that $q_0+\theta\gamma\geq\gamma$.
Now set
\ce
F_{\lambda}^x(v):=\exp\{-\lambda(v^*\Theta[X^{\epsilon}(t,x)]v)\}.
\de
Let $\mS^{d-1}:=\{v\in\mR^d:|v|=1\}$. For any $v_0,v_1\in\mS^{d-1}$, let $(v_r)_{r\in(0,1)}$ be the shortest arc connecting $v_0$ and $v_1$, and let $\rho(v_0,v_1)$ be the geodesic distance on the sphere. The mean value theorem gives $r_0\in(0,1)$ such that
\ce
|F_{\lambda}^x(v_0)-F_{\lambda}^x(v_1)|\leq2\rho(v_0,v_1)\lambda F_{\lambda}^x(v_{r_0})|\Theta[X^{\epsilon}(t,x)]|.
\de
The BDG inequality and Lemma \ref{moment estimate} give
\ce
\mE\big[|\Theta[X^{\epsilon}(t,x)]|^p\big]\leq C_5,\quad\forall p\geq1.
\de
By the H\"{o}lder inequality and (\ref{important inequality 2}), there exist constants $C_6\geq1$ and $c_3\in(0,1)$ such that, for all $t\in(0,1)$, $\lambda\geq\lambda_1$ and $v_0,v_1\in\mS^{d-1}$,
\ce
\mE[|F_{\lambda}^x(v_0)-F_{\lambda}^x(v_1)|^d]\leq C_6\rho(v_0,v_1)^d\lambda^d(\exp\{-c_3t\epsilon^{\gamma}\lambda^{\theta\gamma}\}+\epsilon^{-N_p}(\lambda^{\theta})^{-p}).
\de
Since $\mS^{d-1}$ is compact and has dimension $d-1$, by the Kolmogorov continuity theorem, we have
\ce
\mE\Big[\sup_{|v|=1}F_{\lambda}^x(v)\Big]\leq C_7\lambda(\exp\{-c_4t\epsilon^{\gamma}\lambda^{\theta\gamma}\}+\epsilon^{-N_p}(\lambda^{\theta})^{-p}),\quad t\in(0,1),\lambda\geq\lambda_1.
\de
This completes the proof.
\end{proof}

\subsection{Completion of the proof of Theorem \ref{precise estimate}}\label{subsec:precise-completion}

To prove Theorem \ref{precise estimate}, it suffices, by the argument in Lemma \ref{diagonal and off-diagonal}, to estimate
\ce
\|(\det\bar{\Gamma}[X^{\epsilon}(t,x)])^{-1}\|_q
\de
for any $t\in(0,1]$ and $q\geq1$. By Lemma \ref{carre du champ operator}, we have
\ce
&&\bar{\Gamma}[X^{\epsilon}(t,x)]\\
&=&J^{\epsilon}(t,x)(\epsilon\int_0^tK^{\epsilon}(s,x)\sigma(X^{\epsilon}(s,x))(\sigma(X^{\epsilon}(s,x)))^*(K^{\epsilon}(s,x))^*ds\\
&&+\epsilon^2\int_0^t\int_{\cO}K^{\epsilon}(s-,x)\nabla_u\gamma(X^{\epsilon}(s-,x),u)\\
&&(\nabla_u\gamma(X^{\epsilon}(s-,x),u))^*(K^{\epsilon}(s-,x))^*\zeta(u)N^{\epsilon^{-1}}(ds,du))(J^{\epsilon}(t,x))^*\\
&=&J^{\epsilon}(t,x)\Theta(X^{\epsilon}(t,x))(J^{\epsilon}(t,x))^*.
\de
Since $J^{\epsilon}(t,x)$ is invertible, we only need to estimate
\ce
\|(\det\Theta[X^{\epsilon}(t,x)])^{-1}\|_q.
\de
For any symmetric $d\times d$ matrix $A$,
\ce
(\det A)^{1/d}\geq\inf_{|v|=1}v^*Av.
\de
Using this matrix inequality and applying Lemma \ref{Malliavin covariance matrix}, we obtain, for $p>(q+1)/\theta$, the following estimate, where $\Gamma(q)$ denotes Euler's gamma function.
\ce
&&\mE\Big[\big(\det\Theta[X^{\epsilon}(t,x)]\big)^{-q/d}\Big]\\
&=&\frac{1}{\Gamma(q)}\int_0^{\infty}\lambda^{q-1}\mE\Big[\exp\big\{-\lambda(\det\Theta[X^{\epsilon}(t,x)])^{1/d}\big\}\Big]d\lambda\\
&\leq&\frac{1}{\Gamma(q)}\int_0^{\infty}\lambda^{q-1}\mE\Big[\exp\big\{-\lambda\inf_{|v|=1}(v^*\Theta[X^{\epsilon}(t,x)]v)\big\}\Big]d\lambda\\
&=&\frac{1}{\Gamma(q)}\int_0^{\infty}\lambda^{q-1}\mE\Big[\sup_{|v|=1}\exp\big\{-\lambda v^*\Theta[X^{\epsilon}(t,x)]v\big\}\Big]d\lambda\\
&\leq&C_1\frac{1}{\Gamma(q)}(\int_0^{\lambda_1}\lambda^{q-1}d\lambda+\int_{\lambda_1}^{\infty}\lambda^q(\exp\{-ct\epsilon^{\gamma}\lambda^{\theta\gamma}\}+\epsilon^{-N_p}(\lambda^{\theta})^{-p})d\lambda)\\
&=&C_1\frac{1}{\Gamma(q)}(\frac{1}{q}\lambda_1^q+(t\epsilon^{\gamma})^{-(q+1)/(\theta\gamma)}\int_{\lambda_1(t\epsilon^{\gamma})^{1/(\theta\gamma)}}^{\infty}\lambda^q\exp\{-c\lambda^{\theta\gamma}\}d\lambda+\int_{\lambda_1}^{\infty}\epsilon^{-N_p}\lambda^{q-\theta p}d\lambda)\\
&\leq&C_2\frac{1}{\Gamma(q)}(\frac{1}{q}\lambda_1^q+(t\epsilon^{\gamma})^{-(q+1)/(\theta\gamma)}+\frac{\lambda_1^{q-\theta p+1}}{\theta p-q-1}\epsilon^{-N_p})\\
&\leq&C_3(\epsilon^{-(q+1)/\theta}+\epsilon^{-N_p})
t^{-(q+1)/(\theta\gamma)},
\de
which proves the desired estimate, since $q\geq1$ is arbitrary and the auxiliary exponent $p$ may be chosen as large as the condition $p>(q+1)/\theta$ requires.

\section{Covariance matrices of the linearized control equation and the controlled error process}\label{sec:cov}

The purpose of this section is to derive the two deterministic matrices used in the lower-bound argument and to give separate sufficient conditions for their positive definiteness. The first matrix, $\cG^{\psi,\varphi}$, determines the covariance of the Gaussian limit $Z^{\psi,\varphi}$ of the linearized control equation. The second matrix, $\cG_\Gamma^{\psi,\varphi}$, is the deterministic limit of the Malliavin covariance matrix of the controlled error process $Y^{\epsilon,\psi,\varphi}$. The two matrices have different jump contributions and are needed for different parts of the proof. We begin with the variational equation that enters both formulas.

For $(\psi,\varphi)\in\cU_{\mathrm{ad}}$, let $J^{\psi,\varphi}(t,x)$ solve
\ce
J^{\psi,\varphi}(t,x)&=&I+\int_0^t\Big(\nabla b(X^{\psi,\varphi}(s,x))
+\sum_{k=1}^n\nabla\sigma_k(X^{\psi,\varphi}(s,x))\psi_k(s)\\
&&+\int_{\cO}\nabla_z\gamma(X^{\psi,\varphi}(s,x),u)
(\varphi(s,u)-1)\nu(du)\Big)J^{\psi,\varphi}(s,x)ds .
\de
Under Assumption $(\mathbf{C_\infty})$ and the admissibility conditions in Definition \ref{admissible controls}, the matrices $\nabla b(X^{\psi,\varphi}(s,x))$ and $\nabla\sigma_k(X^{\psi,\varphi}(s,x))$ are bounded, $\psi$ is bounded on $[0,T]$, and Remark \ref{admissibility integrability} gives
\ce
\int_0^T\int_{\cO}\|\nabla_z\gamma(X^{\psi,\varphi}(s,x),u)\|
|\varphi(s,u)-1|\nu(du)ds<\infty .
\de
More explicitly, let $A^{\psi,\varphi}(s,x)$ denote the sum of the three matrix terms inside the parentheses above. The equation then reads
\ce
dJ^{\psi,\varphi}(s,x)=A^{\psi,\varphi}(s,x)J^{\psi,\varphi}(s,x)ds,
\qquad J^{\psi,\varphi}(0,x)=I,
\de
and the preceding observations give $\int_0^T\|A^{\psi,\varphi}(s,x)\|ds<\infty$. Consequently, the standard existence and uniqueness theorem for linear differential equations with integrable coefficients yields a unique solution. Liouville's formula moreover gives $\det J^{\psi,\varphi}(t,x)>0$ for every $t\in[0,T]$. We may therefore define $K^{\psi,\varphi}(t,x)=J^{\psi,\varphi}(t,x)^{-1}$.

\subsection{Covariance of the Gaussian limit}

The roles of $J^{\psi,\varphi}$ and $K^{\psi,\varphi}$ can be seen directly in the variation-of-constants formula. At time $s$, the matrix $K^{\psi,\varphi}(s,x)$ multiplies the noise coefficient of the linearized control equation. The contribution of the infinitesimal interval $[s,s+ds]$ to the covariance is therefore
\ce
K^{\psi,\varphi}(s,x)
\big(\sigma\sigma^*+\tilde\sigma\tilde\sigma^*\big)
K^{\psi,\varphi}(s,x)^*ds.
\de
Here all coefficients are evaluated along the controlled path $X^{\psi,\varphi}(s,x)$. Integrating these contributions from $0$ to $t$ gives the matrix $\cG^{\psi,\varphi}(t,x)$ below. Multiplication on the left by $J^{\psi,\varphi}(t,x)$ and on the right by its transpose then gives the covariance at the terminal time $t$. The following theorem makes this statement precise.

\bt\label{rate function}
For every $(\psi,\varphi)\in\cU_{\mathrm{ad}}$,
\be\label{controlled covariance}
\operatorname{Cov}[Z^{\psi,\varphi}(t,x)]
&=&J^{\psi,\varphi}(t,x)\biggl(\int_0^tK^{\psi,\varphi}(s,x)\Big(\sigma(X^{\psi,\varphi}(s,x))
\sigma(X^{\psi,\varphi}(s,x))^*\no\\
&&+\tilde{\sigma}(X^{\psi,\varphi}(s,x))
\tilde{\sigma}(X^{\psi,\varphi}(s,x))^*\Big)K^{\psi,\varphi}(s,x)^*ds\biggr)(J^{\psi,\varphi}(t,x))^*.
\ee
Define the controllability Gramian associated with the linearized control equation by
\be\label{controlled covariance Gramian}
\cG^{\psi,\varphi}(t,x)
&:=&\int_0^tK^{\psi,\varphi}(s,x)\Big(\sigma(X^{\psi,\varphi}(s,x))
\sigma(X^{\psi,\varphi}(s,x))^*\no\\
&&+\tilde{\sigma}(X^{\psi,\varphi}(s,x))
\tilde{\sigma}(X^{\psi,\varphi}(s,x))^*\Big)K^{\psi,\varphi}(s,x)^*ds .
\ee
Then $\det \operatorname{Cov}[Z^{\psi,\varphi}(t,x)]>0$ if and only if $\cG^{\psi,\varphi}(t,x)$ is positive definite.

If, in addition, there are $\eta\in(0,T]$ and $c_0>0$ such that
\ce
\sigma(X^{\psi,\varphi}(s,x))\sigma(X^{\psi,\varphi}(s,x))^*
+\tilde{\sigma}(X^{\psi,\varphi}(s,x))
\tilde{\sigma}(X^{\psi,\varphi}(s,x))^*\geq c_0I
\de
for almost every $s\in[0,\eta]$, then
\be\label{controlled covariance lower bound}
&&\det \operatorname{Cov}[Z^{\psi,\varphi}(t,x)]\no\\
&\geq&c_0^d\exp\left\{-4d\int_0^T\left\|
\nabla b(X^{\psi,\varphi}(s,x))
+\sum_{k=1}^n\nabla\sigma_k(X^{\psi,\varphi}(s,x))\psi_k(s)
\right.\right.\no\\
&&\left.\left.+\int_{\cO}\nabla_z\gamma(X^{\psi,\varphi}(s,x),u)
(\varphi(s,u)-1)\nu(du)\right\|ds\right\}(t\wedge\eta)^d>0,
\qquad 0<t\leq T.
\ee
\et

\begin{proof}
By the variation-of-constants formula,
\ce
Z^{\psi,\varphi}(t,x)
&=&J^{\psi,\varphi}(t,x)\int_0^tK^{\psi,\varphi}(s,x)\sigma(X^{\psi,\varphi}(s,x))dW(s)\\
&&+J^{\psi,\varphi}(t,x)\int_0^tK^{\psi,\varphi}(s,x)\tilde{\sigma}(X^{\psi,\varphi}(s,x))d\tilde W(s).
\de
Because the coefficients are deterministic and the two Brownian motions are independent, the It\^{o} isometry yields \eqref{controlled covariance}. Moreover,
\ce
\det J^{\psi,\varphi}(t,x)&=&\exp\Biggl\{\int_0^t\operatorname{tr}\Big(
\nabla b(X^{\psi,\varphi}(s,x))
+\sum_{k=1}^n\nabla\sigma_k(X^{\psi,\varphi}(s,x))\psi_k(s)\\
&&+\int_{\cO}\nabla_z\gamma(X^{\psi,\varphi}(s,x),u)
(\varphi(s,u)-1)\nu(du)\Big)ds\Biggr\}>0,
\de
which proves the positive-definiteness criterion.

For the quantitative bound, the Gronwall inequality and $K^{\psi,\varphi}(s,x)J^{\psi,\varphi}(s,x)=I$ give
\ce
\|J^{\psi,\varphi}(s,x)\|&\leq&\exp\left\{\int_0^T\left\|
\nabla b(X^{\psi,\varphi}(r,x))
+\sum_{k=1}^n\nabla\sigma_k(X^{\psi,\varphi}(r,x))\psi_k(r)
\right.\right.\\
&&\left.\left.+\int_{\cO}\nabla_z\gamma(X^{\psi,\varphi}(r,x),u)
(\varphi(r,u)-1)\nu(du)\right\|dr\right\},\\
|K^{\psi,\varphi}(s,x)^*v|&\geq&\exp\left\{-\int_0^T\left\|
\nabla b(X^{\psi,\varphi}(r,x))
+\sum_{k=1}^n\nabla\sigma_k(X^{\psi,\varphi}(r,x))\psi_k(r)
\right.\right.\\
&&\left.\left.+\int_{\cO}\nabla_z\gamma(X^{\psi,\varphi}(r,x),u)
(\varphi(r,u)-1)\nu(du)\right\|dr\right\}|v|.
\de
Consequently,
\ce
&&v^*\cG^{\psi,\varphi}(t,x)v\\
&\geq&c_0\exp\left\{-2\int_0^T\left\|
\nabla b(X^{\psi,\varphi}(s,x))
+\sum_{k=1}^n\nabla\sigma_k(X^{\psi,\varphi}(s,x))\psi_k(s)
\right.\right.\\
&&\left.\left.+\int_{\cO}\nabla_z\gamma(X^{\psi,\varphi}(s,x),u)
(\varphi(s,u)-1)\nu(du)\right\|ds\right\}
(t\wedge\eta)|v|^2.
\de
Finally,
\ce
|\det J^{\psi,\varphi}(t,x)|&\geq&\exp\left\{-d\int_0^T\left\|
\nabla b(X^{\psi,\varphi}(s,x))
+\sum_{k=1}^n\nabla\sigma_k(X^{\psi,\varphi}(s,x))\psi_k(s)
\right.\right.\\
&&\left.\left.+\int_{\cO}\nabla_z\gamma(X^{\psi,\varphi}(s,x),u)
(\varphi(s,u)-1)\nu(du)\right\|ds\right\}.
\de
Taking determinants in \eqref{controlled covariance} proves \eqref{controlled covariance lower bound}.
\end{proof}

\subsection{The limiting Malliavin covariance matrix}

The second matrix concerns the controlled error process rather than the Gaussian limit itself. Since the controlled path $X^{\psi,\varphi}$ is deterministic,
\ce
\bar\Gamma[Y^{\epsilon,\psi,\varphi}(t,x)]
=\epsilon^{-1}\bar\Gamma[X^{\epsilon,\psi,\varphi}(t,x)].
\de
We therefore call $\bar\Gamma[Y^{\epsilon,\psi,\varphi}]$ the $\epsilon^{-1}$-scaled Malliavin covariance matrix. Here ``scaled'' refers only to this multiplication by $\epsilon^{-1}$. The normalization is necessary because the covariance matrix of $X^{\epsilon,\psi,\varphi}$ tends to zero as $\epsilon\downarrow0$.

\bt\label{Malliavin Gramian positive definite}
Under Assumptions ($\mathbf{L}_\infty$), {\bf (I)} and $\mathbf{(C_\infty)}$, for every $(\psi,\varphi)\in\cU_{\mathrm{ad}}$, the matrix $\bar\Gamma[Y^{\epsilon,\psi,\varphi}(t,x)]$ converges in probability to the deterministic matrix
\be\label{controlled Malliavin limiting Gramian}
\cG_\Gamma^{\psi,\varphi}(t,x)
&=&J^{\psi,\varphi}(t,x)\biggl(\int_0^tK^{\psi,\varphi}(s,x)\Big[\sigma\sigma^*(X^{\psi,\varphi}(s,x))\no\\
&&\quad+\int_{\cO}\nabla_u\gamma(X^{\psi,\varphi}(s,x),u)\no\\
&&\qquad\times(\nabla_u\gamma(X^{\psi,\varphi}(s,x),u))^*
\zeta(u)\varphi(s,u)\nu(du)\Big]\no\\
&&\qquad\times(K^{\psi,\varphi}(s,x))^*ds\biggr)(J^{\psi,\varphi}(t,x))^*.
\ee
Moreover, suppose that there are $\eta\in(0,T]$ and $c_0>0$ such that
\ce
&&\sigma(X^{\psi,\varphi}(s,x))\sigma(X^{\psi,\varphi}(s,x))^*\\
&&\quad+\int_{\cO}\nabla_u\gamma(X^{\psi,\varphi}(s,x),u)
(\nabla_u\gamma(X^{\psi,\varphi}(s,x),u))^*
\zeta(u)\varphi(s,u)\nu(du)\geq c_0I
\de
for almost every $s\in[0,\eta]$. Then, for every $0<t\leq T$ and $v\in\mR^d$,
\be\label{controlled Malliavin Gramian lower bound}
v^*\cG_\Gamma^{\psi,\varphi}(t,x)v
\geq c_0\exp\left\{-4\int_0^T\|A^{\psi,\varphi}(r,x)\|dr\right\}
(t\wedge\eta)|v|^2 .
\ee
In particular, $\det\cG_\Gamma^{\psi,\varphi}(t,x)>0$.
\et

\begin{proof}
The convergence statement and the formula for $\cG_\Gamma^{\psi,\varphi}$ follow from the decomposition \eqref{controlled covariance decomposition}. Indeed, $\sD^{\epsilon,\psi,\varphi}(t,x)$, the first summand in that decomposition, converges to the right-hand side of \eqref{controlled Malliavin limiting Gramian}, while $\sR^{\epsilon,\psi,\varphi}(t,x)$, the second summand, converges to zero in probability. The detailed estimates are given in the proof of \eqref{controlled Malliavin covariance matrix convergence} in Appendix~\ref{sec:appendix nondegeneracy}. For the lower bound, the Gronwall estimates for $J^{\psi,\varphi}$ and $K^{\psi,\varphi}$ give $\|J^{\psi,\varphi}(s,x)\|\vee\|K^{\psi,\varphi}(s,x)\|\leq\exp\big\{\int_0^T\|A^{\psi,\varphi}(r,x)\|dr\big\}$, and hence
\ce
|K^{\psi,\varphi}(s,x)^*v|&\geq&\exp\big\{-\int_0^T\|A^{\psi,\varphi}(r,x)\|dr\big\}|v|,\\
|J^{\psi,\varphi}(t,x)^*v|&\geq&\exp\big\{-\int_0^T\|A^{\psi,\varphi}(r,x)\|dr\big\}|v|.
\de
The first inequality gives
\ce
&&\int_0^t v^*K^{\psi,\varphi}(s,x)
\Big[\sigma\sigma^*(X^{\psi,\varphi}(s,x))\\
&&+\int_{\cO}\nabla_u\gamma(X^{\psi,\varphi}(s,x),u)
(\nabla_u\gamma(X^{\psi,\varphi}(s,x),u))^*
\zeta(u)\varphi(s,u)\nu(du)\Big]
K^{\psi,\varphi}(s,x)^*v\,ds\\
&\geq& c_0\exp\big\{-2\int_0^T\|A^{\psi,\varphi}(r,x)\|dr\big\}(t\wedge\eta)|v|^2 .
\de
Applying the second inequality to $J^{\psi,\varphi}(t,x)$ and $(J^{\psi,\varphi}(t,x))^*$ in \eqref{controlled Malliavin limiting Gramian} then yields \eqref{controlled Malliavin Gramian lower bound}.
\end{proof}

The difference between the two matrices is now explicit. By the definition of $\tilde\sigma$,
\ce
\tilde\sigma(X^{\psi,\varphi}(s,x))
\tilde\sigma(X^{\psi,\varphi}(s,x))^*
=\int_{\cO}\gamma(X^{\psi,\varphi}(s,x),u)
\gamma(X^{\psi,\varphi}(s,x),u)^*\varphi(s,u)\nu(du).
\de
Thus the jump contribution to $\cG^{\psi,\varphi}$ contains $\gamma\gamma^*$, whereas the jump contribution to $\cG_\Gamma^{\psi,\varphi}$ contains $\nabla_u\gamma(\nabla_u\gamma)^*$ and the weight $\zeta$. Their positive-definiteness conditions must therefore be checked separately.

\br\label{Hormander controlled counterexample}
Assumption {\bf (H)} alone does not imply positive definiteness of either matrix for every linearized control equation. Consider the following example in $\mR^2$. Let $b=0$, $\gamma=0$, $\sigma_1(z)=(1,0)^*$ and $\sigma_2(z)=(0,\sin z_1)^*$. The fields $\sigma_1,\sigma_2,[\sigma_1,\sigma_2]$ span $\mR^2$ at every point. At $x_1=0$, however, the zero control $(\psi,\varphi)=(0,1)$ gives $X^{0,1}(s,x)=x$ and $J^{0,1}(s,x)=I$. Since $\gamma=0$, the two Gramians coincide, and
\ce
\cG^{0,1}(t,x)=\cG_\Gamma^{0,1}(t,x)
=\operatorname{Cov}[Z^{0,1}(t,x)]=t\operatorname{diag}(1,\sin^2x_1).
\de
Their determinants therefore vanish at $x_1=0$. This example shows that the additional hypotheses in part (c) of Theorem \ref{main result} are not automatic. In particular, they do not follow from {\bf (H)} alone.
\er

\section{Appendix: Proof of Theorem \ref{smoothness}}\label{sec:appendix}

We begin with an auxiliary estimate.

\bl\label{key estimate}
Under Assumption $(\mathbf{C_{\infty}})$, for any $\gamma_1,\gamma_2>0$, there exist constants $\delta_*\in(0,1]$ and $C,c_1,c_2,c_3,c_4>0$ such that, for every $R>0$ and $\epsilon\in(0,1]$,
\be\label{estimate 2}
&&\mP\Big(\sup_{s\in(0,t]}|X^{\epsilon}(s,x)-x|\geq R\Big)\no\\
&\leq&
\begin{cases}
C\dfrac{(1+|x|)^{2\gamma_2}t^{\gamma_1}}{R^{\gamma_2}},&\lambda_0\neq0,\quad t>0,\\[6pt]
\Biggl(c_1\exp\biggl\{c_2\sqrt{R}-\dfrac{(c_3R)\wedge(c_4R^{3/2})}{\sqrt t}\biggr\}\Biggr)\wedge1,
&\lambda_0=0,\quad t\geq(\epsilon/\delta_*)^2 ,
\end{cases}
\ee
The restriction $t\geq(\epsilon/\delta_*)^2$ in the second case is needed because the exponential compensator estimate below requires $\sqrt{t}$ to dominate $\epsilon/\delta_*$.
\el

\begin{proof}
If $\lambda_0\neq0$, the assertion follows from Lemma \ref{moment estimate} and the Chebyshev inequality. Assume now that $\lambda_0=0$, so that $b$ is bounded, and set
\ce
Y^{\epsilon}(t,x):=X^{\epsilon}(t,x)-x-\int_0^tb(X^{\epsilon}(s,x))ds.
\de
For a fixed $a\in\mR^d$ with $|a|=1$, the process $t\mapsto a^*Y^{\epsilon}(t,x)$ is a scalar martingale and satisfies
\ce
a^*Y^{\epsilon}(t,x)
&=&\sqrt{\epsilon}\int_0^ta^*\sigma(X^{\epsilon}(s,x))dW(s)\\
&&+\int_0^t\int_{\cO}a^*\gamma(X^{\epsilon}(s-,x),u)
(\epsilon N^{\epsilon^{-1}}(ds,du)-\mu(ds,du)).
\de
Its continuous quadratic variation and its jumps are, respectively,
\ce
[a^*Y^\epsilon(\cdot,x)]_t^c=\epsilon\int_0^t|a^*\sigma(X^{\epsilon}(s,x))|^2ds,
\qquad
\Delta(a^*Y^\epsilon(\cdot,x))_s=\epsilon a^*\gamma(X^{\epsilon}(s-,x),u).
\de
For $r>0$, define
\ce
X_{r,a}^{\epsilon}(t,x)
&:=&a^*Y^{\epsilon}(t,x)-\frac{r\epsilon}{2}\int_0^t|a^*\sigma(X^{\epsilon}(s,x))|^2ds\\
&&-\frac1{r\epsilon}\int_0^t\int_{\cO}
\left(e^{r\epsilon a^*\gamma(X^{\epsilon}(s-,x),u)}
-1-r\epsilon a^*\gamma(X^{\epsilon}(s-,x),u)\right)\mu(ds,du).
\de
Then $\exp\{rX_{r,a}^{\epsilon}(t,x)\}$ is a positive martingale with expectation one. Optional stopping at the first passage time therefore gives
\be\label{scalar exponential maximal inequality}
\mP\Big(\sup_{s\in[0,t]}X_{r,a}^{\epsilon}(s,x)\geq R'\Big)\leq e^{-rR'},
\qquad R'>0.
\ee

By Assumption $(\mathbf{C_{\infty}})$, there are constants $C_\sigma,C_\gamma>0$, independent of $\epsilon,x,a$, such that
\ce
|a^*\sigma(X^{\epsilon}(s,x))|\leq C_\sigma,
\qquad
|a^*\gamma(X^{\epsilon}(s-,x),u)|\leq C_\gamma|u|\leq C_\gamma .
\de
Put
\ce
\kappa_2:=\int_{\cO}|u|^2\nu(du)<\infty,\qquad
\delta_*:=1\wedge C_\gamma^{-1},\qquad
c_0:=\frac{C_\sigma^2}{2}+\frac e2C_\gamma^2\kappa_2 .
\de
If $r\epsilon\leq\delta_*$, then $|r\epsilon a^*\gamma|\leq1$, and the inequality $0\leq e^v-1-v\leq(e/2)v^2$ for $|v|\leq1$ yields
\ce
&&\frac{r\epsilon}{2}\int_0^t|a^*\sigma(X^{\epsilon}(s,x))|^2ds\no\\
&&+\frac1{r\epsilon}\int_0^t\int_{\cO}
\Bigl(e^{r\epsilon a^*\gamma(X^{\epsilon}(s-,x),u)}\no\\
&&-1-r\epsilon a^*\gamma(X^{\epsilon}(s-,x),u)\Bigr)\mu(ds,du)\no\\
&\leq&\frac{r\epsilon}{2}C_\sigma^2t
+\frac e2r\epsilon\int_0^t\int_{\cO}|a^*\gamma(X^{\epsilon}(s-,x),u)|^2\mu(ds,du)\\
&\leq&c_0r\epsilon t .
\de
Combining this with \eqref{scalar exponential maximal inequality}, we obtain, for every $\rho>0$ and $r\epsilon\leq\delta_*$,
\ce
\mP\Big(\sup_{s\in[0,t]}a^*Y^{\epsilon}(s,x)>\rho\Big)
\leq\exp\{-r\rho+c_0r^2\epsilon t\}.
\de
When $\rho-c_0r\epsilon t\leq0$, the right-hand side is at least one and the inequality is trivial. Otherwise it follows directly from \eqref{scalar exponential maximal inequality}.

Now let $t\geq(\epsilon/\delta_*)^2$ and choose $r=t^{-1/2}$. Since $r\epsilon=\epsilon/\sqrt t\leq\delta_*$,
\ce
\mP\Big(\sup_{s\in[0,t]}a^*Y^{\epsilon}(s,x)>\rho\Big)
\leq\exp\{-\rho t^{-1/2}+c_0\epsilon\}.
\de
Let $\mathscr N$ be a finite $1/2$-net of the unit sphere in $\mR^d$, with cardinality $K_d$. For every nonzero $z\in\mR^d$ there exists $a\in\mathscr N$ such that $a^*z\geq|z|/2$. Hence
\ce
\left\{\sup_{s\in[0,t]}|Y^{\epsilon}(s,x)|>\rho\right\}
\subset\bigcup_{a\in\mathscr N}
\left\{\sup_{s\in[0,t]}a^*Y^{\epsilon}(s,x)>\rho/2\right\},
\de
and the union bound gives
\be\label{vector exponential estimate}
\mP\Big(\sup_{s\in[0,t]}|Y^{\epsilon}(s,x)|>\rho\Big)
\leq K_d\exp\{-\rho/(2\sqrt t)+c_0\epsilon\}.
\ee

Finally, if $t<R/[2(1+\|b\|_\infty)]$, then
\ce
\mP\Big(\sup_{s\in[0,t]}|X^{\epsilon}(s,x)-x|>R\Big)
&\leq&\mP\Big(\sup_{s\in[0,t]}|Y^{\epsilon}(s,x)|>R/2\Big)\\
&\leq&K_d\exp\{-R/(4\sqrt t)+c_0\epsilon\},
\de
where \eqref{vector exponential estimate} was applied with $\rho=R/2$. If $t\geq R/[2(1+\|b\|_\infty)]$, then
\ce
\frac{R}{4\sqrt t}\leq\frac14\sqrt{2(1+\|b\|_\infty)}\sqrt R.
\de
In this case, it suffices to multiply the exponential upper bound by
\ce
\exp\left\{\frac14\sqrt{2(1+\|b\|_\infty)R}\right\}.
\de
Since $\epsilon\leq1$, renaming the constants proves \eqref{estimate 2}. Finally, $(c_3R)\wedge(c_4R^{3/2})\leq c_3R$, so replacing $c_3R$ by this minimum makes the negative exponent smaller in absolute value and hence increases the exponential upper bound. The estimate stated with the minimum is therefore valid, although it is weaker than the bound obtained with $c_3R$ alone.
\end{proof}

The following estimate is the analogue of the Meyer inequality used below.

\bl
For any $G\in\mD^{\infty}$, $1\leq p<\infty$, and any multi-index $\alpha\in\{1,\cdots,d\}^k$, $k\geq1$, there exist a constant $C(p,\alpha)$, natural numbers $n_1,n_2$, and indices $k,d,d',b,b'$, depending also on $p$ and $\alpha$, such that
\ce
\|H_{\alpha}(X^{\epsilon}(t,x),G)\|_p\leq C(p,\alpha)(\|(\det\bar{\Gamma}[X^{\epsilon}(t,x)])^{-1}\|_k^{n_1}\|X^{\epsilon}(t,x)\|_{d,b}^{n_2}\|G\|_{d',b'}),
\de
for any $t\in[0,T]$, $x\in\mR^d$ and $\epsilon\in(0,1]$.
\el

\begin{proof}
Classical Malliavin calculus on Wiener space gives constants and indices, depending on $p$ and $\alpha$, such that
\ce
\|\delta((DX^\epsilon(t,x))^*(\bar\Gamma[X^\epsilon(t,x)])^{-1}e_{i_1}G)\|_p
&\leq&C(p,i_1)\|(\det\bar\Gamma[X^\epsilon(t,x)])^{-1}\|_k^{n_1}\\
&&\times\|X^\epsilon(t,x)\|_{2,b}^{n_2}\|G\|_{1,b'} .
\de

On the other hand, since
\ce
X^{\epsilon,\sharp}(t,x)&=&\int_0^t\nabla b(X^{\epsilon}(s,x))\cdot X^{\epsilon,\sharp}(s,x)ds\\
&&+\sqrt{\epsilon}\int_0^t\nabla\sigma(X^{\epsilon}(s,x))\cdot X^{\epsilon,\sharp}(s,x)dW(s)\\
&&+\int_0^t\int_{\cO}\int_R\epsilon\gamma^{\flat}(X^{\epsilon}(s-,x),u,r)
(N^{\epsilon^{-1}}\odot\rho)(ds,du,dr)\\
&&+\int_0^t\int_{\cO}\nabla\gamma(X^{\epsilon}(s-,x),u)\cdot X^{\epsilon,\sharp}(s-,x)
(\epsilon N^{\epsilon^{-1}}(ds,du)-\mu(ds,du)),
\de
for every $(\alpha,u,r)\in[0,t]\times\cO\times R$, we have
\ce
&&\varepsilon_{(\alpha,u,r)}^+((X^{\epsilon,\sharp}(t,x))^*\cdot(\bar{\Gamma}[X^{\epsilon}(t,x)])^{-1}\cdot e_{i_1}G)\\
&=&(\int_0^t\nabla b(X^{\epsilon}(s,x))\cdot X^{\epsilon,\sharp}(s,x)ds\\
&&+\sqrt{\epsilon}\int_0^t\nabla\sigma(X^{\epsilon}(s,x))\cdot X^{\epsilon,\sharp}(s,x)dW(s)\\
&&+\int_0^t\int_{\cO}\int_R\epsilon\gamma^{\flat}(X^{\epsilon}(s-,x),u',r')
(N^{\epsilon^{-1}}\odot\rho)(ds,du',dr')\\
&&+\int_0^t\int_{\cO}\nabla\gamma(X^{\epsilon}(s-,x),u')\cdot X^{\epsilon,\sharp}(s-,x)
(\epsilon N^{\epsilon^{-1}}(ds,du')-\mu(ds,du'))\\
&&+\epsilon\nabla \gamma(X^{\epsilon}(\alpha-,x),u)\cdot\varepsilon_{(\alpha,u,r)}^+(X^{\epsilon,\sharp}(\alpha-,x)))^*\cdot\varepsilon_{(\alpha,u)}^+((\bar{\Gamma}[X^{\epsilon}(t,x)])^{-1})\cdot e_{i_1}G\\
&&+\epsilon(\gamma^{\flat}(X^{\epsilon}(\alpha-,x),u,r))^*\cdot\varepsilon_{(\alpha,u)}^+((\bar{\Gamma}[X^{\epsilon}(t,x)])^{-1})\cdot e_{i_1}G.
\de
This implies by (\ref{divergence bottom}) that
\ce
&&\widehat{\mE}\big[\delta_{\flat}(\varepsilon_{(\alpha,u,r)}^+((X^{\epsilon,\sharp}(t,x))^*\cdot(\bar{\Gamma}[X^{\epsilon}(t,x)])^{-1}\cdot e_{i_1}G))(\alpha,u)\big]\\
&=&-\int_R[\theta(u,r)\cdot(\nabla_u\gamma(X^{\epsilon}(\alpha-,x),u)\cdot\xi(r))^*\cdot\varepsilon_{(\alpha,u)}^+((\bar{\Gamma}[X^{\epsilon}(t,x)])^{-1})\cdot e_{i_1}G\cdot\zeta^{1/2}(u)\\
&&+((\nabla_u\gamma(X^{\epsilon}(\alpha-,x),u)\cdot\xi(r))^*\cdot\varepsilon_{(\alpha,u)}^+((\bar{\Gamma}[X^{\epsilon}(t,x)])^{-1})\cdot e_{i_1}G\cdot\zeta^{1/2}(u))^{\flat}]\rho(dr)\\
&=&-\int_R[\theta(u,r)\cdot(\nabla_u\gamma(X^{\epsilon}(\alpha-,x),u)\cdot\xi(r))^*\cdot\varepsilon_{(\alpha,u)}^+((\bar{\Gamma}[X^{\epsilon}(t,x)])^{-1})\cdot e_{i_1}G\cdot\zeta^{1/2}(u)\\
&&+(\nabla_u\gamma(X^{\epsilon}(\alpha-,x),u)\cdot\xi(r))^{*,\flat}\cdot\varepsilon_{(\alpha,u)}^+((\bar{\Gamma}[X^{\epsilon}(t,x)])^{-1})\cdot e_{i_1}G\cdot\zeta^{1/2}(u)\\
&&+(\nabla_u\gamma(X^{\epsilon}(\alpha-,x),u)\cdot\xi(r))^*\cdot(\varepsilon_{(\alpha,u)}^+((\bar{\Gamma}[X^{\epsilon}(t,x)])^{-1}))^{\flat}\cdot e_{i_1}G\cdot\zeta^{1/2}(u)\\
&&+(\nabla_u\gamma(X^{\epsilon}(\alpha-,x),u)\cdot\xi(r))^*\cdot\varepsilon_{(\alpha,u)}^+((\bar{\Gamma}[X^{\epsilon}(t,x)])^{-1})\cdot e_{i_1}G\cdot(\zeta^{1/2}(u))^{\flat}]\rho(dr),
\de
where we have used
\ce
\int_R\xi_i(r)\rho(dr)=0,\quad i=1,2,\cdots,m.
\de
Proposition \ref{divergence upper} then yields
\ce
&&\delta_\sharp[(X^{\epsilon,\sharp}(t,x))^*
(\bar\Gamma[X^\epsilon(t,x)])^{-1}e_{i_1}G]\no\\
&=&\int_0^t\int_{\cO}\varepsilon_{(\alpha,u)}^-\Big(
\widehat\mE\big[\delta_\flat(\varepsilon_{(\alpha,u,r)}^+
((X^{\epsilon,\sharp}(t,x))^*\no\\
&&\qquad\times\varepsilon_{(\alpha,u)}^+
((\bar\Gamma[X^\epsilon(t,x)])^{-1})e_{i_1}G))(\alpha,u)\big]
\Big)N(d\alpha,du)\no\\
&=&-\int_0^t\int_{\cO}\int_R\theta(u,r)
(\nabla_u\gamma(X^\epsilon(\alpha-,x),u)\xi(r))^*\no\\
&&\qquad\times(\bar\Gamma[X^\epsilon(t,x)])^{-1}e_{i_1}G
\zeta^{1/2}(u)\rho(dr)N(d\alpha,du)\no\\
&&+\int_0^t\int_{\cO}\int_R
(\nabla_u\gamma(X^\epsilon(\alpha-,x),u)\xi(r))^{*,\flat}\no\\
&&\qquad\times(\bar\Gamma[X^\epsilon(t,x)])^{-1}e_{i_1}G
\zeta^{1/2}(u)\rho(dr)N(d\alpha,du)\no\\
&&+\int_0^t\int_{\cO}\varepsilon_{(\alpha,u)}^-\int_R
(\nabla_u\gamma(X^\epsilon(\alpha-,x),u)\xi(r))^*\no\\
&&\qquad\times(\varepsilon_{(\alpha,u)}^+
((\bar\Gamma[X^\epsilon(t,x)])^{-1}))^\flat
 e_{i_1}G\zeta^{1/2}(u)\rho(dr)N(d\alpha,du)\no\\
&&+\int_0^t\int_{\cO}\int_R
(\nabla_u\gamma(X^\epsilon(\alpha-,x),u)\xi(r))^*\no\\
&&\qquad\times(\bar\Gamma[X^\epsilon(t,x)])^{-1}e_{i_1}G
(\zeta^{1/2}(u))^\flat\rho(dr)N(d\alpha,du).
\de
Combining these identities with the preceding estimates and applying the BDG inequality under Assumptions ($\mathbf{L}_\infty$), {\bf (I)} and ($\mathbf{C_\infty}$) yields, for every $p\geq1$,
\ce
&&\mE\Big[|\delta_{\sharp}\big[(X^{\epsilon}(t,x))^{*,\sharp}(\bar{\Gamma}[X^{\epsilon}(t,x)])^{-1}e_{i_1}G\big]|^p\Big]\\
&\leq& C\mE\big[\int_0^t\int_{\cO}|\int_R\theta(u,r)\cdot(\nabla_u\gamma(X^{\epsilon}(\alpha-,x),u)\cdot\xi(r))^*\\
&&\cdot\varepsilon_{(\alpha,u)}^+((\bar{\Gamma}[X^{\epsilon}(t,x)])^{-1})\cdot e_{i_1}G\cdot\zeta^{1/2}(u)\rho(dr)|\nu(du)d\alpha\big]^p\\
&&+C\mE\big[\int_0^t\int_{\cO}|\int_R(\nabla_u\gamma(X^{\epsilon}(\alpha-,x),u)\cdot\xi(r))^{*,\flat}\\
&&\cdot(\bar{\Gamma}[X^{\epsilon}(t,x)])^{-1}\cdot e_{i_1}G\cdot\zeta^{1/2}(u)\rho(dr)|\nu(du)d\alpha\big]^p\\
&&+C\mE\big[\int_0^t\int_{\cO}|\varepsilon_{(\alpha,u)}^-\int_R(\nabla_u\gamma(X^{\epsilon}(\alpha-,x),u)\cdot\xi(r))^*\\
&&\cdot(\varepsilon_{(\alpha,u)}^+((\bar{\Gamma}[X^{\epsilon}(t,x)])^{-1}))^{\flat}\cdot e_{i_1}G\cdot\zeta^{1/2}(u)\rho(dr)|\nu(du)d\alpha\big]^p\\
&&+C\mE\big[\int_0^t\int_{\cO}|\int_R(\nabla_u\gamma(X^{\epsilon}(\alpha-,x),u)\cdot\xi(r))^*\\
&&\cdot(\bar{\Gamma}[X^{\epsilon}(t,x)])^{-1}\cdot e_{i_1}G\cdot(\zeta^{1/2}(u))^{\flat}\rho(dr)|\nu(du)d\alpha\big]^p\\
&&+C\mE\big[\int_0^t\int_{\cO}|-\int_R\theta(u,r)\cdot(\nabla_u\gamma(X^{\epsilon}(\alpha-,x),u)\cdot\xi(r))^*\\
&&\cdot\varepsilon_{(\alpha,u)}^+((\bar{\Gamma}[X^{\epsilon}(t,x)])^{-1})\cdot e_{i_1}G\cdot\zeta^{1/2}(u)\rho(dr)|^p\nu(du)d\alpha\big]\\
&&+C\mE\big[\int_0^t\int_{\cO}|\int_R(\nabla_u\gamma(X^{\epsilon}(\alpha-,x),u)\cdot\xi(r))^{*,\flat}\\
&&\cdot(\bar{\Gamma}[X^{\epsilon}(t,x)])^{-1}\cdot e_{i_1}G\cdot\zeta^{1/2}(u)\rho(dr)|^p\nu(du)d\alpha\big]\\
&&+C\mE\big[\int_0^t\int_{\cO}|\varepsilon_{(\alpha,u)}^-\int_R(\nabla_u\gamma(X^{\epsilon}(\alpha-,x),u)\cdot\xi(r))^*\\
&&\cdot(\varepsilon_{(\alpha,u)}^+((\bar{\Gamma}[X^{\epsilon}(t,x)])^{-1}))^{\flat}\cdot e_{i_1}G\cdot\zeta^{1/2}(u)\rho(dr)|^p\nu(du)d\alpha\big]\\
&&+C\mE\big[\int_0^t\int_{\cO}|\int_R(\nabla_u\gamma(X^{\epsilon}(\alpha-,x),u)\cdot\xi(r))^*\\
&&\cdot(\bar{\Gamma}[X^{\epsilon}(t,x)])^{-1}\cdot e_{i_1}G\cdot(\zeta^{1/2}(u))^{\flat}\rho(dr)|^p\nu(du)d\alpha\big]\\
&\leq&C(p,i_1)(\|(\det\bar{\Gamma}[X^{\epsilon}(t,x)])^{-1}\|_k^{n_1}\|X^{\epsilon}(t,x)\|_{d,b}^{n_2}\|G\|_{d',b'}).
\de
Iterating this argument proves the lemma.
\end{proof}

The next lemma establishes smoothness of the density and derives diagonal and off-diagonal bounds.

\bl\label{diagonal and off-diagonal}
Let $U$ be an open subset of $\mR^d$, $T>0$. Suppose that $\rho:(0,1]\rightarrow(0,\infty)$ and $M:[1,\infty)\rightarrow(0,\infty)$ are nondecreasing functions such that
\ce
\sup_U\|(\det\bar{\Gamma}[X^{\epsilon}(t,x)])^{-1}\|_p\leq\frac{M(p)}{\rho(t)},\quad t\in(0,1].
\de
Then under the assumptions ($\mathbf{L_k}$) and ($\mathbf{C_{k+2}}$), the law of $X^{\epsilon}(t,x)$ admits a density $p^{\epsilon}(t,x,y)$ which belongs to $\cC_b^k((0,\infty)\times U\times\mR^d)$. Moreover, there exist $\delta_*\in(0,1]$, $C,c_1,c_2,c_3,c_4>0$, $p>1$ and $\gamma_1,\gamma_2,\gamma_3,\gamma_4,\gamma_5,\gamma_6>0$ such that
\ce
\max_{0\leq r+|\alpha|\leq k}|(1+|y-x|^2)^{k/2}\nabla_t^r\nabla_x^{\alpha}p^{\epsilon}(t,x,x)|\leq C\frac{M^{\gamma_1}(p)(1+|x|)^{\gamma_3}}{(\rho(t\wedge1)\wedge t)^{\gamma_1}}
\de
and
\ce
\begin{cases}
\max_{0\leq r+|\alpha+\beta|\leq k}|(1+|y-x|^2)^{k/2}\nabla_t^r\nabla_x^{\alpha}\nabla_y^{\beta}p^{\epsilon}(t,x,y)|\leq C\frac{M^{\gamma_2}(p)(1+|x|)^{\gamma_4}t^{\gamma_5}}{(\rho(t\wedge1)\wedge t)^{\gamma_2}|y-x|^{\gamma_6}},&\lambda_0\neq0,\\
\max_{0\leq r+|\alpha+\beta|\leq k}|(1+|y-x|^2)^{k/2}\nabla_t^r\nabla_x^{\alpha}\nabla_y^{\beta}p^{\epsilon}(t,x,y)|\\
\leq C\frac{M^{\gamma_2}(p)(1+|x|)^{\gamma_4}((c_1\exp\{c_2\sqrt{|y-x|}-\frac{(c_3|y-x|)\wedge(c_4|y-x|^{3/2})}{\sqrt{t}}\})\wedge1)}{(\rho(t\wedge1)\wedge t)^{\gamma_2}},&\lambda_0=0
\end{cases}
\de
for all $(t,x,y)\in(0,T]\times U\times\mR^d$ with $y\neq x$ when $\lambda_0\neq0$, and under the additional restriction $0<\epsilon\leq\delta_*\sqrt t$ when $\lambda_0=0$. The diagonal estimate requires no such restriction.
\el

\begin{proof}
We divide the proof into three steps.

{\bf Step 1:}

As in Section~\ref{subsec:precise-completion}, for every $T\geq1$,
\ce
\bar\Gamma[X^{\epsilon}(T,x)]
&=&J^{\epsilon}(T,x)\Theta[X^{\epsilon}(T,x)](J^{\epsilon}(T,x))^*\\
&\geq&J^{\epsilon}(T,x)\Theta[X^{\epsilon}(1,x)](J^{\epsilon}(T,x))^*\\
&=&J^{\epsilon}(T,x)K^{\epsilon}(1,x)
\bar\Gamma[X^{\epsilon}(1,x)]
(J^{\epsilon}(T,x)K^{\epsilon}(1,x))^*.
\de
Set
\ce
\cK_1^\epsilon(s,x):=(J^\epsilon(s,x)K^\epsilon(1,x))^{-1},\qquad s\geq1.
\de
It\^{o}'s formula then gives
\ce
\cK_1^\epsilon(T,x)
&=&I-\int_1^T\cK_1^\epsilon(s,x)
(\nabla b(X^\epsilon(s,x))-\epsilon(\nabla\sigma_k)^2(X^\epsilon(s,x)))ds\\
&&-\sqrt\epsilon\int_1^T\cK_1^\epsilon(s,x)
\nabla\sigma_k(X^\epsilon(s,x))dW^k(s)\\
&&+\int_1^T\int_{\cO}\cK_1^\epsilon(s-,x)
([\nabla\phi_u^\epsilon(X^\epsilon(s-,x))]^{-1}-I)
(N^{\epsilon^{-1}}(ds,du)-\epsilon^{-1}\mu(ds,du))\\
&&-\int_1^T\int_{\cO}\cK_1^\epsilon(s-,x)
([\nabla\phi_u^\epsilon(X^\epsilon(s-,x))]^{-1}-I)
\nabla_z\gamma(X^\epsilon(s-,x),u)\mu(ds,du).
\de
Here $\phi_u^\epsilon(z)=z+\epsilon\gamma(z,u)$, as defined in Section~\ref{sec:app}. The BDG inequality in \cite[Lemma 3.9]{RZ1} and the Gronwall inequality then give
\ce
\sup_{x\in\mR^d}\|\cK_1^{\epsilon}(T,x)\|_p<\infty.
\de
Consequently we have
\ce
\|(\det\bar{\Gamma}[X^{\epsilon}(T,x)])^{-1}\|_p\leq C\|(\det\bar{\Gamma}[X^{\epsilon}(1,x)])^{-1}\|_{2p}.
\de

{\bf Step 2:}

Let $\alpha=(i_1,\cdots,i_d)$ with $0<|\alpha|\leq n$ and $\beta=(j_1,\cdots,j_d)$ with $0<|\beta|\leq m$. Then it is standard to prove that for any $m,n\in\mN$ with $1\leq m+n\leq k+2$ and $p\geq1$,
\ce
\sup_{x\in\mR^d}\sup_{t\in[0,T]}\mE[\|\cD^m(\nabla^nX^{\epsilon}(t,x))\|_{L^p(\mP;L^2(\hat{\mP}^m;\mR^d))}]<\infty.
\de
Now the chain rule gives, for real polynomials $G_{\beta}$ in the derivatives of $X^{\epsilon}(T,x)$ of order at most $|\alpha|$,
\ce
\nabla^{\alpha}\mE[\varphi(X^{\epsilon}(T,x))]
&=&\sum_{1\leq|\beta|\leq|\alpha|}
\mE[(\partial^{\beta}\varphi)(X^{\epsilon}(T,x))\,G_{\beta}(X^{\epsilon}(T,x))],
\de
and applying Lemma \ref{IPF} to each term yields
\ce
\nabla^{\alpha}\mE[\varphi(X^{\epsilon}(T,x))]
&=&\mE[\varphi(X^{\epsilon}(T,x))\Phi_{\alpha}(X^{\epsilon}(T,x))],
\de
where
\ce
\Phi_{\alpha}(X^{\epsilon}(T,x))
=\sum_{1\leq|\beta|\leq|\alpha|}
H_{\beta}(X^{\epsilon}(T,x),G_{\beta}(X^{\epsilon}(T,x))).
\de
Define the signed measure $\mQ_{\alpha}^{\epsilon}(T,x,dy)$ by
\ce
\mQ_{\alpha}^{\epsilon}(T,x,A)
:=\mE\left[\Phi_{\alpha}(X^{\epsilon}(T,x))
\mathbf1_{\{X^{\epsilon}(T,x)-x\in A\}}\right],
\qquad A\in\cB(\mR^d).
\de
Then
\ce
\nabla^{\alpha}\mE[\varphi(X^{\epsilon}(T,x))]=\int_{\mR^d}\varphi(x+y)\mQ_{\alpha}^{\epsilon}(T,x,dy).
\de
Now choose $\eta\in\cC^{\infty}(\mR^d)$ such that
\ce
\eta(z)=
\begin{cases}
0,&|z|\leq\frac{1}{4},\\
1,&|z|>\frac{1}{2},
\end{cases}
\de
and define
\ce
\eta_{k,\varepsilon}(y)=
\begin{cases}
(1+|y|^2)^{k/2},&\text{if}\quad\varepsilon=0,\\
(1+|y|^2)^{k/2}\eta(y/\varepsilon),&\text{if}\quad\varepsilon>0.
\end{cases}
\de
Hence using Lemma \ref{IPF} again, we have
\ce
&&\int_{\mR^d}\nabla^{\beta}\varphi(y)\eta_{k,\varepsilon}(y)\mQ_{\alpha}^{\epsilon}(T,x,dy)\\
&=&\mE[\nabla^{\beta}\varphi(X^{\epsilon}(T,x)-x)\eta_{k,\varepsilon}(X^{\epsilon}(T,x)-x)\Phi_{\alpha}(X^{\epsilon}(T,x))]\\
&=&\mE[\varphi(X^{\epsilon}(T,x)-x)\Phi_{\alpha,\beta}(X^{\epsilon}(T,x))],
\de
where
\ce
\Phi_{\alpha,\beta}(X^{\epsilon}(T,x))=H_{\beta}(X^{\epsilon}(T,x)-x,\eta_{k,\varepsilon}(X^{\epsilon}(T,x)-x)
\Phi_{\alpha}(X^{\epsilon}(T,x))).
\de
By \cite[Theorem 5.3]{S}, this implies that
\begin{enumerate}
\item
for each $(T,x)\in(0,\infty)\times U$, there is a $q_{\alpha}^{\epsilon}(T,x,\cdot)\in\cC_b^{m-1}(\mR^d)$ such that
\ce
\eta_{k,\varepsilon}(y)\mQ_{\alpha}^{\epsilon}(T,x,dy)=\eta_{k,\varepsilon}(y)q_{\alpha}^{\epsilon}(T,x,y)dy.
\de
\item
Moreover, {\bf Step 1} and Lemma \ref{moment estimate} show that, for every $(t,x)\in(0,T]\times U$ and $p>d$, there exist $p_1,p_2,p_3,p_4>d$ and $p_5>1$ and $\gamma_1,\gamma_2,\gamma_3,\gamma_4>0$ such that
\ce
&&\|\eta_{k,\varepsilon}(\cdot)q_{\alpha}^{\epsilon}(t,x,\cdot)\|_{\cC_b^{m-1}(\mR^d)}\no\\
&\leq&C\Big(\|\Phi_{\alpha}(X^\epsilon(t,x))\|_p^{d/p}
+\sum_{0<|\beta|\leq m}\|\Phi_{\alpha,\beta}(X^\epsilon(t,x))\|_p^{1-d/p}\Big)
\|H_{(1)}(X^\epsilon(t,x),1)\|_p^{d-d/p}.
\de
For $\varepsilon=0$, this yields
\ce
&&\|\eta_{k,0}(\cdot)q_{\alpha}^{\epsilon}(t,x,\cdot)\|_{\cC_b^{m-1}(\mR^d)}\no\\
&\leq&C\|(\det\bar\Gamma[X^\epsilon(t,x)])^{-1}\|_{p_1}^{\gamma_1}
\|X^\epsilon(t,x)\|_{m+n,p_3}^{\gamma_3}\no\\
&\leq&C\frac{M^{\gamma_1}(p_1)(1+|x|)^{\gamma_3}}
{(\rho(t\wedge1)\wedge t)^{\gamma_1}}.
\de
For $\varepsilon>0$, it yields
\ce
&&\|\eta_{k,\varepsilon}(\cdot)q_{\alpha}^{\epsilon}(t,x,\cdot)\|_{\cC_b^{m-1}(\mR^d)}\no\\
&\leq&C\|(\det\bar\Gamma[X^\epsilon(t,x)])^{-1}\|_{p_2}^{\gamma_2}
\|X^\epsilon(t,x)\|_{m+n,p_4}^{\gamma_4}\no\\
&&\quad\times\|\eta(\cdot/\varepsilon)\|_{\cC_b^{m+n}(\mR^d)}
\mP(|X^\epsilon(t,x)-x|\geq\varepsilon/4)^{1/p_5}\no\\
&\leq&C\frac{M^{\gamma_2}(p_2)(1+|x|)^{\gamma_4}}
{(\rho(t\wedge1)\wedge t)^{\gamma_2}}
\|\eta(\cdot/\varepsilon)\|_{\cC_b^{m+n}(\mR^d)}\no\\
&&\quad\times\mP(|X^\epsilon(t,x)-x|\geq\varepsilon/4)^{1/p_5}.
\de
\end{enumerate}
Applying the above estimate with $\varepsilon=|y|$, we have
\ce
&&\max_{0\leq|\alpha+\beta|\leq k}|\nabla_y^{\beta}(1+|y|^2)^{k/2}q_{\alpha}^{\epsilon}(t,x,y)|\no\\
&\leq&
\begin{cases}
C\frac{M^{\gamma_1}(p_1)(1+|x|)^{\gamma_3}}{(\rho(t\wedge1)\wedge t)^{\gamma_1}},&y=0,\\
C\frac{M^{\gamma_2}(p_2)(1+|x|)^{\gamma_4}|y|^{-(m+n)}\mP(|X^{\epsilon}(t,x)-x|\geq\frac{|y|}{4})^{1/p_5}}{(\rho(t\wedge1)\wedge t)^{\gamma_2}},&y\neq0,
\end{cases}
\de
for all $(t,x,y)\in(0,T]\times U\times\mR^d$. Lemma \ref{key estimate} then gives the following estimate. When $\lambda_0=0$, we impose $0<\epsilon\leq\delta_*\sqrt{t}$. No such restriction is needed when $\lambda_0\neq0$. After renaming constants, there exist $\gamma_5>\gamma_2$, $\gamma_6>0$ and $c_1,c_2,c_3,c_4>0$ such that
\ce
&&\max_{0\leq|\alpha+\beta|\leq k}|\nabla_y^{\beta}(1+|y|^2)^{k/2}q_{\alpha}^{\epsilon}(t,x,y)|\no\\
&\leq&
\begin{cases}
C\frac{M^{\gamma_1}(p_1)(1+|x|)^{\gamma_3}}{(\rho(t\wedge1)\wedge t)^{\gamma_1}},&y=0,\\
\begin{cases}
C\frac{M^{\gamma_2}(p_2)(1+|x|)^{\gamma_4}t^{\gamma_5}}{(\rho(t\wedge1)\wedge t)^{\gamma_2}|y|^{\gamma_6}},&\lambda_0\neq0,\\
C\frac{M^{\gamma_2}(p_2)(1+|x|)^{\gamma_4}|y|^{-\gamma_6}((c_1\exp\{c_2\sqrt{|y|}-\frac{(c_3|y|)\wedge(c_4|y|^{3/2})}{\sqrt{t}}\})\wedge1)}{(\rho(t\wedge1)\wedge t)^{\gamma_2}},&\lambda_0=0,
\end{cases}
&y\neq0.
\end{cases}
\de
A standard calculation then yields
\be\label{estimate 1}
&&\max_{0\leq|\alpha+\beta|\leq k}|(1+|y|^2)^{k/2}\nabla_y^{\beta}q_{\alpha}^{\epsilon}(t,x,y)|\no\\
&\leq&
\begin{cases}
C\frac{M^{\gamma_1}(p_1)(1+|x|)^{\gamma_3}}{(\rho(t\wedge1)\wedge t)^{\gamma_1}},&y=0,\\
\begin{cases}
C\frac{M^{\gamma_2}(p_2)(1+|x|)^{\gamma_4}t^{\gamma_5}}{(\rho(t\wedge1)\wedge t)^{\gamma_2}|y|^{\gamma_6}},&\lambda_0\neq0,\\
C\frac{M^{\gamma_2}(p_2)(1+|x|)^{\gamma_4}|y|^{-\gamma_6}((c_1\exp\{c_2\sqrt{|y|}-\frac{(c_3|y|)\wedge(c_4|y|^{3/2})}{\sqrt{t}}\})\wedge1)}{(\rho(t\wedge1)\wedge t)^{\gamma_2}},&\lambda_0=0,
\end{cases}
&y\neq0.
\end{cases}
\ee
Since
\ce
\nabla^{\alpha}\mE[\varphi(X^{\epsilon}(t,x))]&=&\int_{\mR^d}\varphi(x+y)\mQ_{\alpha}^{\epsilon}(t,x,dy)\\
&=&\int_{\mR^d}\varphi(x+y)q_{\alpha}^{\epsilon}(t,x,y)dy\\
&=&\int_{\mR^d}\varphi(y)q_{\alpha}^{\epsilon}(t,x,y-x)dy
\de
and
\ce
\nabla^{\alpha}\mE[\varphi(X^{\epsilon}(t,x))]&=&\nabla^{\alpha}\int_{\mR^d}\varphi(y)p^{\epsilon}(t,x,y)dy\\
&=&\int_{\mR^d}\varphi(y)\nabla^{\alpha}p^{\epsilon}(t,x,y)dy,
\de
we have
\ce
q_{\alpha}^{\epsilon}(t,x,y-x)=\nabla^{\alpha}p^{\epsilon}(t,x,y).
\de
Combining this identity with (\ref{estimate 1}) yields the following bounds. After renaming the constants, there exist $\tilde p>1$, positive exponents $\tilde\gamma_1,\ldots,\tilde\gamma_6$, and positive constants $\tilde c_1,\ldots,\tilde c_4$ such that
\ce
\max_{0\leq |\alpha|\leq k}|(1+|y-x|^2)^{k/2}\nabla_x^{\alpha}p^{\epsilon}(t,x,x)|\leq C\frac{M^{\tilde{\gamma}_1}(\tilde{p})(1+|x|)^{\tilde{\gamma}_3}}{(\rho(t\wedge1)\wedge t)^{\tilde{\gamma}_1}}
\de
and
\ce
\begin{cases}
\max_{0\leq |\alpha+\beta|\leq k}|(1+|y-x|^2)^{k/2}\nabla_x^{\alpha}\nabla_y^{\beta}p^{\epsilon}(t,x,y)|\leq C\frac{M^{\tilde{\gamma}_2}(\tilde{p})(1+|x|)^{\tilde{\gamma}_4}t^{\tilde{\gamma}_5}}{(\rho(t\wedge1)\wedge t)^{\tilde{\gamma}_2}|y-x|^{\tilde{\gamma}_6}},&\lambda_0\neq0,\\
\max_{0\leq |\alpha+\beta|\leq k}|(1+|y-x|^2)^{k/2}\nabla_x^{\alpha}\nabla_y^{\beta}p^{\epsilon}(t,x,y)|\\
\leq C\frac{M^{\tilde{\gamma}_2}(\tilde{p})(1+|x|)^{\tilde{\gamma}_4}|y-x|^{-\tilde{\gamma}_6}(\tilde{c}_1\exp\{\tilde{c}_2\sqrt{|y-x|}-\frac{(\tilde{c}_3|y-x|)\wedge(\tilde{c}_4|y-x|^{3/2})}{\sqrt{t}}\}\wedge1)}{(\rho(t\wedge1)\wedge t)^{\tilde{\gamma}_2}},&\lambda_0=0,
\end{cases}
\de
for all $(t,x,y)\in(0,T]\times U\times\mR^d$ with $y\neq x$, subject to $0<\epsilon\leq\delta_*\sqrt{t}$ in the second case. This proves the case $r=0$.

{\bf Step 3:}

We use the fact that $p^\epsilon(t,x,y)$ is a fundamental solution of
\ce
\cL^{\epsilon} f(z)&:=&\sum_{i=1}^d b^i(z)\partial_i f(z)+\frac{1}{2}\sum_{i=1}^d\sum_{j=1}^d(\sqrt\epsilon\,\sigma(z)(\sqrt\epsilon\,\sigma(z))^*)_{ij}(z)\partial_i\partial_j f(z)\\
&&+p.v.\int_{\cO}(f(z+\epsilon\gamma(z,u))-f(z))\epsilon^{-1}\nu(du)
\de
such that
\ce
\partial_tp^{\epsilon}(t,x,y)=\cL^{\epsilon} p^{\epsilon}(t,\cdot,y)(x),\quad\forall(t,x,y)\in(0,\infty)\times U\times\mR^d.
\de
The asserted time regularity then follows from the spatial regularity established in {\bf Step 2}.
\end{proof}

Theorem \ref{smoothness} now follows from Lemma \ref{diagonal and off-diagonal}.

\begin{proof}[Completion of the proof of Theorem \ref{smoothness}]
Let $q\geq1$. By Theorem \ref{precise estimate}, after choosing the auxiliary parameter in its proof larger than $(q+1)/\theta$, there are finite constants $N_q,M_q,C_q>0$, independent of $\epsilon$, such that
\ce
\|(\det\bar{\Gamma}[X^{\epsilon}(t,x)])^{-1}\|_q
\leq C_q\epsilon^{-N_q}t^{-M_q},
\qquad 0<t\leq1 .
\de
We may therefore apply Lemma \ref{diagonal and off-diagonal} with
\ce
\rho_q(t)=C_q^{-1}\epsilon^{N_q}t^{M_q},
\qquad 0<t\leq1,
\de
and with $M(q)$ in that lemma chosen independently of $\epsilon$. To prove Assertion (2), note that every inverse factor involving $\rho_q$ in Lemma \ref{diagonal and off-diagonal} can be estimated explicitly. For every exponent $\gamma>0$ and $0<t\leq1$,
\ce
(\rho_q(t)\wedge t)^{-\gamma}
&\leq&\rho_q(t)^{-\gamma}+t^{-\gamma}\\
&=&C_q^\gamma\epsilon^{-\gamma N_q}t^{-\gamma M_q}+t^{-\gamma}\\
&\leq&C_{q,\gamma}\epsilon^{-\gamma N_q}t^{-\gamma(M_q+1)},
\de
after enlarging $C_{q,\gamma}$ if necessary. For $t>1$, {\bf Step 1} of Lemma \ref{diagonal and off-diagonal} reduces the inverse-covariance estimate to time $1$, and $\rho_q(t\wedge1)=\rho_q(1)=C_q^{-1}\epsilon^{N_q}$. Substituting these bounds into Lemma \ref{diagonal and off-diagonal} and relabeling the resulting powers of $\epsilon^{-1}$ and $t^{-1}$ gives precisely the density estimates in Assertion (2). The constants and exponents can therefore be chosen independently of $\epsilon$, although the density bounds themselves contain negative powers of $\epsilon$ and are not uniform in $\epsilon$.

Assertion (3) follows from {\bf Part I} of the proof of Lemma \ref{CLT solution} by taking $(\psi,\varphi)=(0,1)$. With this choice, the controlled SDE \eqref{controlled SDE} reduces to the original small-noise equation \eqref{perturbation}. The moment and derivative estimates in that proof use Assumption $\mathbf{(C_\infty)}$, the H\"{o}lder inequality, the BDG inequality, It\^{o}'s formula and the Gronwall inequality. They are uniform in $t\in[0,T]$ and in $x$ on compact sets, which yields Assertion (3).
\end{proof}

\section{Appendix: Proof of Lemma \ref{controlled nondegeneracy}}\label{sec:appendix nondegeneracy}

Throughout the proof, $(\psi,\varphi)\in\cU_{\mathrm{ad}}^{\mathrm H}$ is fixed, and all constants are independent of $\epsilon$. The proof is organized in four steps. {\bf Step 1} gives the Sobolev estimates, {\bf Step 2} the polynomial bound \eqref{controlled polynomial covariance} for the Malliavin covariance matrix $\bar\Gamma[X^{\epsilon,\psi,\varphi}(t,x)]$, {\bf Step 3} the uniform bound \eqref{uniform controlled inverse covariance} for the Malliavin covariance matrix $\bar\Gamma[Y^{\epsilon,\psi,\varphi}(t,x)]$, and {\bf Step 4} the estimates of $H_\alpha(Y^{\epsilon,\psi,\varphi}(t,x),1)$.

{\bf Step 1:}

The controlled equation differs from Eq. \eqref{perturbation} by the replacements
\ce
b(z)&\longmapsto&b(z)+\sigma(z)\psi(s)
+\int_{\cO}\gamma(z,u)(\varphi(s,u)-1)\nu(du),\\
\nu(du)&\longmapsto&\varphi(s,u)\nu(du).
\de
Definition \ref{admissible controls} ensures that these time-dependent coefficients satisfy the estimates required along the fixed controlled path. Using the same moment and iteration arguments as in {\bf Steps 1--5} of {\bf Part I} of the proof of Lemma \ref{CLT solution} gives, for every $k\in\mN$ and $p\geq1$,
\be\label{controlled sobolev bounds}
&&\sup_{0<\epsilon\leq1}\Big(
\|X^{\epsilon,\psi,\varphi}(t,x)\|_{k,p}
+\|J^{\epsilon,\psi,\varphi}(t,x)\|_{k,p}\no\\
&&\qquad+\|K^{\epsilon,\psi,\varphi}(t,x)\|_{k,p}
+\|Y^{\epsilon,\psi,\varphi}(t,x)\|_{k,p}\Big)<\infty,
\ee
where $J^{\epsilon,\psi,\varphi}(t,x):=\nabla X^{\epsilon,\psi,\varphi}(t,x)$ and $K^{\epsilon,\psi,\varphi}(t,x):=(J^{\epsilon,\psi,\varphi}(t,x))^{-1}$. In particular, the Sobolev estimate in Lemma \ref{controlled nondegeneracy}(ii) holds with $N_{k,r}=0$.

{\bf Step 2:}

Applying Lemma \ref{carre du champ operator} to the controlled SDE $X^{\epsilon,\psi,\varphi}$ gives
\ce
&&\bar\Gamma[X^{\epsilon,\psi,\varphi}(t,x)]\\
&=&J^{\epsilon,\psi,\varphi}(t,x)\Big(
\epsilon\int_0^tK^{\epsilon,\psi,\varphi}(s,x)
\sigma(X^{\epsilon,\psi,\varphi}(s,x))\\
&&\quad\times\sigma(X^{\epsilon,\psi,\varphi}(s,x))^*
K^{\epsilon,\psi,\varphi}(s,x)^*ds\\
&&+\epsilon^2\int_0^t\int_{\cO}K^{\epsilon,\psi,\varphi}(s-,x)
\nabla_u\gamma(X^{\epsilon,\psi,\varphi}(s-,x),u)\\
&&\quad\times(\nabla_u\gamma(X^{\epsilon,\psi,\varphi}(s-,x),u))^*
K^{\epsilon,\psi,\varphi}(s-,x)^*\zeta(u)
N^{\epsilon^{-1}\varphi}(ds,du)\Big)
(J^{\epsilon,\psi,\varphi}(t,x))^*.
\de
Using the Norris iteration as in Lemmas \ref{modify Malliavin covariance matrix small}, \ref{modify Malliavin covariance matrix} and \ref{Malliavin covariance matrix}, with the replacements displayed in {\bf Step 1}, and then following the proof of Theorem \ref{precise estimate}, we obtain
\be\label{controlled polynomial covariance}
\|(\det\bar\Gamma[X^{\epsilon,\psi,\varphi}(t,x)])^{-1}\|_p
\leq C_p\epsilon^{-N_p},\qquad p\geq1 .
\ee
The hypothesis $(\psi,\varphi)\in\cU_{\mathrm{ad}}^{\mathrm H}$ is essential here. Indeed, by \eqref{controlled Hormander controls}, the normalized field families $\Sigma_i^{\mathrm n,\psi,\varphi}(s)$ constructed from
\ce
A_0^{\epsilon,\psi,\varphi}(s,z)
=A_0^\epsilon(z)+\sigma(z)\psi(s)
+\int_{\cO}\gamma(z,u)(\varphi(s,u)-1)\nu(du)
\de
satisfy the same quantitative H\"{o}rmander lower bound as in Assumption {\bf (H)}, uniformly in $s$ and $\epsilon$. Admissibility provides the coefficient and moment bounds required by the Norris estimates. For every predictable integrand $h(s,u)$ appearing in those estimates, the BDG inequality and the standard moment estimates for
\ce
\int_0^t\int_{\cO}h(s,u)\,
\epsilon\widetilde N^{\epsilon^{-1}\varphi}(ds,du)
\de
hold with constants independent of $\epsilon$, since the compensating intensity satisfies
\ce
c_\varphi\nu(du)\leq\varphi(s,u)\nu(du)\leq C_\varphi\nu(du),
\qquad 0<c_\varphi\leq C_\varphi<\infty .
\de
The time dependence of the coefficients is measurable and enters the estimates only through these uniform bounds. Consequently, the fixed-cutoff estimate \eqref{fixed cutoff Laplace} and the large-jump recursion in the proof of Lemma \ref{modify Malliavin covariance matrix} apply to the controlled SDE \eqref{controlled SDE}, with constants depending on the fixed control. This justifies the Norris iteration leading to \eqref{controlled polynomial covariance}, which admissibility alone would not suffice to establish, as it does not yield the required H\"{o}rmander lower bound.

{\bf Step 3:}

Since $\cD X^{\psi,\varphi}(t,x)=0$,
\be\label{controlled covariance scaling}
\bar\Gamma[Y^{\epsilon,\psi,\varphi}(t,x)]
&=&\epsilon^{-1}\bar\Gamma[X^{\epsilon,\psi,\varphi}(t,x)]\no\\
&=&J^{\epsilon,\psi,\varphi}(t,x)\Big(
\int_0^tK^{\epsilon,\psi,\varphi}(s,x)
\sigma(X^{\epsilon,\psi,\varphi}(s,x))\no\\
&&\quad\times\sigma(X^{\epsilon,\psi,\varphi}(s,x))^*
K^{\epsilon,\psi,\varphi}(s,x)^*ds\no\\
&&+\epsilon\int_0^t\int_{\cO}K^{\epsilon,\psi,\varphi}(s-,x)
\nabla_u\gamma(X^{\epsilon,\psi,\varphi}(s-,x),u)\no\\
&&\quad\times(\nabla_u\gamma(X^{\epsilon,\psi,\varphi}(s-,x),u))^*
K^{\epsilon,\psi,\varphi}(s-,x)^*\zeta(u)
N^{\epsilon^{-1}\varphi}(ds,du)\Big)\no\\
&&\quad\times(J^{\epsilon,\psi,\varphi}(t,x))^* .
\ee
Consequently,
\ce
(\det\bar\Gamma[Y^{\epsilon,\psi,\varphi}(t,x)])^{-1}
=\epsilon^d(\det\bar\Gamma[X^{\epsilon,\psi,\varphi}(t,x)])^{-1},
\de
and \eqref{controlled polynomial covariance} yields
\be\label{controlled polynomial error covariance}
\|(\det\bar\Gamma[Y^{\epsilon,\psi,\varphi}(t,x)])^{-1}\|_p
\leq C_p\epsilon^{d-N_p},
\ee
which proves the polynomial bound for $Y^{\epsilon,\psi,\varphi}(t,x)$ after relabeling the exponent.

The polynomial estimate \eqref{controlled polynomial error covariance} is sufficient for parts (i) and (ii) of Lemma \ref{controlled nondegeneracy}. Part (iii), however, requires bounds that are uniform in $\epsilon$. A polynomial bound for the inverse of the Malliavin covariance matrix alone does not yield such uniformity. We therefore combine it with a quantitative $L^r$-convergence estimate for the covariance matrix itself. Since $\cG_\Gamma^{\psi,\varphi}(t,x)$ is symmetric and positive definite, there is $c_{\psi,\varphi}>0$ such that
\ce
\cG_\Gamma^{\psi,\varphi}(t,x)\geq2c_{\psi,\varphi}I .
\de
Decomposing the jump integral in \eqref{controlled covariance scaling} into a compensated integral and its compensator gives
\begin{equation}\label{controlled covariance decomposition}
\begin{split}
\bar\Gamma[Y^{\epsilon,\psi,\varphi}(t,x)]
={}&J^{\epsilon,\psi,\varphi}(t,x)\Big[
\int_0^tK^{\epsilon,\psi,\varphi}(s,x)
\sigma(X^{\epsilon,\psi,\varphi}(s,x))\\
&\qquad\times\sigma(X^{\epsilon,\psi,\varphi}(s,x))^*
K^{\epsilon,\psi,\varphi}(s,x)^*ds\\
&+\int_0^t\int_{\cO}K^{\epsilon,\psi,\varphi}(s,x)
\nabla_u\gamma(X^{\epsilon,\psi,\varphi}(s,x),u)\\
&\qquad\times(\nabla_u\gamma(X^{\epsilon,\psi,\varphi}(s,x),u))^*
K^{\epsilon,\psi,\varphi}(s,x)^*\zeta(u)\varphi(s,u)\nu(du)ds
\Big]\\
&\qquad\times(J^{\epsilon,\psi,\varphi}(t,x))^*\\
&+\epsilon J^{\epsilon,\psi,\varphi}(t,x)\Big[
\int_0^t\int_{\cO}K^{\epsilon,\psi,\varphi}(s-,x)
\nabla_u\gamma(X^{\epsilon,\psi,\varphi}(s-,x),u)\\
&\qquad\times(\nabla_u\gamma(X^{\epsilon,\psi,\varphi}(s-,x),u))^*
K^{\epsilon,\psi,\varphi}(s-,x)^*\zeta(u)
\widetilde N^{\epsilon^{-1}\varphi}(ds,du)\Big]\\
&\qquad\times(J^{\epsilon,\psi,\varphi}(t,x))^*\\
&:=\sD^{\epsilon,\psi,\varphi}(t,x)+\sR^{\epsilon,\psi,\varphi}(t,x).
\end{split}
\end{equation}
{\bf Part I} of the proof of Lemma \ref{CLT solution}, together with the uniform moment estimates \eqref{controlled sobolev bounds} for the Jacobian $J^{\epsilon,\psi,\varphi}$ and its inverse $K^{\epsilon,\psi,\varphi}$, gives for every $r\geq1$
\ce
&&\mE\Big[\sup_{0\leq s\leq T}\big(
|X^{\epsilon,\psi,\varphi}(s,x)-X^{\psi,\varphi}(s,x)|
+\|J^{\epsilon,\psi,\varphi}(s,x)-J^{\psi,\varphi}(s,x)\|\no\\
&&\qquad+\|K^{\epsilon,\psi,\varphi}(s,x)-K^{\psi,\varphi}(s,x)\|
\big)^r\Big]
\leq C_r\epsilon^{r/2} .
\de
Using these estimates in the deterministic integral $\sD^{\epsilon,\psi,\varphi}$, together with the coefficient regularity and the admissibility integrability conditions, yields
\ce
\|\sD^{\epsilon,\psi,\varphi}(t,x)-\cG_\Gamma^{\psi,\varphi}(t,x)\|_{L^r}
\leq C_r\sqrt\epsilon .
\de
Applying the BDG inequality to
\ce
&&\epsilon J^{\epsilon,\psi,\varphi}(t,x)\Big[
\int_0^t\int_{\cO}K^{\epsilon,\psi,\varphi}(s-,x)
\nabla_u\gamma(X^{\epsilon,\psi,\varphi}(s-,x),u)\\
&&\qquad\times(\nabla_u\gamma(X^{\epsilon,\psi,\varphi}(s-,x),u))^*
K^{\epsilon,\psi,\varphi}(s-,x)^*\zeta(u)
\widetilde N^{\epsilon^{-1}\varphi}(ds,du)\Big]
(J^{\epsilon,\psi,\varphi}(t,x))^*,
\de
and using the same integrability conditions gives
\ce
\|\sR^{\epsilon,\psi,\varphi}(t,x)\|_{L^r}\leq C_r\sqrt\epsilon .
\de
Consequently, for every $r\geq1$,
\be\label{controlled Malliavin covariance matrix convergence}
\|\bar\Gamma[Y^{\epsilon,\psi,\varphi}(t,x)]
-\cG_\Gamma^{\psi,\varphi}(t,x)\|_{L^r}
\leq C_r\sqrt\epsilon .
\ee
In particular, the covariance matrix converges in probability to $\cG_\Gamma^{\psi,\varphi}(t,x)$, with an explicit $\sqrt\epsilon$ rate in every $L^r$.

Define the localization event
\ce
E_\epsilon:=\left\{
\|\bar\Gamma[Y^{\epsilon,\psi,\varphi}(t,x)]
-\cG_\Gamma^{\psi,\varphi}(t,x)\|
\leq c_{\psi,\varphi}\right\}.
\de
On $E_\epsilon$, the relation $\cG_\Gamma^{\psi,\varphi}\geq2c_{\psi,\varphi}I$ implies
\be\label{localized controlled covariance lower bound}
\bar\Gamma[Y^{\epsilon,\psi,\varphi}(t,x)]
\geq c_{\psi,\varphi}I,
\qquad
(\det\bar\Gamma[Y^{\epsilon,\psi,\varphi}(t,x)])^{-1}
\leq c_{\psi,\varphi}^{-d}.
\ee
Moreover, \eqref{controlled Malliavin covariance matrix convergence} and the Markov inequality give, after renaming $C_r$,
\be\label{controlled covariance localization tail}
\mP(E_\epsilon^c)\leq C_r\epsilon^{r/2},
\qquad r\geq1 .
\ee
Now fix $q\geq1$. The Cauchy--Schwarz inequality and \eqref{localized controlled covariance lower bound} yield
\be\label{uniform inverse covariance localization}
&&\mE\Big[\big(\det\bar\Gamma[Y^{\epsilon,\psi,\varphi}(t,x)]\big)^{-q}\Big]\no\\
&\leq&c_{\psi,\varphi}^{-dq}
+\biggl(\mE\Big[\big(\det\bar\Gamma[Y^{\epsilon,\psi,\varphi}(t,x)]\big)^{-2q}\Big]\biggr)^{1/2}
\mP(E_\epsilon^c)^{1/2}.
\ee
By the polynomial bound \eqref{controlled polynomial error covariance},
\ce
\biggl(\mE\Big[\big(\det\bar\Gamma[Y^{\epsilon,\psi,\varphi}(t,x)]\big)^{-2q}\Big]\biggr)^{1/2}
&=&\|(\det\bar\Gamma[Y^{\epsilon,\psi,\varphi}(t,x)])^{-1}\|_{2q}^{q}\no\\
&\leq&C_q\epsilon^{q(d-N_{2q})}
=:C_q\epsilon^{-M_q},
\de
where we may enlarge $N_{2q}$ so that $M_q\geq0$. Choosing $r>4M_q$ in \eqref{controlled covariance localization tail} makes the second term on the right of \eqref{uniform inverse covariance localization} bounded uniformly in $\epsilon$. Therefore, for every $q\geq1$,
\be\label{uniform controlled inverse covariance}
\sup_{0<\epsilon\leq\epsilon_0}
\mE\Big[\big(\det\bar\Gamma[Y^{\epsilon,\psi,\varphi}(t,x)]\big)^{-q}\Big]
<\infty .
\ee
The same assertion for $0<q<1$ follows from H\"{o}lder's inequality. This proves that the inverse of the Malliavin covariance matrix of $Y^{\epsilon,\psi,\varphi}$ satisfies the required uniform bound.

{\bf Step 4:}

The Meyer inequality and the recursive definition of $H_\alpha$ show that, for every multi-index $\alpha$ and $r>1$, there are indices $k_{\alpha,r},d_{\alpha,r},b_{\alpha,r}$ and integers $n_1,n_2$ such that
\be\label{controlled weight estimate}
&&\|H_\alpha(Y^{\epsilon,\psi,\varphi}(t,x),1)\|_r\no\\
&\leq&C_{\alpha,r}
\|(\det\bar\Gamma[Y^{\epsilon,\psi,\varphi}(t,x)])^{-1}\|_{k_{\alpha,r}}^{n_1}
\|Y^{\epsilon,\psi,\varphi}(t,x)\|_{d_{\alpha,r},b_{\alpha,r}}^{n_2}.
\ee
Combining \eqref{controlled sobolev bounds} with the polynomial bound for the scaled matrix in \eqref{controlled polynomial error covariance} proves the weight estimate in Lemma \ref{controlled nondegeneracy}(ii), and Lemma \ref{criterion} then gives
\ce
\|\delta_0(Y^{\epsilon,\psi,\varphi}(t,x))\|_{-2k,r}
\leq C\epsilon^{-N}.
\de
Using \eqref{uniform controlled inverse covariance} instead of the polynomial bound \eqref{controlled polynomial error covariance} in \eqref{controlled weight estimate} yields, for every multi-index $\alpha$ and $r>1$,
\be\label{all controlled weights}
\sup_{0<\epsilon\leq\epsilon_0}
\|H_\alpha(Y^{\epsilon,\psi,\varphi}(t,x),1)\|_r<\infty .
\ee
The H\"{o}lder inequality and the Markov inequality then give, for $r>1$,
\ce
&&\sup_{0<\epsilon\leq\epsilon_0}
\mE\big[|H_\alpha(Y^{\epsilon,\psi,\varphi}(t,x),1)|
\mathbf1_{\{|H_\alpha(Y^{\epsilon,\psi,\varphi}(t,x),1)|>M\}}\big]\\
&\leq&M^{1-r}\sup_{0<\epsilon\leq\epsilon_0}
\mE[|H_\alpha(Y^{\epsilon,\psi,\varphi}(t,x),1)|^r]
\longrightarrow0,\qquad M\to\infty ,
\de
which proves the uniform integrability asserted in Lemma \ref{controlled nondegeneracy}(iii).

\end{document}